\documentclass[12pt,letterpaper]{amsart}
\usepackage{amsmath,txfonts}
\usepackage{amssymb}
\usepackage{amsxtra}
\usepackage{amsthm, color}
\usepackage{txfonts}
\usepackage{graphicx}
\usepackage{times}
\usepackage{citeref}
\usepackage{tikz}
\usepackage{hyperref}
\usepackage{stmaryrd}
\usepackage[T3,T1]{fontenc}
\usepackage{pgfplots}

\usetikzlibrary{calc}

\usepackage{mathrsfs}
\usepackage{amsfonts}
\usepackage{amssymb}
\usepackage{ifthen}
\usepackage{graphicx}
\nonstopmode \numberwithin{equation}{section}

\newtheorem{thm}{Theorem}[section]
\newtheorem{lem}{Lemma}[section]
\newtheorem{cor}[thm]{Corollary}
\newtheorem{prop}[thm]{Proposition}

\newtheorem{step}{Step}[section]

\theoremstyle{definition}
\newtheorem{mlem}{Main lemma}[section]
\newtheorem{assertion}{Assertion}[section]
\newtheorem{cl}{Claim}[section]
\newtheorem{ca}{Case}[section]
\newtheorem{sca}{Subcase}[section]
\newtheorem{scl}{Subclaim}[section]
\newtheorem{conj}[thm]{Conjecture}
\newtheorem{fact}{Fact}[section]
\newtheorem{defn}[thm]{Definition}
\newtheorem{op}{Open Problem}[section]
\newtheorem{prob}{Problem}[section]
\newtheorem{ques}{Question}[section]
\newtheorem{rem}{Remark}[section]

\newtheorem{exam}[thm]{Example}

\numberwithin{equation}{section}

\newcounter {own}
\def\theown {\thesection       .\arabic{own}}

\newenvironment{pf}[1][]{%
\vskip 3mm
\noindent
\ifthenelse{\equal{#1}{}}%
{{\slshape Proof. }}%
{{\slshape #1.} }%
}%
{\qed\bigskip}

\newcounter{theoremalphabet}
\renewcommand{\thetheoremalphabet}{\Alph{theoremalphabet}}
\newcounter{lemmaalphabet}
\renewcommand{\thelemmaalphabet}{\Alph{lemmaalphabet}}
\newcounter{propertyalphabet}
\renewcommand{\thepropertyalphabet}{\Alph{propertyalphabet}}
\newcounter{corollaryalphabet}
\renewcommand{\thecorollaryalphabet}{\Alph{corollaryalphabet}}

\newenvironment{Thm}[1][]{%
\bigskip
\noindent\refstepcounter{theoremalphabet}%
{\bf Theorem \thetheoremalphabet}%
\ifthenelse{\equal{#1}{}}{}{ (#1)}%
{\bf .} \itshape
}{\vskip 8pt}

\newenvironment{Lem}[1][]{\refstepcounter{lemmaalphabet}%
\bigskip
\noindent
{\bf Lemma \thelemmaalphabet}%
{\bf .} \itshape
}{\vskip 8pt}

\def\be{\begin{equation}}
\def\ee{\end{equation}}

\newcommand{\ben}{\begin{enumerate}}
\newcommand{\een}{\end{enumerate}}

\newcommand{\blem}{\begin{lem}}
\newcommand{\elem}{\end{lem}}
\newcommand{\bthm}{\begin{thm}}
\newcommand{\ethm}{\end{thm}}
\newcommand{\bcor}{\begin{cor}}
\newcommand{\ecor}{\end{cor}}
\newcommand{\beg}{\begin{exam}}
\newcommand{\eeg}{\end{exam}}
\newcommand{\begs}{\begin{examples}}
\newcommand{\eegs}{\end{examples}}
\newcommand{\bdefe}{\begin{defn}}
\newcommand{\edefe}{\end{defn}}
\newcommand{\bprob}{\begin{prob}}
\newcommand{\eprob}{\end{prob}}
\newcommand{\bques}{\begin{ques}}
\newcommand{\eques}{\end{ques}}
\newcommand{\bei}{\begin{itemize}}
\newcommand{\eei}{\end{itemize}}
\newcommand{\bcon}{\begin{conj}}
\newcommand{\econ}{\end{conj}}
\newcommand{\bop}{\begin{op}}
\newcommand{\eop}{\end{op}}

\newcommand{\bas}{\begin{assertion}}
\newcommand{\eas}{\end{assertion}}

\newcommand{\bfa}{\begin{fact}}
\newcommand{\efa}{\end{fact}}

\newcommand{\bca}{\begin{ca}}
\newcommand{\eca}{\end{ca}}

\newcommand{\bst}{\begin{step}}
\newcommand{\est}{\end{step}}

\newcommand{\bsca}{\begin{sca}}
\newcommand{\esca}{\end{sca}}

\newcommand{\bcl}{\begin{cl}}
\newcommand{\ecl}{\end{cl}}

\newcommand{\bmlem}{\begin{mlem}}
\newcommand{\emlem}{\end{mlem}}

\newcommand{\bscl}{\begin{scl}}
\newcommand{\escl}{\end{scl}}

\newcommand{\bcons}{\begin{conjs}}
\newcommand{\econs}{\end{conjs}}

\newcommand{\bprop}{\begin{prop}}
\newcommand{\eprop}{\end{prop}}

\newcommand{\br}{\begin{rem}}
\newcommand{\er}{\end{rem}}
\newcommand{\brs}{\begin{rems}}
\newcommand{\ers}{\end{rems}}
\newcommand{\bo}{\begin{obser}}
\newcommand{\eo}{\end{obser}}
\newcommand{\bos}{\begin{obsers}}
\newcommand{\eos}{\end{obsers}}
\newcommand{\bpf}{\begin{pf}}
\newcommand{\epf}{\end{pf}}
\newcommand{\ba}{\begin{array}}
\newcommand{\ea}{\end{array}}
\newcommand{\beq}{\begin{eqnarray}}
\newcommand{\beqq}{\begin{eqnarray*}}
	\newcommand{\eeq}{\end{eqnarray}}
\newcommand{\eeqq}{\end{eqnarray*}}

\newcounter{minutes}
\divide\time by 60
\newcounter{hours}
\multiply\time by 60 \addtocounter{minutes}{-\time}

\begin{document}
	
	\def\thefootnote{}
	\footnotetext{ \texttt{\tiny File:~\jobname .tex,
			printed: \number\year-\number\month-\number\day,
			\thehours.\ifnum\theminutes<10{0}\fi\theminutes}
	} \makeatletter\def\thefootnote{\@arabic\c@footnote}\makeatother
	
	\bibliographystyle{amsplain}
	\title []
	{The  Riesz conjugate function problem for quasiconformal mappings}

	\author{Jiaolong Chen}
	\address{Jiaolong Chen,
		MOE-LCSM, School of Mathematics and Statistics, Hunan Normal University, Changsha, Hunan 410081, P. R. China}
	\email{jiaolongchen@sina.com}
	
	\author{Shaolin Chen}
	\address{Shaolin Chen,  Center for Applied Mathematics of Guangxi, Guangxi Normal University,
		Guilin, Guangxi 541004, P. R. China} \email{mathechen@126.com}
	
	\author{Manzi Huang}
	\address{Manzi Huang,
		MOE-LCSM, School of Mathematics and Statistics, Hunan Normal University, Changsha, Hunan 410081, P. R. China}
	\email{mzhuang@hunnu.edu.cn}
	
	\author{Qianyun Li 
	}
	\address{Qianyun Li, MOE-LCSM, School of Mathematics and Statistics, Hunan Normal University, Changsha, Hunan 410081, P. R. China}
	\email{liqianyun@hunnu.edu.cn}
	
	\author{Xiantao Wang}  
	\address{Xiantao Wang, MOE-LCSM, School of Mathematics and Statistics, Hunan Normal University, Changsha, Hunan 410081, P. R. China}
	\email{xtwang@hunnu.edu.cn}
	
	\subjclass[2020]{Primary 42B30; Secondary 30C65.}
	\keywords{ Quasiconformal mappings, Hardy spaces, Riesz conjugate function theorem, condenser capacity, modulus metric, non-tangential maximal functions}
	
	\begin{abstract}
	
	In their work on constructing the theory of Hardy spaces for quasiconformal mappings, Astala and Koskela raised the following fundamental problem:
	does there exist a quasiconformal analogue of the Riesz theorem on conjugate functions ([Pure and Applied Mathematics Quarterly, 2011])? 
	The main purpose of this paper is to give an affirmative answer to this problem, and also, the sharp lower bound for the exponents is obtained.

	
\end{abstract}

\maketitle \pagestyle{myheadings} \markboth{}{The  Riesz conjugate function problem for quasiconformal mappings}

\dedicatory{}


\section{Introduction and main result}\label{sec-1}
For $n \geq 2$, let $\mathbb{R}^{n}$ be the usual real vector space of dimension $n$.  We identify each
point $x = (x_{1}, . . . , x_{n})\in \mathbb{R}^{n}$ with a column vector, and let $e_j$ denote the $j$th standard
coordinate vector for $j\in \{1,\ldots,n\}$. For two column vectors $x, y \in \mathbb{R}^n$, we use $\langle x, y \rangle=x\cdot y=\sum_{j=1}^n x_jy_j$ to denote the inner product of $x$ and $y$ and $|x|$ the Euclidean norm of $x$, that is, $|x|=(\sum_{j=1}^{n}x_{j}^2)^{\frac{1}{2}}$.

For $x_{0}\in \mathbb{R}^{n}$ and $r>0$, let $\mathbb{B}^{n}\left(x_{0}, r\right)=\left\{x \in \mathbb{R}^{n}:\left|x-x_{0}\right|<r\right\}$ and $\mathbb{S}^{n-1}\left(x_{0}, r\right)=\partial \mathbb{B}^{n}\left(x_{0}, r\right)$. For convenience, in the following, we denote the unit ball $\mathbb{B}^{n}(0,1)$ by $\mathbb{B}^{n}$, and its boundary  $\mathbb{S}^{n-1}(0,1)$ by $\mathbb{S}^{n-1}$, respectively. 
In particular,  let $\mathbb{D}=\mathbb{B}^2$ and $\mathbb{T}=\mathbb{S}^{1} $.

For $p\in(0,\infty]$ and $m\geq 1$, the Hardy type space  $\mathbb{H}^p(\mathbb{B}^n, \mathbb{R}^{m} )$  consists of all
measurable mappings $f:\mathbb{B}^n\rightarrow\mathbb{R}^{m} $  such that
$H_{p}(f) < \infty$, where
$$
H_{p}(f)= \sup_{r\in[0,1)} \left\{ M_p(r, f) \right\}\;\;\mbox{and}\;\;
M_p(r, f) =
\begin{cases}
	\displaystyle \left( \int_{\mathbb{S}^{n-1}} |f(r\xi)|^p \, d\sigma(\xi) \right)^{\frac{1}{p}}, & \text{if } p \in (0, \infty), \\[6pt]
	\displaystyle \operatorname{esssup}_{\xi \in \mathbb{S}^{n-1}} \left\{ |f(r\xi)| \right\}, & \text{if } p = \infty.
\end{cases}
$$
Here and hereafter, $d \sigma$ denotes the normalized surface measure
on   $\mathbb{S}^{n-1}$  so that $\sigma(\mathbb{S}^{n-1}) = 1$.
The norm in   $\mathbb{H}^p(\mathbb{B}^n, \mathbb{R}^{m} )$ is denoted by $\| \cdot\|_{\mathbb{H}^p(\mathbb{B}^n, \mathbb{R}^{m} )}$,
which is defined by
$$
\| f \|_{\mathbb{H}^p(\mathbb{B}^n, \mathbb{R}^{m} )} = H_{p}(f)
$$
for $f\in\mathbb{H}^p(\mathbb{B}^n, \mathbb{R}^{m} )$.


\subsection*{Riesz conjugate function theorem of analytic functions}
In $H^p$
-theory of analytic functions, there is a well-known result, which is the so-called Riesz conjugate function theorem (see \cite{Riesz}). The precise statement of the result is as follows.

\begin{Thm}\label{thm-A} \rm{(}\cite[Theorem~4.1]{Duren}\rm{)}
	Suppose that $u$ is harmonic in $\mathbb D$ with harmonic conjugate $v$ normalized by $v(0)=0$. If $u\in \mathbb{H}^p(\mathbb D,\mathbb R)$ for some $p>1$, then $v\in \mathbb{H}^p(\mathbb D,\mathbb R)$, and there exists a constant $C(p)>0$ such that
	\begin{equation}\label{eq-1.1}
		M_p(r,v)\leq C(p)M_p(r,u),\qquad 0\leq r<1,
	\end{equation} where the notation $C(p)$ means that the constant $C$ depends only on the exponent $p$.
	
	In particular, $u+iv\in\mathbb{H}^p(\mathbb D,\mathbb C)$.
\end{Thm}

The Riesz conjugate function theorem plays a fundamental role in complex analysis and harmonic analysis.
It establishes a quantitative relationship between the real and imaginary parts of an analytic function and is equivalent to the boundedness of the Hilbert transform on $L^p(\mathbb T)$ for $p>1$ (see \cite[Chapter 7]{Taheri}).
Moreover, it yields the boundedness of the Riesz projection and the norm convergence of Fourier series in $L^p(\mathbb T)$ (see \cite{AH,Grafakos,Taheri}).
It also provides a classical model for the theory of singular integral operators, which has important applications to the study of partial differential equations (see \cite{CZ,Stein,SW1971}).

In 1933, Stein \cite{Stein1933} gave an alternative proof of Theorem~\ref{thm-A} and obtained a new upper bound for  $C(p)$.
The optimal value of $C(p)$ was subsequently established by Pichorides \cite{Pichorides} and independently by Cole (cf. \cite{Gamelin}).
We refer to \cite{CH, CHWX,HV,Kalaj2019,Kalaj,Melentijevic,Verbitsky} for more discussions on sharp Riesz type inequalities.
Burkholder, Gundy and Silverstein \cite{BGS} established a maximal function analogue of Theorem~\ref{thm-A}.
By generalizing the Cauchy--Riemann equations to higher dimensions, Stein and Weiss \cite{SW1960} introduced systems of conjugate harmonic functions, whose Hardy space theory was further developed by Fefferman and Stein \cite{FS}.
For other generalizations of Theorem~\ref{thm-A}, we refer to \cite{AH,HMW,Petermichl}.

The Riesz conjugate function theorem and its extensions have found applications in various fields, including the prediction theory of stationary stochastic processes (see \cite{HS}), the pointwise inversion of Fourier transforms on locally compact Abelian groups (see \cite{AM}), and isoperimetric inequalities for harmonic mappings (see \cite{Kalaj2019}).
Moreover, the associated theory of singular integral operators plays an important role in the study of Beltrami equations and Calder\'on's inverse conductivity problem (see \cite{AIM,AIS,AP}).

\subsection*{Riesz conjugate function problem of quasiconformal mappings}

The Hardy  space theory of quasiconformal mappings has its roots in the study of integral means by Jerison and Weitsman \cite{JW}. For quasiconformal mappings of the unit ball $\mathbb{B}^n$, the theory was developed by Zinsmeister \cite{Zinsmeister} (see also \cite{Nolder}). However, the systematic construction of the Hardy space theory for quasiconformal mappings was accomplished by Astala and Koskela \cite{AK}. The work \cite{AK} treated the classical Hardy space theory of analytic functions and the Hardy space theory of quasiconformal mappings within a unified framework, thereby clarifying the role of coordinate functions in Hardy space theory and discussing connections with $BMO$ and $VMO$ conditions (see also \cite{PXZZ}). Since then, the subsequent literature has generally regarded Astala-Koskela \cite{AK} as the standard reference for the Hardy space theory of quasiconformal mappings. Subsequent developments include the weighted Hardy space theory by Benedict, Koskela and Li \cite{BKL}, the existence of quasiconformal mappings onto prescribed planar domains in a given Hardy space by Bouchala and Koskela \cite{BK}, and the extension of the theory to the Heisenberg group by Adamowicz and F\"assler \cite{AF}. In what follows, we recall one of the foundational works on the Riesz conjugate function problem for quasiconformal mappings.


\begin{Thm}\label{thm-B}\rm{(}\cite[Theorem~6.2]{AK}\rm{)}
	Suppose that $f=(f_1,\dots,f_n)$ is $K$-quasiconformal in $\mathbb{B}^n$ $(n\ge 2)$ with one of its coordinate functions belongs to $\mathbb{H}^p(\mathbb{B}^n,\mathbb{R})$ for some $p>0$. Then $f\in \mathbb{H}^q(\mathbb{B}^n,\mathbb{R}^n)$ for all $q<p$.
\end{Thm}

To see that the exponent $q$ in Theorem~\ref{thm-B} cannot in general be taken to be $p$, let us consider the following mapping:
$$F(x)=A(x-e_1)|x-e_1|^{-1-(n-1)/p}$$
in $\mathbb{B}^n$, where $p>0$ and $A=\operatorname{diag}(-1,1,\ldots,1)$ (\cite[p.~36]{AK}). Then $F$ is $K$-quasiconformal, $F_1\in\mathbb{H}^p(\mathbb{B}^n,\mathbb{R})$, but $F\notin\mathbb{H}^p(\mathbb{B}^n,\mathbb{R}^n)$, where $K=K(n,p)$ depends on $p$ and $n$.

Notice that 
the assumption $p>1$ in Theorem \ref{thm-A} is essential. Indeed, there exist analytic functions that belong to no $\mathbb{H}^p(\mathbb{D},\mathbb{C})$ but whose real parts belong to $\mathbb{H}^p(\mathbb{D},\mathbb{R})$ for all $p\in(0,1)$ (see \cite{CH} and \cite[p.~65, Chapter 4]{Duren}). 
By comparing with Theorem \ref{thm-A}, we see that Theorem \ref{thm-B} cannot be regarded as an analogue of Theorem \ref{thm-A} for quasiconformal mappings.
Since such a result is important for the theoretical framework of Hardy spaces for quasiconformal mappings, in 2011, Astala and Koskela raised the following fundamental problem.

\begin{op}\label{op-1.1} (\cite[Section 10, Problem 1, p.~48]{AK}) 
	Does there exist a quasiconformal analog for the Riesz theorem on conjugate functions? More precisely,
	given $n\geq2$ and $K\geq1$, does there exist $p_{0}$ depending on $n$, $K$   such that each
	$K$-quasiconformal mapping whose first coordinate function belongs to $\mathbb{H}^{p}(\mathbb{B}^{n}, \mathbb{R})$
	for some $p>p_{0}$, in fact, belongs itself to $\mathbb{H}^{p}(\mathbb{B}^{n}, \mathbb{R}^{n})$?	
\end{op} 

Very recently, this problem has been studied by several authors under certain additional assumptions, for example, harmonicity or hyperbolic harmonicity in \cite{CHWX, LZ},  quasi-near subharmonicity in \cite{Chen}.


The main purpose of this paper is to study Open Problem~\ref{op-1.1} further. Our result is a sharp Riesz conjugate function theorem for quasiconformal mappings. To state our result, we need the following notations.	

For a mapping $g$ defined on $\mathbb B^n$, we write
$$
g^*(\zeta)=\lim_{r\to1^-}g(r\zeta)\;\;\mbox{for}\;\; \zeta\in\mathbb S^{n-1},
$$
whenever the limit exists.
Given a $K$-quasiconformal mapping  $f $ from
$\mathbb{B}^{n}$ $(n\geq2)$ onto $\Omega$,
by Beurling's theorem for quasiconformal mappings
(see \cite[p.~21]{AK}), we see that there exists a measurable set
$\mathcal{N}\subset\mathbb S^{n-1}$ with $\sigma(\mathcal{N})=0$ such that the radial limit
$f^*(\xi)$ exists and is finite for every
$\xi\in\mathbb S^{n-1}\setminus \mathcal{N}$. 
This holds without assuming that $\Omega$ is bounded or that $f$ belongs to a Hardy space.
In particular,  
we define
\be\label{eq-1.2}
\upsilon_{f}(\xi)=
\begin{cases}
	\langle f^*(\xi),e_1\rangle,&\;\;\text{for}\;\xi\in\mathbb S^{n-1}\setminus \mathcal{N},\\
	0,&\;\;\text{for}\;\xi\in \mathcal{N}.
\end{cases}
\ee 

Our result is as follows.	

\begin{thm}\label{thm-1.1}
	For $n\geq2$ and $K\geq1$, let $p_0=(n-1)K$ and  $f=(f_1,\ldots,f_n)$ be a $K$-quasiconformal mapping of $\mathbb B^n$ into $\mathbb R^n$. 
	\begin{enumerate}	
		\item	
		If 	$f_1\in \mathbb{H}^p(\mathbb B^n,\mathbb R)$ for some $p\in(p_0,\infty)$, then $f\in\mathbb{H}^p(\mathbb B^n,\mathbb R^n)$. Moreover, there exists $C=C(n,K,p)>0$ such that
		\begin{equation}\label{eq-1.3}
			\|f-f(0)+f_1(0)e_1\|_{\mathbb{H}^p(\mathbb B^n,\mathbb R^n)}
			\leq C\|\upsilon_{f}\|_{L^p(\mathbb S^{n-1},\mathbb R)}
			\leq C\|f_1\|_{\mathbb{H}^p(\mathbb B^n,\mathbb R)}.
		\end{equation}
		
		\item The lower bound $p_0$ for the exponents $p$ is sharp in sense that when $p=p_0$, there exists a $K$-quasiconformal mapping of $\mathbb B^n$ into $\mathbb R^n$ such that $f_1\in \mathbb{H}^p(\mathbb B^n,\mathbb R)$ but $f\notin\mathbb{H}^p(\mathbb B^n,\mathbb R^n)$.
\end{enumerate}\end{thm}

\begin{rem}\label{rem-1.1}
	\begin{enumerate}
		\item Theorem~\ref{thm-1.1} gives an affirmative answer to Open Problem~\ref{op-1.1}.
		
		\item Theorem~\ref{thm-6.1} below shows that for any $p$ with
		$
		(n-1)K^{-1/(n-1)}\leq p\leq(n-1)K,
		$
		there exists a $K$-quasiconformal mapping $f$ of $\mathbb B^n$ into $\mathbb R^n$ such that $f_1\in\mathbb{H}^p(\mathbb B^n,\mathbb R)$ but $f\notin\mathbb{H}^p(\mathbb B^n,\mathbb R^n)$. This shows that the lower bound $p_0=(n-1)K$ of the exponents $p$ in Theorem \ref{thm-1.1} is sharp.
		
		\item When $n=2$, for a $K$-quasiconformal mapping $f=(f_1,f_2)$, if $f_2(0)=0$, then $f-f(0)+f_1(0)e_1=f$, and thus, it follows from \eqref{eq-1.3} in Theorem \ref{thm-1.1} that $$
		\|f_2\|_{\mathbb H^p(\mathbb D,\mathbb R)}
		\leq
		\|f\|_{\mathbb H^p(\mathbb D,\mathbb R^2)}
		\leq
		C\|f_1\|_{\mathbb H^p(\mathbb D,\mathbb R)}.
		$$ 
	\end{enumerate}
\end{rem}

The paper is organized as follows. In Section~\ref{sec-2}, we introduce the necessary definitions and establish several preliminary results. In Section~\ref{sec-3}, we obtain modulus estimates for truncated cones. In Section~\ref{sec-4}, we establish 
a relation between  the interior values of   $f_1$ of a
$K$-quasiconformal mapping $f=(f_{1},\ldots,f_{n})$  and its radial boundary values $\upsilon_f$.
In Section~\ref{sec-5}, we establish two auxiliary estimates, prove the first part of Theorem~\ref{thm-1.1}, and derive a corresponding integral mean inequality. In Section~\ref{sec-6}, we establish the sharpness of the lower bound for $p$ in Theorem~\ref{thm-1.1} and provide further counterexamples.

\section{Preliminaries}\label{sec-2}
In the rest of this paper, we always assume that $n\geq 2$ unless otherwise specified.

This section consists of two parts. In the first part, 
some necessary terminology and useful known results are recalled. In the second part, a series of auxiliary results are established. \medskip

\subsection*{ Part I: Necessary terminology and useful known results.}\medskip

For an open set $D\subset\mathbb R^n$, we write  \be\label{eq-2.1}E\Subset D\ee if the
closure of $E$ in $\mathbb R^n$ is a compact subset of $D$. We denote by
$C_c(D,\mathbb{R})$ (resp. $C_c^\infty(D,\mathbb{R})$) the space of all continuous functions (resp. all smooth real-valued
functions) with compact support in $D$.

\subsection{\texorpdfstring{$L^{p}$}{Lp} spaces and Sobolev spaces}\label{subsec-2.1}
For $p\in(0,\infty]$ and $m\geq 1$, we use $L^{p}\left(\mathbb{S}^{n-1},\mathbb{R}^{m} \right)$ to stand for the space of all measurable mappings  $f:\mathbb{S}^{n-1}\rightarrow\mathbb{R}^{m} $  such that $M_{p}(1,f)<\infty$. The norm in $L^{p}\left(\mathbb{S}^{n-1},\mathbb{R}^{m} \right)$ is denoted by  $\|\cdot\|_{L^{p}\left(\mathbb{S}^{n-1},\mathbb{R}^{m} \right)}$,
which is defined by
$$
\|f\|_{L^{p}\left(\mathbb{S}^{n-1},\mathbb{R}^{m} \right)}=M_{p}(1,f)
$$for $f\in L^{p}\left(\mathbb{S}^{n-1},\mathbb{R}^{m} \right)$.

For an open set $D\subset\mathbb R^n$ and an integer $m\geq1$, we denote by
$W^{1,n}(D;\mathbb R^m)$ the Sobolev space of mappings whose components
and their first weak partial derivatives belong to $L^n(D)$, and by
$W^{1,n}_{\mathrm{loc}}(D;\mathbb R^m)$ its local counterpart.

\subsection{Quasiconformal mappings}\label{subsec-2.2}

A homeomorphism $f: \Omega \subset \mathbb{R}^n \to \mathbb{R}^n$ is called $K$-quasiconformal if $f \in W_{\mathrm{loc}}^{1,n}(\Omega,\mathbb{R}^{n})$ and
\begin{equation}\label{eq-2.2}
	|Df(x)|^n \leq K J_f(x)
\end{equation}
for almost every $x \in \Omega$, where $K\geq1$ (see \cite{AK,Vaisala}).
Here $Df=(\partial f_i/\partial x_j)_{i,j=1}^n$, $J_f=\det Df$,
$$
|Df(x)|=\sup_{|\xi|=1}|Df(x)\xi|\;\;\mbox{and}\;\;
\ell(Df(x))=\inf_{|\xi|=1}|Df(x)\xi|.
$$
In particular, if $f$ is continuous and satisfies the same Sobolev and distortion conditions without the homeomorphism assumption, then $f$ is called a $K$-quasiregular mapping; see \cite{Rickman,Vuorinen} for the theory of quasiregular mappings.

\subsection{The  modulus of a curve family}\label{subsec-2.3}
Let $X\subset \mathbb{R}$ be an interval.
If $\gamma$ is a continuous mapping from $X$ into $\mathbb{R}^{n}$, then $\gamma$
is called a path in $\mathbb{R}^n$.
The length $l(\gamma)$ of the path $\gamma$ is defined
by means of polygonal approximation (cf. \cite[p. 49]{Vuorinen}).
The  path  $\gamma$  is said to be rectifiable if $l(\gamma)<\infty$, and locally rectifiable
if each closed subpath of $\gamma$ is rectifiable.
Let $\Gamma$ be a family of  paths in
$\mathbb R^n$.  We use $\mathcal{F}(\Gamma)$ to denote the family of all admissible functions, i.e.,
Borel-measurable  functions
$\varrho:\mathbb R^n\to[0,\infty]$ such that
$$
\int_\gamma\varrho(x)\,ds(x)\geq1
$$
for every locally rectifiable path $\gamma\in\Gamma$,
where  $ s$ denotes
the Euclidean arc-length measure.
Then the (conformal)  modulus of $\Gamma$ is defined by
\begin{equation}\label{eq-2.3}
	\operatorname{Mod} (\Gamma)
	=
	\inf_{\varrho\in \mathcal{F}(\Gamma)}\int_{\mathbb R^n}\varrho^n(x)\,dV_{n}(x),
\end{equation}
where $V_{n}$ denotes the $n$-dimensional Lebesgue measure.
If $\mathcal{F}(\Gamma)=\emptyset$, we set $\operatorname{Mod} (\Gamma)=\infty$ (cf. \cite[p. 103 and 104]{HKV}
or \cite[Definition 4.1]{Rasila} or \cite[p. 49]{Vuorinen}).

If $f$ is a $K$-quasiconformal mapping from $\mathbb B^n$ into $\mathbb R^n$,
by  \cite[p.~21]{AK}, we know that for all path families $\Gamma\subset \mathbb B^n$,
\begin{equation}\label{eq-2.4}
	K^{-1}\operatorname{Mod}(\Gamma)
	\leq\operatorname{Mod}(f(\Gamma))
	\leq K^{n-1}\operatorname{Mod}(\Gamma),
\end{equation}
where
$f(\Gamma)=\{f\circ\gamma$: $\gamma\in\Gamma\}$.

\subsection{The capacity of a condenser}\label{subsec-2.4}


For subsets \(E,F,D\subset\overline{\mathbb{R}}^{n}\)~$(n\geq2)$, let \(\Delta(E,F;D)\) denote the family of all closed non-constant curves joining \(E\) and \(F\) in \(D\). More precisely, a non-constant path $\gamma:[a,b]\to\overline{\mathbb{R}}^{n}$ belongs to \(\Delta(E,F;D)\) if and only if
\begin{enumerate}
	\item[(1)] one of the endpoints \(\gamma(a)\), \(\gamma(b)\) of $\gamma$ lies in \(E\) and the other lies in \(F\); and
	\item[(2)] \(\gamma(t)\in D\) for all \(t\in(a,b)\) (see \cite[p. 51]{Vuorinen}).
\end{enumerate}
In particular, \(\partial\mathbb{R}^{n}=\{\infty\}\) in \(\overline{\mathbb{R}}^{n}\).

For $j=1,2,\ldots,n$, let $\mathbb{R}_{j}^n=\{x\in \mathbb R^n:x_j=0\}$ and let
$T_j:\mathbb R^n\rightarrow \mathbb R^n_{j}$ be the orthogonal projection $T_{j}x=x-x_{j}e_j$.
Given an open set $D\subset\mathbb R^n$  and
a  continuous function $h:D\rightarrow \mathbb{R}$,
we say that $h$  is  absolutely continuous on lines,
abbreviated as $h\in ACL(D)$,
if for every cube
$Q\Subset D$ (see \eqref{eq-2.1} for the definition of $\Subset$),
the set $A_{j} \subset T_{j}D \subset \mathbb{R}_{j}^n$ of all points $z\in T_{j} Q$
such that the function $t\mapsto h(z+te_{j})$, $z+te_j\in Q$, is not absolutely continuous as a function of $t$ satisfies $V_{n-1}(A_{j})=0$.
It is well-known that if $h\in ACL(D)$,
then for any $j=1,2,\ldots,n$,
$\frac{\partial }{\partial x_{j}} h(x)$ exist  almost everywhere  in $D$, and $\frac{\partial}{\partial x_{j}} h(x)$ are Borel-measurable  (see \cite[p. 82]{Vuorinen}).
If $h\in ACL(D)$ and $\frac{\partial }{\partial x_{j}} h(x)\in L^n_{\mathrm{loc}}(D)$,
then we say that $h\in ACL^{n}(D)$.

Let $D\subset\mathbb R^n$ be a nonempty
open set and $E\subset D$ be compact.
Then the pair $(D,E)$ is called a  condenser.
The (conformal) capacity of  $(D,E)$ is defined by
\begin{equation}\label{eq-2.5}
	\operatorname{cap}(D,E)
	=
	\inf_{h\in\mathcal W(D,E)}\int_D|\nabla h(x)|^n\,dV_{n}(x),
\end{equation}
where
$$
\mathcal W(D,E)=\{h\in C_c(D)\cap ACL^n(D):h\geq0\text{ in }D \text{ and }\ h\geq1\text{ on }E\}
$$
(cf. \cite[p. 251]{Rasila}).
Each element of $\mathcal W(D,E)$ is called an admissible function for
$(D,E)$.

Notice that one can replace $\mathcal W(D,E)$ in \eqref{eq-2.5} by some other classes of functions.
For instance,
\begin{equation*}
	\operatorname{cap}(D,E)
	=
	\inf_{h\in \mathbf{W}(D,E)}\int_D|\nabla h(x)|^n\,dV_{n}(x),
\end{equation*}
where
$$
\mathbf{W}(D,E)=\{h\in C^{\infty}_c(D):  h\geq1\text{ on }E\}
$$
(see \cite[p. 82]{Vuorinen}).

For every condenser $(D,E)$, if $E=\emptyset$ and
$D\ne\mathbb R^n$, then $\Delta(E,\partial D;D)=\emptyset$.
Since   the zero function $h\equiv 0$ is admissible for $\emptyset$  (cf. \cite[Lemma  4.3]{Rasila})
and   belongs to $\mathcal W(D,\emptyset)$,
then
\begin{equation}\label{eq-2.6}
	\operatorname{cap}(D,\emptyset)
	=
	\operatorname{Mod}\big(\Delta(\emptyset,\partial D;D)\big)
	=0.
\end{equation}
If $E\ne\emptyset$ and
$D\ne\mathbb R^n$,  it follows from  \cite[Theorem 7.8 and Remark 7.9]{Vuorinen} or \cite[Lemma 4.20]{Rasila} that
\begin{equation}\label{eq-2.7}
	\operatorname{cap}(D,E)
	=
	\operatorname{Mod}\big(\Delta(E,\partial D;D)\big).
\end{equation}
If $D=\mathbb R^n$
and $E\subset\mathbb B^n( a)$ for some $a>0$, then for every $b>a$, \cite[Inequality (7.4)]{Vuorinen} and \cite[Equality (2.13)]{HKM}
ensure that
\begin{align*}
	\operatorname{cap}(\mathbb R^n,E)
	\leq\operatorname{cap}(\mathbb B^n( b),\overline{\mathbb B^n( a)})
	=\omega_{n-1}\left(\log\frac{b}{a}\right)^{1-n},
\end{align*}
where $\mathbb B^n(r)=\mathbb B^n( 0,r)$.
Because every path $\gamma\in \Delta(E,\partial\mathbb R^n;\mathbb R^n)$
has a subpath belonging to $\Delta(\overline{\mathbb{B}^{n}(a)},\partial \mathbb{B}^{n}(b);\mathbb B^n(b))$, i.e., $$\Delta(\overline{\mathbb{B}^{n}(a)},\partial \mathbb{B}^{n}(b);\mathbb B^n(b))
<\Delta(E,\partial\mathbb R^n;\mathbb R^n) $$
(cf. \cite[p. 50]{Vuorinen}),
it follows from \cite[Lemma 5.3]{Vuorinen} that
$$
0\leq\operatorname{Mod}\big(\Delta(E,\partial\mathbb R^n;\mathbb R^n)\big)
\leq \operatorname{Mod}\big(\Delta(\overline{\mathbb{B}^{n}(a)},\partial \mathbb{B}^{n}(b);\mathbb B^n(b))\big)
=\operatorname{cap}(\mathbb B^n( b),\overline{\mathbb B^n( a)})=\omega_{n-1}\left(\log\frac{b}{a}\right)^{1-n}.
$$
Letting $b\to\infty$, we obtain
\begin{equation}\label{eq-2.8}
	\operatorname{cap}(\mathbb R^n,E)=\operatorname{Mod}(\Delta(E,\partial\mathbb R^n;\mathbb R^n))=0.
\end{equation}

Furthermore, for   $x, y \in \mathbb{B}^{n}$, we define
$$
\mu_{\mathbb B^n}(x, y) = \inf_{C_{x,y}}\operatorname{Mod}\bigl(\Delta(C_{x,y}, \partial \mathbb B^n; \mathbb B^n)\bigr),
$$
where the infimum is taken over all continua $C_{x,y}$ such that $C_{x,y}= \gamma[0, 1]$ and $\gamma \colon [0, 1] \to \mathbb B^n$ is a curve with $\gamma(0) = x$ and $\gamma(1) = y$ (see \cite[p. 174]{HKV} or \cite[p. 103]{Vuorinen}).
By  \eqref{eq-2.7}, we have
\begin{equation}\label{eq-2.9}
	\mu_{\mathbb B^n}(x,y)=\inf_{C_{x,y}}\operatorname{cap}(\mathbb B^n,C_{x,y}).
\end{equation}

\subsection{Hyperbolic distance}\label{subsec-2.5}
Let $\mathbb H^n=\{x=(x_1,\ldots,x_n)\in\mathbb R^n:x_n>0\}$
be the upper half-space in $\mathbb R^n$ with the boundary
$\partial\mathbb H^n=\{x\in\mathbb R^n:x_n=0\}$.
Set $\Omega=\mathbb H^n$ or $\mathbb B^n$.
Then for any $x,y\in \Omega$, the hyperbolic distance  between $x$ and $y$  is defined by
\begin{equation}\label{eq-2.10}
	\rho_{\Omega}(x,y)=\inf_{\gamma\in \Gamma_{x,y}} \int_{\gamma} w_{\Omega}(x)|dx| ,
\end{equation}
where $\Gamma_{x,y}$ stands for the collection of all rectifiable paths joining $x$ and $y$ in
$\Omega$ and  $ w_{\Omega}$ is a weight function satisfying
$$w_{\mathbb H^n}(x)=\frac{1}{x_{n}} \;\text{and}\;w_{\mathbb B^n}(x)=\frac{2}{1-|x|^{2}} $$
(cf. \cite[p. 50 and 55]{HKV}).
Therefore,  for any $x,y\in \mathbb H^n $ and   $u,v\in \mathbb B^n$,
\begin{equation}\label{eq-2.11}
	\cosh  \rho_{\mathbb H^n}(x,y)
	=1+\frac{|x-y|^{2}}{2x_{n}y_{n}}
	\;\;\text{and }
	\;\;
	\sinh^{2}\left(\frac{1}{2}\rho_{\mathbb B^n}(u,v)\right)
	=\frac{|u-v|^{2}}{(1-|u|^{2})(1-|v|^{2})}
\end{equation}
(cf. \cite[Equations (4.8) and (4.16)]{HKV}).

If $g$ is a M\"obius transformation such that $g(\mathbb{B}^{n})=\mathbb{H}^{n}$, then for any $x, y \in \mathbb{B}^n$,
\cite[Equation (4.19)]{HKV} guarantees that
$$
\rho_{\mathbb{B}^n}(x, y) = \rho_{\mathbb{H}^n}(g(x), g(y)).
$$

\subsection{Maximal functions}\label{subsec-2.6}
For $a>1$, $\zeta\in\mathbb S^{n-1}$ and a continuous function $g$ in $\mathbb{B}^{n}$, let
\begin{equation}\label{eq-2.12}
	\Gamma_a(\zeta)=\{x\in\mathbb B^n:|x-\zeta|\leq a(1-|x|)\}
\end{equation}
and
\begin{equation}\label{eq-2.13}
	N_a(g)(\zeta)=\sup_{x\in\Gamma_a(\zeta)}|g(x)|,
\end{equation}
where $\Gamma_a(\zeta)$ is called the non-tangential approach region of aperture $a$, and $N_a(g)$ the corresponding maximal function; see \cite[Sect.~2]{AK}. For $R>0$, let
\be\label{eq-2.14}
I(\zeta,R)=\{\xi\in\mathbb S^{n-1}:|\xi-\zeta|\leq R\}.
\ee
For $g\in L^1(\mathbb S^{n-1},\mathbb R)$, the centered Hardy--Littlewood maximal function is
\begin{equation}\label{eq-2.15}
	\mathcal M g(\zeta)
	=
	\sup_{R>0}
	\frac{1}{\sigma(I(\zeta,R))}
	\int_{I(\zeta,R)}|g(\xi)|\,d\sigma(\xi);
\end{equation}
see \cite[Chapter~2]{Heinonen}. Since $I(\zeta,R)=\mathbb S^{n-1}$ for $R>2$, it follows from
\eqref{eq-2.15} that
$$
\mathcal M g(\zeta)\geq
\int_{\mathbb S^{n-1}}|g(\xi)|\,d\sigma(\xi)
$$
for every $\zeta\in\mathbb S^{n-1}$.

\subsection*{Part II: Auxiliary results}

First, we give two lower bounds for the capacity of a condenser.

\begin{lem}\label{lem-2.1}
	For any $x,y\in\mathbb B^n$ and continuum
	$E_{x,y}\subset\mathbb B^n$ with $x,y\in E_{x,y}$,
	\begin{equation}\label{eq-2.16}
		\operatorname{cap}(\mathbb B^n,E_{x,y})
		\geq\mu_{\mathbb B^n}(x,y)
		\geq C_1\rho_{\mathbb B^n}(x,y),
	\end{equation}
	where
	\begin{equation}\label{eq-2.17}
		C_1=C_1(n):=
		\omega_{n-2}
		\left(\int_0^{\pi/2}
		(\sin t)^{-(n-2)/(n-1)}\,dt
		\right)^{1-n}.
	\end{equation}
and  $\omega_{n-2}= 2\pi^{(n-1)/2}/\Gamma((n-1)/2)$ denotes the surface area of $\mathbb S^{n-2}$.
\end{lem}
\begin{proof}
	If $x=y$, then $\rho_{\mathbb B^n}(x,y)=\mu_{\mathbb B^n}(x,y)=0$,
	and thus, \eqref{eq-2.16} is obvious.
	In the following, we assume that $x\ne y$.
	Let $J[x,y]$ denote the hyperbolic geodesic segment
	in $\mathbb B^n$ joining $x$ and $y$.
	By \cite[Lemma~7.32 and Theorem~8.6(1)]{Vuorinen},
	we obtain
	$$
	\operatorname{cap}(\mathbb B^n,E_{x,y})
	\geq\operatorname{cap}(\mathbb B^n,J[x,y])
	=\mu_{\mathbb B^n}(x,y).
	$$
	Furthermore, it follows from
	\cite[Equations~(5.31) and (7.31)]{Vuorinen}
	that
	$$
	\operatorname{cap}(\mathbb B^n,J[x,y])
	\geq C_1\rho_{\mathbb B^n}(x,y),
	$$
	where $C_1$ is given in \eqref{eq-2.17}.
	Combining the above two inequalities,
	we obtain \eqref{eq-2.16}.
\end{proof}

\begin{lem}\label{lem-2.2}
	Let $D\subset\mathbb R^n$ be an open set and  $E\subset D$ compact.
	If $h$ is a nonnegative Lipschitz function with compact support in $D$
	and $h\geq1$ on $E$, then
	\begin{equation}\label{eq-2.18}
		\operatorname{cap}(D,E)\leq\int_D|\nabla h(x)|^n\,dV_{n}(x).
	\end{equation}
\end{lem}
\begin{proof}
	By the assumption, we know that there exists a constant $C_{2}=C_{2}(h)>0$ such that for any $x,y\in D$,
	$$|h(x)-h(y)|\leq C_{2}|x-y|.$$

	On the one hand, since  the restriction of $h$ to
	every line segment in $D$ is  Lipschitz, we know that $h\in ACL(D)$.
	
	On the other hand, Rademacher's theorem
	(see \cite[Theorem~3.2]{EG}) implies that $h$ is differentiable almost
	everywhere in $D$ and   for almost every $x\in D$,
	$$
	|\nabla h(x)|\leq C_{2}.
	$$
	Recall that $h$ has a compact support in $D$. Then
	$$
	\int_D|\nabla h(x)|^n\,dV_{n}(x)
	=\int_{\operatorname{supp}h}|\nabla h(x)|^n\,dV_{n}(x)
	\leq C_{2}^n|\operatorname{supp}h|<\infty,
	$$
	which means that $h\in C_c(D)\cap ACL^n(D)$,  where  $\mbox{supp}~h:=\overline{\{x\in D:~h(x)\neq0\}}$,
	and \(|\operatorname{supp} h|\) denotes its Lebesgue measure.
	Combining this with the assumptions that
	$h\geq0$ in $D$ and $h\geq1$ on $E$ yields that $h\in\mathcal W(D,E)$.
	Hence \eqref{eq-2.18} follows from \eqref{eq-2.5}.
\end{proof}

The following lemma  shows   how the capacity of a condenser
behaves under quasiconformal  mappings.
\begin{lem}\label{lem-2.3}
	Let $f$ be a $K$-quasiconformal mapping from $\mathbb B^n$ into  $\mathbb R^n$  $(n\geq2)$.
	Then   for every compact set $E\subset\mathbb B^n$,
	\begin{equation}\label{eq-2.19}
		\operatorname{cap}(\mathbb B^n,E)\leq K\operatorname{cap}(f(\mathbb B^n),f(E)) ,
	\end{equation}
	and $f(\mathbb B^n)\ne\mathbb R^n$.
\end{lem}
\begin{proof}
	If $E=\emptyset$, then $f(E)=\emptyset$.
	Therefore,  \eqref{eq-2.6} and \eqref{eq-2.8} imply that \eqref{eq-2.19}  is true.
	In the following, we assume that $E\ne\emptyset$.

	Let $\Omega=f(\mathbb B^n)$. For $\phi\in \mathcal{W}(\Omega,f(E))$,
	let $$v=\phi\circ f$$ in $\mathbb{B}^{n}$.
	Since $f$ is homeomorphic and $\operatorname{supp}\phi \subset \Omega$ is compact, we see that
	$v$ is continuous and $f^{-1}(\operatorname{supp}\phi)\subset f^{-1}(\Omega)$ is a compact subset of $\mathbb{B}^{n}$.
	To continue the proof, we need the following claim.
	
	\begin{cl}\label{cl-2.1}
		$v\in C_c(\mathbb B^n)$.
	\end{cl}
	
	In fact, for any $x\in \mathbb{B}^{n}$, if $v(x)\neq0$, then $\phi(f(x))>0$.
	This means that $f(x)\in \operatorname{supp} \phi \subset \Omega$, and so, $x\in f^{-1}(  \operatorname{supp} \phi) \subset\mathbb{B}^{n}$.
	Therefore,
	\begin{equation}\label{eq-2.20}
		\{x\in \mathbb{B}^{n}:v(x)\neq0\} \subset  f^{-1}(  \operatorname{supp} \phi) \subset \mathbb{B}^{n}.
	\end{equation}
	Further, by  the fact that $f^{-1}$ is continuous on $\Omega$ and $\operatorname{supp} \phi$ is   compact in $\Omega$,
	we see that $f^{-1}(\operatorname{supp} \phi)$ is compact in  $\mathbb{B}^{n}$.
	This, together with  \eqref{eq-2.20}, shows that
	$$
	\operatorname{supp} v= \overline{\{ x\in \mathbb{B}^{n}:v(x)\neq 0\}}\subset  f^{-1}(  \operatorname{supp} \phi)\subset \mathbb{B}^{n},
	$$
	and thus, the continuity of $v$ in $\mathbb B^n$ implies that $v\in C_c(\mathbb B^n)$, which proves the claim.\medskip

	Recall that $\phi\in \mathcal W(\Omega,f(E))\subset W^{1,n}_{\mathrm{loc}}(\Omega;\mathbb R)$ and $f$ is $K$-quasiconformal in $\mathbb{B}^{n}$.
	Then \cite[Theorem 2.7]{Oliva} shows that $\phi\circ f\in  W^{1,n}_{\mathrm{loc}}(\mathbb{B}^{n} ;\mathbb R)$ (see also \cite[p. 197]{Hencl}).
	From \cite[Theorem 4.21 (i)]{EG}, we see that  $\phi\circ f\in ACL^{n}(\mathbb{B}^{n})$. Combining this fact with Claim \ref{cl-2.1} yields that $v\in C_c(\mathbb B^n)\cap ACL^n(\mathbb B^n)$.
	Since $v(x)=\phi( f(x))\geq1$ on $E$ and $v(x)=\phi( f(x))\geq0$ on $\mathbb{B}^{n}$, we see that $v\in\mathcal W(\mathbb{B}^{n},E)$.
	By calculations, we get from \eqref{eq-2.2} that
\begin{align*}
			\int_{\mathbb{B}^{n}}|\nabla v(x)|^n\,dV_n(x)
			&\leq \int_{\mathbb{B}^{n}}|\nabla\phi(f(x))|^n|Df(x)|^n\,dV_n(x)\\
			&\leq K\int_{\mathbb{B}^{n}}|\nabla\phi(f(x))|^nJ_f(x)\,dV_n(x), \end{align*}
and thus, it follows from \cite[Theorems~24.4 and~24.5]{Vaisala}	that
\begin{equation}\label{eq-2.21}
	\int_{\mathbb{B}^{n}}|\nabla v(x)|^n\,dV_n(x)
\leq	K\int_{\Omega}|\nabla\phi(y)|^n\,dV_n(y).
\end{equation}

	Now,  \eqref{eq-2.19} follows from
	$$
	\operatorname{cap}(\mathbb{B}^{n},E)\leq\inf_{\phi\in  \mathcal{W}(\Omega,f(E))} \int_{\mathbb{B}^{n}}|\nabla (\phi\circ f)(x)|^n\,dV_n(x) ,$$
	$$\inf_{\phi\in  \mathcal{W}(\Omega,f(E))}  \int_{\Omega}|\nabla\phi(y)|^n\,dV_n(y)=\operatorname{cap}(\Omega,f(E))$$
	and  \eqref{eq-2.21}.
	
	To finish the proof, still, we need to check that $\Omega\ne\mathbb R^n$.
	Suppose that $\Omega=\mathbb R^n$.
	For any two distinct points $x,y\in\mathbb B^n$, we set $E_{x,y}=[x,y]$.
	Then $E_{x,y}$ is a continuum in $\mathbb B^n$, and both $E_{x,y}$ and $f(E_{x,y})$ are compact in $\mathbb B^n$ and $\mathbb R^n$, respectively.
	By \eqref{eq-2.8}, we know that
	$$
	\operatorname{cap}(\mathbb R^n,f(E_{x,y}))=0.
	$$
	This, together with \eqref{eq-2.16} and \eqref{eq-2.19}, implies that
	$$
	C_{1}\rho_{\mathbb B^n}(x,y)
	\leq\operatorname{cap}(\mathbb B^n,E_{x,y})
	\leq K\operatorname{cap}(\mathbb R^n,f(E_{x,y}))=0,
	$$
	where $C_1$ is the constant from \eqref{eq-2.17}.
	Notice that \eqref{eq-2.11} and \eqref{eq-2.17} guarantee that
	$$
	C_{1}\rho_{\mathbb B^n}(x,y)>0.
	$$
	This contradiction shows that $\Omega\ne\mathbb R^n$, and hence, the proof of the lemma is complete.
\end{proof}

\begin{lem}\label{lem-2.4}
	For any $x,w\in\mathbb B^n$,
	\begin{equation}\label{eq-2.22}
		e^{-\rho_{\mathbb B^n}(x,w)}\leq\frac{1-|x|}{1-|w|}\leq e^{\rho_{\mathbb B^n}(x,w)}.
	\end{equation}
	Moreover, if $x\in\Gamma_a(\zeta)$
	for some $a>1$ and $\zeta\in\mathbb S^{n-1}$, then for any $w\in \mathbb{B}^n$,
	\begin{equation}\label{eq-2.23}
		|w-\zeta|+3(1-|w|)\leq(a+4)e^{\rho_{\mathbb B^n}(x,w)}(1-|w|).
	\end{equation}
\end{lem}
\begin{proof}
	For any $x,w\in\mathbb B^n$, by \eqref{eq-2.10} and \cite[Section 3.2 and Theorem 3.7 (1)]{Vaisalafree}, we know that
	\begin{equation}\label{eq-2.24}
		\rho_{\mathbb B^n}(x,w)\geq k_{\mathbb B^n}(x,w)\geq \max\left\{\log \frac{1-|x|}{1-|w|},
		\log \frac{1-|w|}{1-|x|}\right\}.
	\end{equation}
	Here and hereafter, we use $k_{\mathbb B^n}(x,w)$ to denote  the quasihyperbolic   distance between $x$ and $w$ in $\mathbb B^n$, that is,	$$
	k_{\mathbb B^n}(x,w)=\inf_{\gamma } \int_{\gamma} \frac{|dx|}{1-|x|},
	$$
	where the infimum is taken over all paths $\gamma$ joining  $x$ and $w$ in $\mathbb B^n$.
	Then \eqref{eq-2.22} follows directly from \eqref{eq-2.24}.

	If $x\in\Gamma_a(\zeta)$ for some $a>1$ and $\zeta\in\mathbb S^{n-1}$, then for any $w\in \mathbb{B}^n$,
	\eqref{eq-2.11} and the fact that
	$\sinh u\leq e^u/2$ in $[0,\infty)$ implies
	\begin{align*}
		|x-w|
		=\sinh\!\left(\frac{\rho_{\mathbb B^n}(x,w)}2\right)
		\sqrt{(1-|x|^2)(1-|w|^2)}
		\leq e^{\rho_{\mathbb B^n}(x,w)/2}
		\sqrt{(1-|x|)(1-|w|)}.
	\end{align*}
	This, together with \eqref{eq-2.22}, gives that
	\begin{equation}\label{eq-2.25}
		|x-w|
		\leq  e^{\rho_{\mathbb B^n}(x,w)}(1-|w|).
	\end{equation}
	Notice that $|x-\zeta|\leq a(1-|x|)$.
	Then we conclude from the triangle inequality,  \eqref{eq-2.22} and \eqref{eq-2.25}  that
	\begin{align*}
		|w-\zeta|+3(1-|w|)
		&\leq |w-x|+|x-\zeta|+3(1-|w|)\\
		&\leq e^{\rho_{\mathbb B^n}(x,w)}(1-|w|)
		+a (1-|w|) e^{\rho_{\mathbb B^n}(x,w)}+3(1-|w|)\\
		&\leq (a+4)e^{\rho_{\mathbb B^n}(x,w)}(1-|w|),
	\end{align*}
which proves \eqref{eq-2.23}, and hence, the lemma is true.
\end{proof}

Next, we discuss the local estimate for quasiconformal mappings.
Following \cite[Sect.~2]{AK}, for $w\in\mathbb B^n$,  let
\be\label{eq-2.26}
B_w=B\big(w,(1-|w|)/2\big)
\ee
and
\be\label{eq-2.27}
S(w)=\{\zeta\in\mathbb S^{n-1}:|\zeta-w|\leq3(1-|w|)\}.
\ee
Obviously,
$S(w)=\{\zeta\in\mathbb S^{n-1}:w\in\Gamma_3(\zeta)\}$ (see \eqref{eq-2.12} for the definition of $\Gamma_3(\zeta)$).

\begin{lem}\label{lem-2.5}
	For every continuous  function $g$ on $\mathbb B^n$  ($n\geq2$) and every $a>1$, the non-tangential maximal function $N_a(g)$ is Borel measurable on $\mathbb S^{n-1}$. Moreover, there exists $C_{3}=C_{3}(n)>0$ such that, for every $w\in\mathbb B^n$,
	\begin{equation}\label{eq-2.28}
		C_{3}^{-1}(1-|w|)^{n-1}\leq\sigma(S(w))\leq C_{3}(1-|w|)^{n-1}.
	\end{equation}
\end{lem}
\begin{proof}
	First, we show that	$N_a(g)$ is Borel measurable on $\mathbb S^{n-1}$.
	For any fixed $\zeta\in\mathbb S^{n-1}$ and   integer $m\geq2$, set
	\begin{equation}\label{eq-2.29}
		F_m(\zeta)=\Gamma_a(\zeta)\cap\overline{\mathbb{B}^{n}( 1-1/m)}.
	\end{equation}
	Obviously, \eqref{eq-2.12} and \eqref{eq-2.29} ensure that $0\in F_m(\zeta)$  and $F_m(\zeta)$ is closed in
	$\overline{\mathbb{B}^{n}( 1-1/m)}$. Since $g$ is continuous,
set
	$$
	N_{a,m}(g)(\zeta)=\max_{x\in F_m(\zeta)}|g(x)|.
	$$
	
	Let $\{\zeta_j\}\subset \mathbb S^{n-1}$ be such that $\lim_{j\rightarrow\infty }\zeta_j =\zeta$ in $\mathbb S^{n-1}$,
	and set
	\begin{equation}\label{eq-2.30}
		L=:\limsup_{j\to\infty}N_{a,m}(g)(\zeta_j).
	\end{equation}
	
	Since $ g $ is bounded
	on $\overline{\mathbb{B}^{n}( 1-1/m)}$, there is a subsequence
	$\{\zeta_{j_k}\}$ such that
	\begin{equation}\label{eq-2.31}
		\lim_{k\rightarrow\infty } N_{a,m}(g)(\zeta_{j_k})= L.
	\end{equation}
	
	For each $k$, take $x_k\in F_m(\zeta_{j_k})$ with
	\begin{equation}\label{eq-2.32}
		|g(x_k)|=N_{a,m}(g)(\zeta_{j_k}).
	\end{equation}
	Because each $F_m(\zeta_{j_k})$ is closed in
	$\overline{\mathbb{B}^{n}( 1-1/m)}$ and $x_k\in F_m(\zeta_{j_k})$,
	by passing to a subsequence if needed,
	we may assume that
	\begin{equation}\label{eq-2.33}
		\lim_{k\rightarrow\infty}x_k=x\in \overline{\mathbb{B}^{n}( 1-1/m)}.
	\end{equation}
	Notice that  the fact $x_k\in F_m(\zeta_{j_k})$ gives
	$$
	|x-\zeta|=\lim_{k\rightarrow\infty}|x_k-\zeta_{j_k}|\leq\lim_{k\rightarrow\infty} a(1-|x_k|)=a(1-|x|).
	$$
	Then $x\in F_m(\zeta)$. By \eqref{eq-2.29}$-$\eqref{eq-2.33}, we get
	$$
	\limsup_{j\to\infty}N_{a,m}(g)(\zeta_j)
	=\limsup_{k\to\infty}N_{a,m}(g)(\zeta_{j_{k}})
	=\lim_{k\to\infty}|g(x_k)|=|g(x)|\leq N_{a,m}(g)(\zeta).
	$$
	Thus $N_{a,m}(g)$ is upper semicontinuous, and thus, it is
	Borel measurable (cf. \cite[Theorem 1.12(c) and Definition 2.8]{Rudin}).
	Since \eqref{eq-2.29} guarantees that
	$\lim_{m\to\infty}F_m(\zeta)=\Gamma_a(\zeta)$,
	we obtain from \eqref{eq-2.13} and \eqref{eq-2.29} that
	$$N_a(g)=\sup_{m\geq2}N_{a,m}(g).
	$$
	It follows from \cite[Theorem~1.14]{Rudin}
	that $N_a(g)$ is Borel measurable on $\mathbb S^{n-1}$.
	
	In order to prove \eqref{eq-2.28}, we need an estimate of the
	quantity $\sigma(I(\zeta,R))$ as formulated in \eqref{eq-2.42} below,
	where $\zeta\in\mathbb S^{n-1}$, $R\in(0,2]$ and $I(\zeta,R) $ is the subset of $\mathbb S^{n-1}$ defined in \eqref{eq-2.14}.
	
	By the rotation invariance of $\sigma$, we have
	\begin{align}\label{eq-2.34}
		\sigma(I(\zeta,R))= \sigma(I(e_1,R)).
	\end{align}
	
	If $n\geq3$, it follows from   the spherical coordinate
	transformation (cf. \cite[Equation (2.3)]{chen2018}) that
	\begin{align}\label{eq-2.35}
		\sigma(I(e_1,R))
		&=\frac{1}{\omega_{n-1}}\int_{0}^{\vartheta_R} \sin ^{n-2} \theta_{1} d \theta_{1}
		\int_{0}^{\pi} \sin ^{n-3} \theta_{2} d \theta_{2} \cdots \int_{0}^{\pi} \sin \theta_{n-2} d \theta_{n-2} \int_{0}^{2 \pi} d \theta_{n-1} \\\nonumber
		&=\frac{\omega_{n-2}}{\omega_{n-1}}
		\int_0^{\vartheta_R}(\sin\theta_1)^{n-2}\,d\theta_1,
	\end{align}
	where $\vartheta_R=2\arcsin(R/2)\in (0,\pi]$.

	If $n=2$, by the fact that $$I(e_1,R)=\{(\cos t,\sin t): |t|\leq\vartheta_R\},$$ we get
	$\sigma(I(e_1,R))=2\vartheta_R/\omega_1$.
	
	By the fact $\omega_0=2$, we see that \eqref{eq-2.35} holds for all $n\geq 2$ and $R\in(0,2]$.
	
	For $R\in(0,2]$, since $ \vartheta_R=2\arcsin(R/2)\in (0,\pi]$,
	$  \sin t\geq2t/\pi $  for $0\leq t\leq\pi/2$ and $\arcsin t\geq t$ for $0\leq t\leq1$, we have
	\begin{align}\label{eq-2.36}
		\int_0^{\vartheta_R}(\sin t)^{n-2}\,dt
		&\geq\int_0^{\frac{\vartheta_R}{2} }(\sin t)^{n-2}\,dt
		\geq\left(\frac2\pi\right)^{n-2}
		\int_0^{\vartheta_R/2}t^{n-2}\,dt
		=\frac{\vartheta_R^{n-1}}{2(n-1)\pi^{n-2}}\\ \nonumber
		&\geq\frac{R^{n-1}}{2(n-1)\pi^{n-2}}.
	\end{align}
	
	On the other hand, by the facts that $\sin t\leq t$ for $0\leq t\leq\pi$ and
	$\vartheta_R=2\arcsin(R/2)\leq  \pi R/2$ for $R\in(0,2]$, we obtain
	\begin{align}\label{eq-2.37}
		\int_0^{\vartheta_R}(\sin t)^{n-2}\,dt
		\leq\int_0^{\vartheta_R}t^{n-2}\,dt
		=\frac{\vartheta_R^{n-1}}{n-1}
		\leq\frac{1}{n-1}\left(\frac\pi2\right)^{n-1}R^{n-1}.
	\end{align}
	
	Consequently, the combination of \eqref{eq-2.34}$-$\eqref{eq-2.37} shows that there exists 
	\begin{align}\label{eq-2.38}
 C_{4}=C_{4}(n)\geq1 
\end{align}
 such that
	\begin{align}\label{eq-2.39}C_{4}^{-1}R^{n-1}\leq\sigma(I(\zeta,R))\leq C_{4}R^{n-1}	\end{align}
	for $R\in(0,2]$.
	
	For $R\in(2,\infty)$, we see from \eqref{eq-2.14} that $I(\zeta,R)=\mathbb S^{n-1}$,
	and hence
	\begin{align}\label{eq-2.40}\sigma(I(\zeta,R))=1.	\end{align}
	
	Observe that for $R\in(0,2]$,
	\begin{align}\label{eq-2.41}
		\min\{R^{n-1},1\}\leq R^{n-1}\leq 2^{n-1}\min\{R^{n-1},1\}.
	\end{align}
	Then the combination of \eqref{eq-2.39}$-$\eqref{eq-2.41} gives 
	\begin{equation}\label{eq-2.42}
		C_{4}^{-1}\min\{R^{n-1},1\}\leq\sigma(I(\zeta,R))
		\leq C_{4}\min\{R^{n-1},1\},\qquad \zeta\in \mathbb{S}^{n-1},\;R>0.
	\end{equation}
	
	Now, we are ready to prove \eqref{eq-2.28} based on \eqref{eq-2.42}.
If $w=0$, then \eqref{eq-2.27} gives $S(0)=\mathbb S^{n-1}$, and thus, $\sigma(S(0))=1$. By taking $C_3=1$, we see that
\eqref{eq-2.28} is obviously true.

Next, we consider the case $w\in \mathbb{B}^{n}\backslash \{0\}$. Set
	$ \zeta_w=w/|w| $.
	For  $\eta\in \mathbb{S}^{n-1}$,
	if $\eta\in	I(\zeta_w,2(1-|w|))$, i.e., $|\eta-\zeta_w|\leq2 (1-|w|)$, then
	\begin{equation}\label{eq-2.43}
		|\eta-w|\leq |\eta-\zeta_{w}|+|w-\zeta_w|\leq3(1-|w|);	
	\end{equation}
	and if $\eta\in S(w)$, i.e., $|\eta-w|\leq3(1-|w|)$, then
	\begin{equation}\label{eq-2.44}
		|\eta-\zeta_w|\leq |\eta-w|+|w-\zeta_w|\leq4(1-|w|).	
	\end{equation}
	Hence we see from \eqref{eq-2.14}, \eqref{eq-2.27},
	\eqref{eq-2.43} and \eqref{eq-2.44} that
	$$
	I(\zeta_w,2(1-|w|))\subset S(w)\subset I(\zeta_w,4(1-|w|)).
	$$
	This, together with \eqref{eq-2.42}, shows that for $w\in\mathbb{B}^{n}\backslash \{0\} $,
	$$
	\sigma(S(w))\geq 	\sigma(I(\zeta_w,2(1-|w|))) \geq C_{4}^{-1}\min\{(2(1-|w|))^{n-1},1\}
	\geq C_{4}^{-1}(1-|w|)^{n-1}
	$$
	and
	$$
	\sigma(S(w)) \leq 	\sigma(I(\zeta_w,4(1-|w|)))\leq C_{4}\min\{(4(1-|w|))^{n-1},1\}
	\leq C_{4}4^{n-1}(1-|w|)^{n-1}.
	$$
	Taking $C_{3}=4^{n-1}C_{4}$ yields \eqref{eq-2.28}, and hence, the lemma is proved.	
\end{proof}

Based on the argument in the proof of \cite[Theorem~6.2]{AK},  we can obtain the following growth estimate. 

\begin{lem}\label{lem-2.6}
	Let $f$  be a $K$-quasiconformal  mapping of $\mathbb B^n$.
	If $f_1\in \mathbb{H}^p(\mathbb B^n,\mathbb R)$ for some $p>0$, then there exists $C_{5}=C_{5}(n,K,p)>0$ such that
	\begin{equation}\label{eq-2.45}
		\sup_{x\in\mathbb B^n}(1-|x|)^{n-1}|f_1(x)|^p
		\leq C_{5}\|f_1\|_{\mathbb{H}^p(\mathbb B^n,\mathbb R)}^p.
	\end{equation}
\end{lem}
\begin{proof}
	From  the proof of \cite[Theorem~6.2]{AK}, we know that
	there exists a constant
	$C_{6}=C_{6}(n,K,p)$ such that for any $x\in \mathbb{B}^{n}$,
	\begin{equation}\label{eq-2.46}
		|f_1(x)|^p\leq\frac{C_{6}}{|B_x|}\int_{B_x}|f_1(y)|^p\,dV_{n}(y),
	\end{equation}
	where $B_{x}$ is the ball defined in \eqref{eq-2.26}.
	
	Set $r_x^-=\max\{0,(3|x|-1 )/2\}$ and $r_x^+=(1+|x|)/2$.
	Then
	$$B_x\subset\{y\in\mathbb B^n:r_x^-\leq|y|\leq r_x^+\}
	\;\;
	\text{and}\;\; r_x^+-r_x^-\leq(1-|x|).
	$$
	It follows from  the spherical coordinate
	transformation (cf. \cite[Equality (2.4)]{chen2018})   that
	\begin{align}	 \label{eq-2.47}
		\int_{B_x}|f_1(y)|^p\,dV_{n}(y)
		\leq\omega_{n-1}\int_{r^-_{x}}^{r^+_{x}}r^{n-1}
		\int_{\mathbb S^{n-1}}|f_1(r\zeta)|^p\,d\sigma(\zeta)\,dr
		\leq\omega_{n-1}(1-|x|)\|f_1\|_{\mathbb{H}^p(\mathbb B^n,\mathbb R)}^p.
	\end{align}
	
	Since $|B_x|= |\mathbb B^n| (1-|x|)^{n}/2^{n}$, it follows from \eqref{eq-2.46} and \eqref{eq-2.47} that
	\begin{align}	 \label{eq-2.48}
		(1-|x|)^{n-1}|f_1(x)|^p
		\leq C_{5}\|f_1\|_{\mathbb{H}^p(\mathbb B^n,\mathbb R)}^p,
	\end{align}
	where $C_{5}=2^n\omega_{n-1}C_{6}/|\mathbb B^n|$.
	Taking the supremum over $x\in\mathbb B^n$ in \eqref{eq-2.48} yields \eqref{eq-2.45}.
\end{proof}

The proof of the following lemma is based on the remark in \cite[p.~28]{AK}.
\begin{lem}\label{lem-2.7}
	Let $f$ be a $K$-quasiconformal mapping from $\mathbb B^n$ onto $ \Omega$. For every $x\in\mathbb B^n$,
	there exists a measurable set $E_x\subset S(x)$ satisfying the following:
	\begin{enumerate}
		\item \label{lem-2.7-a} 
		The radial limits $f^*(\xi)$ of $f$ always exist and are finite on $E_x$, and
		$$
		\sigma(E_x)\geq\tfrac12\sigma(S(x)),
		$$
		where $S(x)$ is the set defined in \eqref{eq-2.27}.
		\item  \label{lem-2.7-b}
		There exists $C_{7}=C_{7}(n,K)>1$ such that for any $ \xi\in E_x$,
		\begin{equation}\label{eq-2.49}
			|f^*(\xi)-f(x)|\leq C_{7}\operatorname{dist}(f(x),\partial\Omega).
		\end{equation}
	\end{enumerate}

\end{lem}
\begin{proof}
	Let $\mathcal{N}$ be the null set where finite radial limits $f^*(\xi)$ fail to exist
	(cf. \cite[p.~21]{AK}).
	Then for every  $\xi\in  \mathbb S^{n-1}\setminus \mathcal{N}$ and  every sequence $\{r_j\}$ with $\lim_{j\rightarrow\infty}r_j=1$,
	we know that
	$$f^*(\xi)=\lim_{j\rightarrow\infty}f(r_j\xi).
	$$
	Notice that
	for each fixed $j\in \mathbb{N}^{+}$,
	the mapping  $\xi\mapsto f(r_j\xi)$ is  measurable  on  $\mathbb S^{n-1}\setminus \mathcal{N}$.
	Therefore,  $f^*$ 	is measurable  on  $\mathbb S^{n-1}\setminus \mathcal{N}$ (cf. \cite[Theorem 1.14]{Rudin}).
	
	For every $x\in\mathbb B^n$ and $M>1$, define
	\begin{equation}\label{eq-2.50}
		A_M(x)=:\{\xi\in S(x)\setminus \mathcal{N}:|f^*(\xi)-f(x)|>M \operatorname{dist}(f(x),\partial\Omega)\}.
	\end{equation}
	By the remark  in \cite[p.~28]{AK}, we have that
	\begin{equation}\label{eq-2.51}
		\sigma(A_M(x))\leq C_{8}(\log M)^{1-n}\sigma(S(x)),
	\end{equation}
	where $C_{8}=C_{8}(n,K)>0$.
	Choose
	\begin{equation}\label{eq-2.52}
		C_{7}=\exp\big((2C_{8})^{1/(n-1)}\big).
	\end{equation}
	Then $C_{7}>1$ and it follows from \eqref{eq-2.51} and \eqref{eq-2.52} that  $$\sigma(A_{C_{7}}(x))\leq\tfrac12\sigma(S(x)).$$
	Set
	\begin{equation}\label{eq-2.53}
		E_x=S(x)\setminus(A_{C_{7}}(x)\cup \mathcal{N}).
	\end{equation}
	Since $\sigma(\mathcal{N})=0$, the above two inequalities show that
	\begin{equation}\label{eq-2.54}
		\sigma(E_x)=\sigma(S(x))-\sigma(A_{C_{7}}(x))
		\geq\tfrac12\sigma(S(x)).
	\end{equation}
	Then the first statement in the lemma follows from \eqref{eq-2.53}, \eqref{eq-2.54} and the definition of $\mathcal{N}$,
	and the second statement  follows from
	\eqref{eq-2.50} and \eqref{eq-2.53}.
\end{proof}

We also recall the local distortion estimate of Astala and Koskela
\cite{AK}.

\begin{Lem}\label{lem-A}\rm{(}\cite[Lemma~2.1]{AK}\rm{)}
	Let $f$ be a $K$-quasiconformal mapping from $\mathbb B^n$ onto $ \Omega$.
	Then there exists
	$C_{9}=C_{9}(n,K)>0$ such that, for every $x\in\mathbb B^n$,
	$$
	\mathbb{B}^{n}\!\left(f(x),C_{9}^{-1}\operatorname{dist}(f(x),\partial\Omega)\right)
	\subset f(B_x),
	$$
	where $B_x$ is the ball defined in \eqref{eq-2.26}.
\end{Lem}

\section{An estimate for hyperbolic distance  between   two points}\label{sec-3}
In this section, based on Lemmas \ref{lem-2.1}$-$\ref{lem-2.3},
we will establish an estimate for the hyperbolic distance between the inverse images of two points on a ray.
For convenience, let us introduce
the following notational conventions.

For  $\kappa>K \geq 1$ and $n\geq2$,
let
\begin{equation}\label{eq-3.1}
\varepsilon_{0}=\frac{\omega_{n-1}}{4\omega_{n-2}}
\left[1-\left(\frac{K}{\kappa}\right)^{n-1}\right]\;\;\mbox{and}\;\;
\theta_0=\frac{\pi}{2}-\varepsilon_{0}.
\end{equation}
The identity
$$\omega_{n-1}/\omega_{n-2}=\int_0^\pi(\sin t)^{n-2}\,dt\leq\pi$$
gives $$0<\varepsilon_{0}<\pi/4.$$
For any $\theta\in[0,\pi/2]$, set
	\begin{equation}\label{eq-3.2}
		\Sigma_{\theta}=\{\omega=(\omega_1,\ldots,\omega_n)\in\mathbb S^{n-1}:\omega_1\geq\cos\theta\}.
	\end{equation}
Denote the $(n-1)$-dimensional surface area of
	$\Sigma_\theta$ by $\mathfrak{S}(\theta)$. By the spherical coordinate
	transformation (cf. \cite[Equation (2.3)]{chen2018}), we get that
	\begin{equation}\label{eq-3.3}
		\mathfrak{S}(\theta)=\omega_{n-2}\int_0^\theta(\sin u)^{n-2}\,du.
	\end{equation}
Then
\begin{align}\label{eq-3.4}
 \mathfrak{S}(\theta_0)
=&\frac{\omega_{n-1}}{2}-\omega_{n-2}\int_{\theta_{0}}^{\pi/2} (\sin u)^{n-2}\,du
=\frac{\omega_{n-1}}{2}-\omega_{n-2}\int_{\pi/2-\varepsilon_{0}}^{\pi/2}(\sin u)^{n-2}\,du\\\nonumber
\geq&\frac{\omega_{n-1}}2-\omega_{n-2}\varepsilon_{0}
>\frac{\omega_{n-1}}2\left(\frac{K}{\kappa}\right)^{n-1},
\end{align}
and so, $$K<K\left(\frac{\omega_{n-1}}{2 \mathfrak{S}(\theta_0)}\right)^{1/(n-1)}<\kappa.$$

\par
Let
\begin{equation}\label{eq-3.5}
C_{10}=\tfrac14\cos\theta_0\;\;\mbox{and}\;\; C_{11}=2\frac{K|\mathbb B^n|}{C_{1}}\left(\frac{2+C_{10}}{C_{10}}\right)^n,
\end{equation}
Then $C_{10}=C_{10}(n,K,\kappa)$ and $C_{11}=C_{11}(n,K,\kappa)$.

\begin{lem}\label{lem-3.1}
	Suppose that $f$ is a $K$-quasiconformal mapping from $\mathbb{B}^{n} ~(n\geq 2)$ onto $\Omega$.
	Let  $\kappa>K$, $0<\lambda<T<\infty$ and  $b=(b_{1},\ldots,b_{n})\in\mathbb{R}^{n}$ with
	$b_{1}=0$, and set
	\begin{equation}\label{eq-3.6}y(t)=(y_{1}(t),\ldots,y_{n}(t))=b+t e_{1}\end{equation}   for $t>0$.	
If for every $t\in[\lambda,T]$,
\begin{equation}\label{eq-3.7}
  y(t)\in\Omega \;\;\mbox{and}\;\;\partial\Omega\cap\left\{q=(q_{1},\ldots,q_{n})\in\mathbb{R}^{n}:\,
		q_{1}\ge C_{10}t,\ |q-y(t)|\le 4t\right\}=\emptyset,
\end{equation}
then
	\begin{equation}\label{eq-3.8}
		\rho_{\mathbb{B}^{n}}\bigl(f^{-1}(y(\lambda)),f^{-1}(y(T))\bigr)
		\le \kappa\log\frac{T}{\lambda}+C_{11}.
	\end{equation}

\end{lem}
\begin{proof}
 Write
	\begin{equation}\label{eq-3.9}
		x^{\diamondsuit}=f^{-1}(y(\lambda))\;\;\text{and}\;\; w^{\diamondsuit}=f^{-1}(y(T)).
	\end{equation}
	Then it follows from  \eqref{eq-3.7} that $x^{\diamondsuit}$ and $w^{\diamondsuit}$ are two distinct points in $\mathbb{B}^{n}$.
	We divide the proof into five steps.
	
	\begin{step}\label{step-3.1}
		Construction of a truncated cone $\mathcal C$.
	\end{step}
		For each $t\in[\lambda,T]$, define
	\begin{equation}\label{eq-3.10}
		D_t=\mathbb B^n(y(t),4t)\cap\{q=(q_{1},\ldots,q_{n})\in\mathbb R^n:q_1>C_{10}t\}
		\;\;\mbox{and}\;\; E_t=\{b+t\omega:\omega\in\Sigma_{\theta_{0}}\},
	\end{equation}
where $\Sigma_{\theta_{0}}$ is defined in \eqref{eq-3.2}.
	We claim that for every $t\in[\lambda,T]$,
	\begin{equation}\label{eq-3.11}
		E_t\Subset D_t\subset\Omega ,
	\end{equation}
	where  ``$\Subset$'' is defined in  \eqref{eq-2.1}.
	
	Indeed, for every fixed $t\in[\lambda,T]$, since  $y_1(t)=t>C_{10}t$, we see that  $y(t)\in D_t$.
	By \eqref{eq-3.7}, we know that
$$y(t)\in\Omega\;\;\text{and}\;\;D_t\cap\partial\Omega=\emptyset.$$

	If $D_t$ contains a point outside $\Omega$,
	then by the convexity of  $D_t$, we  obtain that the segment from $y(t)$
	to that point would meet $\partial\Omega$ in $D_t$.
	But this is a contradiction, because $D_t\cap\partial\Omega=\emptyset$.
	Hence $D_t$ doesn't contain any point outside $\Omega$ and $D_t\cap\partial\Omega=\emptyset$,
	which means that
	\begin{equation}\label{eq-3.12}
		D_t\subset\Omega.
	\end{equation}
	
	Furthermore, by \eqref{eq-3.10}, we easily obtain that $E_t$ is compact.
	For each $q=b+t\omega\in E_t$, since $y(t)=b+te_{1}$, we have that
	\begin{equation}\label{eq-3.13}
		q_1=t\omega_1\geq t\cos\theta_{0}=4C_{10}t>C_{10}t\;\;\mbox{and}\;\;
		|q-y(t)|=t|\omega-e_1|\leq2t<4t.
	\end{equation}
	This, together with \eqref{eq-3.10}, shows that
	\begin{equation}\label{eq-3.14}
		E_t\Subset D_t,
	\end{equation}
	and so, \eqref{eq-3.11} follows from \eqref{eq-3.12} and \eqref{eq-3.14}.
	
	Let
	\be\label{eq-3.15}
	\mathcal C=\{b+t\omega:\lambda\leq t\leq T,\ \omega\in\Sigma_{\theta_{0}}\}
	=\bigcup_{t\in[\lambda,T]}E_t.
	\ee
	Then \eqref{eq-3.11} guarantees that the truncated cone $\mathcal C$ is contained in $\Omega$.
	
	\begin{step}\label{step-3.2}
		A uniform upper  bound for the quantity $\rho_{\mathbb B^n}(f^{-1}(y(t)),f^{-1}(q))$, where   $t\in[\lambda,T]$ and   $q\in E_t$.
	\end{step}
	Fix $t\in[\lambda,T]$ and $q\in E_t$, and set
	\be\label{eq-3.16}J=[y(t),q].\ee
	First, we show that
	\be\label{eq-3.17}
	\{z\in \mathbb{R}^{n}:\operatorname{dist}(z,J)\leq C_{10}t\} \Subset D_t.\ee
	For every  $a=(a_{1},\ldots,a_{n})\in J$, there exists
	$s\in[0,1]$ such that
	$$a=(1-s)y(t)+sq.
	$$
	Since \eqref{eq-3.5} yields $t>4C_{10}t$, it follows from
	\eqref{eq-3.13} that for every  $a \in J$,
	\be\label{eq-3.18}
	a_1=(1-s)t+sq_1\geq4C_{10}t\;\;\mbox{and}\;\;
	|a-y(t)|=s|q-y(t)|\leq2t.
	\ee
	For any $z\in \mathbb{R}^{n}$,
	by the compactness of $J$, we know that there exists a point
	$a^{*}\in J$ such that
	$$|z- a^{*}|=\operatorname{dist}(z,J).
	$$
	If  $z\in\{z\in \mathbb{R}^{n}:\operatorname{dist}(z,J)\leq C_{10}t\}$, then \eqref{eq-3.18}  gives that
	$$
	z_1\geq a^{*}_1-|z-a^{*}|\geq3C_{10}t>C_{10}t$$
	and
	$$
	|z-y(t)|\leq|z-a^{*}|+|a^{*}-y(t)|\leq(2+C_{10})t<4t.
	$$
	Hence for every fixed $t\in[\lambda,T]$,
	we see from \eqref{eq-3.10} that
	\eqref{eq-3.17} holds.\medskip
	
	Next, we estimate $\operatorname{cap}(\Omega,J)$. For this,  define
	$$
	W(z)=\max\left\{0,1-\frac{\operatorname{dist}(z,J)}{C_{10}t}\right\}
	$$ for $z\in\mathbb R^n$.
	Then for $ z\in J$,
	\be\label{eq-3.19}
	W(z)\equiv1.\ee
	
	On the one hand, by continuity of the distance function, we find that
	\be\label{eq-3.20}
	\operatorname{supp}W=\overline{\{z\in\mathbb R^n:W(z)>0\}}
	\subset\{z\in\mathbb R^n:\operatorname{dist}(z,J)\leq C_{10}t\}.
	\ee
	Then the combination of \eqref{eq-3.12}, \eqref{eq-3.17} and \eqref{eq-3.20} shows that
	\be\label{eq-3.21}
	\operatorname{supp}W\Subset\Omega.\ee
	
	On the other hand,   \eqref{eq-3.20}  guarantees that
	for any\(z\in\operatorname{supp}W\), there exists a point $a_{z}\in J$ such that $|z-a_{z}|\leq C_{10}t$.
	Since \eqref{eq-3.18} gives 
	\(| a_{z}-y(t)|\leq2t\), we have
	\[
	|z-y(t)|\leq|z-a_{z}|+|a_{z}-y(t)|
	\leq(2+C_{10})t.
	\]
	Therefore,
	\be\label{eq-3.22}
	\operatorname{supp}W
	\subset\overline{\mathbb B^n(y(t),(2+C_{10})t)}
	\;\;\text{ and}\;\;|\operatorname{supp}W|\leq|\mathbb B^n|(2+C_{10})^nt^n.
	\ee
	
	Notice that both the mappings $z\mapsto\operatorname{dist}(z,J)$ and
	$s\mapsto\max\{0,s\}$ are $1$-Lipschitz on $\mathbb{R}^{n}$ and $\mathbb{R}$, respectively.
	Then for any $z,v\in \mathbb{R}^{n}$,
	$$
	|W(z)-W(v)|
	\leq\frac{|\operatorname{dist}(z,J)-\operatorname{dist}(v,J)|}{C_{10}t}
	\leq\frac{|z-v|}{C_{10}t}.
	$$
	By Rademacher's theorem (see \cite[Theorem~3.2]{EG}), for almost every $z\in  \mathbb{R}^{n}$,
	$$|\nabla W(z)|\leq \frac{1}{C_{10}t}.$$
	Since \eqref{eq-3.11} and \eqref{eq-3.17} imply that
	\be\label{eq-3.23}
	J  \Subset D_t \subset \Omega,\ee
	it follows from   \eqref{eq-3.19},  \eqref{eq-3.21}
	and Lemma~\ref{lem-2.2} that
	$$
	\operatorname{cap}(\Omega,J)
	\leq\int_\Omega|\nabla W(z)|^n\,dV_n(z)
	\leq \left( \frac{1}{C_{10} t}\right)^{n} |\operatorname{supp}W|.
	$$
	Combining this with \eqref{eq-3.22} gives 
	\be\label{eq-3.24}
	\operatorname{cap}(\Omega,J)
	\leq |\mathbb{B}^{n}| \left( \frac{2+C_{10}}{C_{10}}\right)^{n}.
	\ee
	Notice that \eqref{eq-3.16} and \eqref{eq-3.23} guarantee that
	$$f^{-1}(J) \Subset \mathbb B^n,$$
	and the continuum $f^{-1}(J)$ contains $f^{-1}(y(t))$ and $f^{-1}(q)$.
	By Lemmas~\ref{lem-2.1}, \ref{lem-2.3} and \eqref{eq-3.24}, we obtain
	\begin{align*}
		C_{1}\rho_{\mathbb B^n}(f^{-1}(y(t)),f^{-1}(q))
		\leq\operatorname{cap}(\mathbb B^n,f^{-1}(J))
		\leq K\operatorname{cap}(\Omega,J)
		\leq K|\mathbb B^n|\left(\frac{2+C_{10}}{C_{10}}\right)^n.
	\end{align*}
	Consequently,
	for any $t\in[\lambda,T]$ and $\ q\in E_t$,
	\begin{equation}\label{eq-3.25}
		\rho_{\mathbb B^n}(f^{-1}(y(t)),f^{-1}(q))\leq \frac{C_{11}}{2},
	\end{equation}
	where
	$C_{11}$ is defined in \eqref{eq-3.5}.
	
	\begin{step}\label{step-3.3}
	An estimate for the modulus of a radial path family $\Gamma'$.
	\end{step}
	Let $\Gamma'$ be the family of radial segments
	\begin{equation}\label{eq-3.26}
		\gamma_\omega(t)=b+t\omega,\;\; \lambda\leq t\leq T,\;\;\omega\in\Sigma_{\theta_{0}},
	\end{equation}
	where $\Sigma_{\theta_{0}}$ is defined in \eqref{eq-3.2}.
	By Step~\ref{step-3.1}, these segments lie
	in $\mathcal C\subset\Omega$,  where $\mathcal C$ is defined in (\ref{eq-3.15}).

	Let $\varrho\in \mathcal{F}(\Gamma')$,
	where the family $\mathcal{F}(\Gamma')$ is defined in Section \ref{subsec-2.3}.
	For every $\omega\in\Sigma_{\theta_{0}}$,
	\eqref{eq-3.26} and H\"older's inequality leads to
	$$
	1\leq\int_\lambda^T\varrho(b+t\omega)\,dt
	\leq\left(\int_\lambda^T\varrho(b+t\omega)^nt^{n-1}\,dt\right)^{1/n}
	\left(\log\frac T\lambda\right)^{(n-1)/n},
	$$
	which implies that
	$$
	\int_\lambda^T\varrho(b+t\omega)^nt^{n-1}\,dt
	\geq\left(\log\frac T\lambda\right)^{1-n}.
	$$
	Then
	$$
	\int_{\mathbb R^n}\varrho(z)^n\,dV_n(z)
	\geq\int_{\Sigma_{\theta_{0}}}\int_\lambda^T
	\varrho(b+t\omega)^nt^{n-1}\,dt\,dS_{n-1}(\omega)\geq \mathfrak{S}(\theta_{0})\left(\log\frac T\lambda\right)^{1-n},
	$$
	where $S_{n-1}$ denotes the $(n-1)$-dimensional Lebesgue surface measure. By the arbitrariness  of $\varrho$  and \eqref{eq-2.3},
	we get that
	\begin{equation}\label{eq-3.27}
		\operatorname{Mod}(\Gamma')\geq\mathfrak{S}({\theta_{0}})\left(\log\frac T\lambda\right)^{1-n}.
	\end{equation}
	
	In order to estimate the upper  bound of $\text{Mod}(\Gamma')$,  we	define
	$$
	\varrho_*(z)=
	\begin{cases}
		\displaystyle\frac{1}{|z-b|\log(T/\lambda)},&z\in\mathcal C,\\[6pt]
		0,&z\notin\mathcal C.
	\end{cases}
	$$
	For every $\gamma_\omega\in\Gamma'$, since $|\gamma_\omega'(t)|=1$ and
	$$
	\int_{\gamma_\omega}\varrho_*(z)\,ds(z)
	=\int_\lambda^T\varrho_*(b+t\omega)\,dt
	=\frac{1}{\log(T/\lambda)}\int_\lambda^T\frac{dt}{t}=1,
	$$
	we see that $\varrho_* \in \mathcal{F}(\Gamma')$.
	By \eqref{eq-2.3} and \cite[Equation (2.4)]{chen2018}, we obtain
	\begin{equation}\label{eq-3.28}
		\operatorname{Mod}(\Gamma')
		\leq\int_{\mathbb R^n}\varrho_*(z)^n\,dV_{n}(z)
		=\int_{\Sigma_{\theta_{0}}}\int_\lambda^T
		\frac{t^{n-1}}{t^n(\log(T/\lambda))^n}\,dt\,dS(\omega)
		=\mathfrak{S}({\theta_{0}})\left(\log\frac T\lambda\right)^{1-n}.
	\end{equation}
	
	Now, \eqref{eq-3.27} and \eqref{eq-3.28} yield
	\begin{equation}\label{eq-3.29}
		\operatorname{Mod}(\Gamma')
		=\mathfrak{S}({\theta_{0}})\left(\log\frac T\lambda\right)^{1-n}.
	\end{equation}
	
	Let
	$$
	\Gamma=f^{-1}(\Gamma')=\{f^{-1}\circ\gamma_\omega:\gamma_\omega(t)=b+t\omega,\;\lambda\leq t\leq T,\;\omega\in\Sigma_{\theta_{0}}\}.
	$$
	Since $f$ is homeomorphic, we see that $\Gamma$ is a family of
	continuous paths in $\mathbb B^n$ and $f(\Gamma)=\Gamma'$.
	
\begin{step}\label{step-3.4}
	An upper bound for the modulus $\operatorname{Mod}(\Gamma)$ under the assumption that $\rho_{\mathbb B^n}(x^{\diamondsuit},w^{\diamondsuit})>C_{11}$.
\end{step}

		First, we shall give an explicit  expression for the quantity $\rho_{\mathbb B^n}(x^{\diamondsuit},w^{\diamondsuit})$.
	Let $\Phi$ be a M\"obius transformation from $\mathbb B^n$ onto $\mathbb B^n$ with $\Phi(x^{\diamondsuit})=0$,
	where $x^{\diamondsuit}$ is defined in \eqref{eq-3.9}.
	For $w^{\diamondsuit}\in \mathbb{B}^{n}$  defined in \eqref{eq-3.9}, set
	$$r=|\Phi(w^{\diamondsuit})|.
	$$
	Since $x^{\diamondsuit}\neq w^{\diamondsuit}$ and  $\Phi(x^{\diamondsuit})=0$, then $r\in(0,1)$.
	Choose a rotation $Q$ of $\mathbb R^n$
	with $Q(\Phi(w^{\diamondsuit}))=re_n$.
	Let $$\Psi(z)=\frac{2(e_n-z)}{|z-e_n|^2}-e_n$$
	for $z\in\mathbb B^n$.
	Then  $F=\Psi\circ Q\circ\Phi$ is a M\"obius transformation from \(\mathbb{B}^{n}\) onto \(\mathbb{H}^{n}\) which satisfies that
	\begin{equation}\label{eq-3.30}
		F(x^{\diamondsuit})=e_n\;\;\mbox{and}\;\; F(w^{\diamondsuit})=Re_n,
	\end{equation}
	where
	$$R=(1+r)/(1-r)>1.$$
	By \cite[Equations~(4.6) and (4.19)]{HKV},
	we obtain
	\begin{equation}\label{eq-3.31}
		\rho_{\mathbb B^n}(x^{\diamondsuit},w^{\diamondsuit})
		=\rho_{\mathbb H^n}(e_n,Re_n)=\log R.
	\end{equation}
	
	In the following, in order to estimate $\text{Mod} (\Gamma)$, we first show that for any $z=(z_{1},\ldots,z_{n})$ and $v=(v_{1},\ldots,v_{n})$ in $\mathbb H^n$,
	\begin{equation}\label{eq-3.32}
		\left|\log\frac{|v|}{|z|}\right|
		\leq\rho_{\mathbb H^n}(z,v).
	\end{equation}
	Indeed, since
	$$
	|z-v|\geq\big||z|-|v|\big|
	\;\;\mbox{and}\;\;
	z_nv_n\leq|z||v|,
	$$
	it follows from \eqref{eq-2.11} that
	\begin{align*}
		\cosh\rho_{\mathbb H^n}(z,v)
		=1+\frac{|z-v|^2}{2z_nv_n}
		\geq1+\frac{(|z|-|v|)^2}{2|z||v|}
		=\frac12\left(\frac{|z|}{|v|}+\frac{|v|}{|z|}\right)=\cosh\left(\left|\log\frac{|v|}{|z|}\right|\right).
	\end{align*}
	Since the function $\cosh s$ is strictly increasing
	on $ [0,\infty)$, we see that \eqref{eq-3.32} holds.
	
	To continue the proof, we set
	$$
	F(\Gamma)=\{F\circ\gamma:\gamma\in\Gamma\}.
	$$
	For every $\gamma\in\Gamma$,
	let
	$$
	\gamma^{\dag}:[\lambda,T]\to \mathbb{H}^{n}
	$$
	be a parametrization of $F\circ\gamma$ with
	\begin{equation}\label{eq-3.33}
		\gamma^{\dag}(\lambda)\in F(f^{-1}(E_\lambda))
		\;\;\mbox{and}\;\;
		\gamma^{\dag}(T)\in F(f^{-1}(E_T)),
	\end{equation}
	where $E_t$  with $t\in[\lambda,T]$ is defined in \eqref{eq-3.10}.
	By \eqref{eq-3.25}, \eqref{eq-3.30}, \eqref{eq-3.33} and the M\"obius invariance of the
	hyperbolic distance, we obtain
	\begin{align*}
		\rho_{\mathbb H^n}(e_n,\gamma^{\dag}(\lambda))
		=	\rho_{\mathbb B^n}(x^{\diamondsuit},F^{-1}(\gamma^{\dag}(\lambda)))
		\leq \frac{C_{11}}{2}\;\;\text{and}\;\;
		\rho_{\mathbb H^n}(Re_n,\gamma^{\dag}(T))
		=	\rho_{\mathbb B^n}(w^{\diamondsuit},F^{-1}(\gamma^{\dag}(T)))
		\leq \frac{C_{11}}{2}.
	\end{align*}
	This, together with  \eqref{eq-3.32}, shows that
	$$
	\left|\log|\gamma^{\dag}(\lambda)|\right|\leq \frac{C_{11}}{2}
	\;\;\mbox{and}\;\;
	\left|\log\frac{|\gamma^{\dag}(T)|}{R}\right|\leq \frac{C_{11}}{2},
	$$
	which imply that
	\begin{equation}\label{eq-3.34}
		|\gamma^{\dag}(\lambda)|\leq e^{C_{11}/2}
		\;\;\mbox{and}\;\;
		|\gamma^{\dag}(T)|\geq Re^{-C_{11}/2}.
	\end{equation}
	Notice that the assumption $\rho_{\mathbb B^n}(x^{\diamondsuit},w^{\diamondsuit})>C_{11}$ and \eqref{eq-3.31}
	guarantee that $e^{C_{11}/2}<Re^{-C_{11}/2}$.
	Let
	$$
	\mathcal R=\{z\in\mathbb H^n:
	e^{C_{11}/2}<|z|<Re^{-C_{11}/2}\}.
	$$
	Then \eqref{eq-3.34} and the continuity of $\gamma^{\dag}$
	guarantee that every path $\gamma^{\dag}\in F(\Gamma)$ intersects
	both spherical boundary components of $\mathcal R$.
	
	Next, we define a Borel-measurable function
	$\varrho_0:\mathbb R^n\to[0,\infty)$ by
	\begin{equation}\label{eq-3.35}
		\varrho_0(z)=
		\begin{cases}
			\displaystyle
			\frac{1}{|z|(\log R-C_{11})},
			&z\in\mathcal R,\\[6pt]
			0,&z\notin\mathcal R.
		\end{cases}
	\end{equation}
	Then we have the following claim.
	
	\begin{cl}\label{cl-3.1}
		$\varrho_0\in\mathcal F(F(\Gamma))$ (see  Section~\ref{subsec-2.3} for the definition of $\mathcal F(F(\Gamma))$).
	\end{cl}
	
	\medskip
	
	Indeed, for any locally rectifiable path
	$\gamma^{\dag}\in F(\Gamma)$,
	by \eqref{eq-3.34} and the continuity of $\gamma^{\dag}$,
	we know that the following two constants
	$$
	t_1=\min\{t\in[\lambda,T]:|\gamma^{\dag}(t)|=Re^{-C_{11}/2}\}
	$$
	and
	$$
	t_0=\max\{t\in[\lambda,t_1]:|\gamma^{\dag}(t)|=e^{C_{11}/2}\}
	$$
	are well-defined.
	Moreover,
	$$
	\lambda\leq t_0<t_1\leq T
	\;\;\mbox{and}\;\;
	\gamma^{\dag}((t_0,t_1))\subset\mathcal R.
	$$
	Since $\gamma^{\dag}$ is locally rectifiable, the subpath
	$\gamma^{\dag}|_{[t_0,t_1]}$ is rectifiable.
	Let $$l_0=l(\gamma^{\dag}|_{[t_0,t_1]})$$ and
	$
	\widetilde\gamma:[0,l_0]\to\mathbb H^n
	$
	be the arc-length parametrization of
	$\gamma^{\dag}|_{[t_0,t_1]}$ with $$\widetilde\gamma(0)=\gamma^{\dag}(t_0)\;\;\text{and}\;\;\widetilde\gamma(l_0)=\gamma^{\dag}(t_1).$$
	Set
	\begin{equation}\label{eq-3.36}
		h(s)=|\widetilde\gamma(s)|
	\end{equation}
	for $s\in[0,l_0]$.
	Then
	\begin{equation}\label{eq-3.37}
		h(0)=e^{C_{11}/2},\qquad h(l_0)=Re^{-C_{11}/2}\;\;\mbox{and}\;\; e^{C_{11}/2}<h(s)<Re^{-C_{11}/2}\quad(0<s<l_0).
	\end{equation}
	
	For any $s,u\in[0,l_0]$, since $\widetilde\gamma$
	is parametrized by arc length, we have that
	$$
	|h(s)-h(u)|
	\leq|\widetilde\gamma(s)-\widetilde\gamma(u)|
	\leq|s-u|,
	$$
	which implies that $h$ is a $1$-Lipschitz function
	on $[0,l_0]$.
	Hence $h$ is absolutely continuous on $[0,l_0]$
	and
	\begin{equation}\label{eq-3.38}|h'(s)|\leq1\end{equation}
	for almost every $s\in[0,l_0]$.
	Furthermore, since \eqref{eq-3.37} implies that $h(s)\geq e^{C_{11}/2}>0$ for every
	$s\in[0,l_0]$,
	it follows from the mean value theorem that for any $s,u\in[0,l_0]$,
	$$
	|\log h(s)-\log h(u)|\leq e^{-C_{11}/2}|h(s)-h(u)|\leq e^{-C_{11}/2}|s-u|.
	$$
	This shows that $\log h$ is a Lipschitz function on $[0,l_0]$, and hence, $\log h$ is also
	absolutely continuous on $[0,l_0]$.
	
	Since \eqref{eq-3.35}  and \eqref{eq-3.36} guarantee that
	$$
	\int_{\gamma^{\dag}}\varrho_0(z)\,ds(z)
	\geq\int_{\widetilde\gamma}\varrho_0(z)\,ds(z)
	=\int_{0}^{l_0}\varrho_0(\widetilde\gamma(s))\,ds
	=\frac1{\log R-C_{11}}\int_{0}^{l_0}\frac{ds}{h(s)},
	$$
	by   \eqref{eq-3.37} and \eqref{eq-3.38}, we obtain
	\begin{align*}
		\int_{\gamma^{\dag}}\varrho_0(z)\,ds(z)
		&	\geq\frac1{\log R-C_{11}}\int_{0}^{l_0}\frac{|h'(s)|}{h(s)}\,ds\\
		&\geq\frac1{\log R-C_{11}}\left|\int_{0}^{l_0}\frac{h'(s)}{h(s)}\,ds\right|
		=1.
	\end{align*}
	By the arbitrariness of  $\gamma^{\dag}$, we see that
	Claim \ref{cl-3.1}
	holds.
	
	\medskip
	
	Recall that $F$ is a M\"obius transformation from \(\mathbb{B}^{n}\) onto \(\mathbb{H}^{n}\).
	By the conformal invariance of modulus, \eqref{eq-2.3}, \eqref{eq-3.35}, Claim \ref{cl-3.1} and \cite[Equation (2.4)]{chen2018},
	we obtain
	\begin{align*}
		\operatorname{Mod}(\Gamma)
		&=\operatorname{Mod}(F(\Gamma))\leq\int_{\mathbb R^n}\varrho_0(z)^n\,dV_n(z)\\
		&=\int_{\mathcal R}
		\frac{1}{|z|^n(\log R-C_{11})^n}\,dV_n(z)\\
		&=\frac{\omega_{n-1}}{2(\log R-C_{11})^n}
		\int_{e^{C_{11}/2}}^{Re^{-C_{11}/2}}\frac{dt}{t}\\
		&=\frac{\omega_{n-1}}{2(\log R-C_{11})^{n-1}}.
	\end{align*}
	This, together with \eqref{eq-3.31}, shows that if $\rho_{\mathbb B^n}(x^{\diamondsuit},w^{\diamondsuit})>C_{11}$, then
	\begin{equation}\label{eq-3.39}
		\operatorname{Mod}(\Gamma)
		\leq
		\frac{\omega_{n-1}}
		{2(\rho_{\mathbb B^n}(x^{\diamondsuit},w^{\diamondsuit})-C_{11})^{n-1}}.
	\end{equation}

	\begin{step}\label{step-3.5}
		An  estimate for $\rho_{\mathbb B^n}
		\bigl(f^{-1}(y(\lambda)),f^{-1}(y(T))\bigr)$.
	\end{step}
	
	For the case $\rho_{\mathbb B^n}(x^{\diamondsuit},w^{\diamondsuit})>C_{11}$, the combination of
	\eqref{eq-2.4}, \eqref{eq-3.29} and \eqref{eq-3.39} yield that
	$$
	\mathfrak{S}(\theta_{0})\left(\log\frac T\lambda\right)^{1-n}
	=\operatorname{Mod}(\Gamma')
	\leq K^{n-1}\operatorname{Mod}(\Gamma)
	\leq\frac{K^{n-1}\omega_{n-1}}
	{2(\rho_{\mathbb B^n}(x^{\diamondsuit},w^{\diamondsuit})-C_{11})^{n-1}}.
	$$
	Since $T>\lambda$, we get that
	\begin{equation}\label{eq-3.40}
		\rho_{\mathbb B^n}(x^{\diamondsuit},w^{\diamondsuit})
		\leq K\left(\frac{\omega_{n-1}}{2\mathfrak{S}(\theta_{0})}\right)^{1/(n-1)}
		\log\frac T\lambda+C_{11}.
	\end{equation}
	
	For the remaining case, that is, $\rho_{\mathbb B^n}(x^{\diamondsuit},w^{\diamondsuit})\leq C_{11}$,
	obviously, \eqref{eq-3.40} holds true.

Now,   by	  \eqref{eq-3.4}, \eqref{eq-3.9} and \eqref{eq-3.40},
	we obtain
	$$
	\rho_{\mathbb B^n}
	\bigl(f^{-1}(y(\lambda)),f^{-1}(y(T))\bigr)
	\leq\kappa\log\frac{T}{\lambda}+C_{11},
	$$
	which is precisely \eqref{eq-3.8}, and hence, the lemma  is proved.
\end{proof}

\section{A relation between interior and radial boundary values}\label{sec-4} 
Based on  Lemmas \ref{lem-2.6}, \ref{lem-2.7} and   \ref{lem-3.1},
we establish a quantitative relation between the interior
values of the first coordinate function $f_1$ of a
$K$-quasiconformal mapping $f$ and its radial boundary
values $\upsilon_f$  (see  \eqref{eq-4.1}), together with an upper bound for the hyperbolic distance from 
a given interior point to an associated interior point (see \eqref{eq-4.2}).
This will enable us to estimate the non-tangential
maximal function of $f_1$ in terms of the
Hardy--Littlewood maximal function of $|\upsilon_f|^s$
in Lemma~\ref{lem-5.2}.
 
\begin{lem}\label{lem-4.1}
	Suppose that $f=(f_1,\dots,f_n)$ is a $K$-quasiconformal mapping from
	$\mathbb B^n$ $(n\geq2)$ onto $\Omega$,
	and  $f_1\in\mathbb H^p(\mathbb B^n,\mathbb R)$ with $p>(n-1)K$, and let  $s\in ((n-1)K,p)$.
	Then there exist constants
	$C_{12}=C_{12}(n,K,s )\in(0,1)$ and
	$C_{13}=C_{13}(n,K,s)>0$ such that for any
	$x\in\mathbb B^n$ with $f_{1}(x)>0$, there exist
	$t_x\in[f_{1}(x),\infty)$ and $w_{x}\in\mathbb B^n$ satisfying
	\begin{equation}\label{eq-4.1}
		\sigma\left(\left\{\xi\in S(w_{x}):
		\upsilon_{f}(\xi)\geq\frac{C_{12}t_x}{2}\right\}\right)
		\geq\frac12\sigma(S(w_{x}))
	\end{equation}
and	
\begin{equation}\label{eq-4.2}
		\rho_{\mathbb B^n}(x,w_{x})
		\leq\frac{s}{n-1}\log\frac{t_x}{f_{1}(x)}+C_{13}
	\end{equation}

\end{lem}

\begin{proof}
	We divide the proof of the lemma into  five steps.
	
\begin{step}\label{step-4.1}
	Construction of a  set $\mathcal E$.
\end{step}
	Fix $x\in\mathbb B^n$ with $f_{1}(x)>0$, and set
	\be\label{eq-4.3}
	\lambda=f_{1}(x)\;\;\mbox{and}\;\;
	b=(b_1,\ldots,b_n)=f(x)-\lambda e_1.
	\ee

	For any $t\geq \lambda$,
	by \eqref{eq-3.6},
	we know that
	\be\label{eq-4.4}
	y(t)=(y_{1}(t),\ldots,y_{n}(t))=b+t e_{1},
	\ee
	and thus,
	\be\label{eq-4.5} y(\lambda)=f(x)
	\;\;\mbox{and}\;\; y_1(t)=t.
	\ee
	
	For any $p\in ((n-1)K,\infty)$ and $s\in ((n-1)K,p)$, set
	\be\label{eq-4.6}\kappa_{s}=s/(n-1).\ee
	Obviously, $\kappa_{s}>K$.
	
	Let 
	\be\label{eq-4.7}
	\mathcal E=\{t\geq\lambda:~\mbox{there exists}~ q=(q_{1},\ldots,q_{n})\in\partial\Omega~\mbox{with}~
	q_1\geq C_{14}t~\mbox{and}~ |q-y(t)|\leq4t\}
	\ee
where
\be\label{eq-4.8}C_{14}=C_{10}(n,K,\kappa_{s})\in(0,1/4)\ee
and $C_{10}$ is defined in \eqref{eq-3.5}.	
	
	Then we have the following claim.
	
		\begin{cl}\label{cl-4.1}
		$
		\mathcal E\not=\emptyset.$
	\end{cl}
	
	Suppose on the contrary that  $\mathcal E=\emptyset$.
	We first show that
	$$
	y([\lambda,\infty))\subset\Omega.
	$$
	
	Otherwise, let
		$$
		t_1=\inf\{t\geq\lambda:y(t)\notin\Omega\}.
		$$
	Since $y(\lambda)=f(x)\in\Omega$ and $\Omega$ is open, we have
	$$\lambda<t_1<\infty.$$ By the continuity of $y$ and closedness of the
	complement of $\Omega$, it follows that
	$$
	y([\lambda,t_1))\subset\Omega\;\;\mbox{and}\;\; y(t_1)\in\partial\Omega.
	$$
	
	Set $q=(q_1,\ldots,q_n)=y(t_1)$.
	Then
	$$
	y_1(t_1)=t_1>C_{14}t_1\;\;\text{and}\;\;|y(t_1)-y(t_1)|=0.
	$$
	It follows from \eqref{eq-4.7} that $t_1\in\mathcal E$.
	But this is a contradiction since
	$\mathcal E=\emptyset$. Therefore,
	\be\label{eq-4.9}
	y(t)\in\Omega \;\;\text{ for all } t\geq\lambda.\ee
	
	For $t\geq\lambda$, put
	\be\label{eq-4.10}
	x_t=f^{-1}(y(t))\in \mathbb{B}^{n}.\ee
	Then \eqref{eq-4.4} and \eqref{eq-4.5} give  that $x_\lambda=x$
	and $f_{1}(x_t)=t$. 
	Since $\mathcal{E}=\emptyset$,  by  \eqref{eq-4.3}, \eqref{eq-4.4}, \eqref{eq-4.9}, \eqref{eq-4.10}
	and Lemma \ref{lem-3.1}, we find that there exists a constant $C_{15}$ such that
	\be\label{eq-4.11}
	\rho_{\mathbb B^n}(x,x_t)
	=\rho_{\mathbb B^n}(x_{\lambda},x_t)=\rho_{\mathbb B^n}(f^{-1}(y(\lambda)),f^{-1}(y(t)))
	\leq  \kappa_{s}\log\frac t\lambda+C_{15},
	\ee
where
\be\label{eq-4.12}C_{15}=C_{11}(n,K,\kappa_{s}),\ee
 $C_{11}$ and $\kappa_{s}$ are defined in \eqref{eq-3.5} and \eqref{eq-4.6}, respectively.
	It follows from \eqref{eq-2.22} and \eqref{eq-4.11} that
	\be\label{eq-4.13}
	1-|x_t|\geq(1-|x|)e^{-\rho_{\mathbb B^n}(x,x_t)}
	\geq e^{-C_{15}}(1-|x|)
	\left(\frac\lambda t\right)^{s/(n-1)}.
	\ee
	Notice that \eqref{eq-4.10} and \eqref{eq-4.4} show that
	\be\label{eq-4.14}
	f_{1}(x_{t})= y_{1}(t)=t.
	\ee
	
	By \eqref{eq-4.13}, \eqref{eq-4.14}  and  Lemma~\ref{lem-2.6}, we get
	\begin{align*}
		C_{5}\|f_{1}\|_{\mathbb{H}^p(\mathbb B^n,\mathbb R)}^p
		&\geq(1-|x_t|)^{n-1}|f_{1}(x_t)|^p\geq e^{-(n-1)C_{15}}
		(1-|x|)^{n-1}\left(\frac\lambda t\right)^s t^p\\
		&=e^{-(n-1)C_{15}}
		(1-|x|)^{n-1}\lambda^s t^{p-s}.
	\end{align*}
	
	Since $x$ and $\lambda>0$ are fixed and $p>s$,
	we see that the right-hand side of the above inequality
	is unbounded as $t\to\infty$.
	This contradicts the assumption that
	$f_{1}\in\mathbb H^p(\mathbb B^n,\mathbb R)$.
	Therefore,
 $$\mathcal E\ne\emptyset,$$ and hence, the set $\mathcal E$ is our needed.

	\begin{step}\label{step-4.2}
	An estimate for the quantity $\rho_{\mathbb B^n}(x,f^{-1}(y(t_0)))$, 
	where $t_0=\inf\mathcal E$.   
\end{step}

 From Claim \ref{cl-4.1}, we see that $\mathcal E\ne\emptyset$.
	Hence for each positive
integer $j$, there exists $t_j\in\mathcal E$ such that
\be\label{eq-4.15}
t_0\leq t_j<t_0+1/j.
\ee
	By \eqref{eq-4.7}, there exists a point
	$q^{(j)}=(q_1^{(j)},\ldots,q_n^{(j)})\in\partial\Omega$
	such that
	\be\label{eq-4.16}
	q_1^{(j)}\geq C_{14}t_j
	\;\;\mbox{and}\;\;
	|q^{(j)}-y(t_j)|\leq4t_j.
	\ee
	
	Since \eqref{eq-4.4} and \eqref{eq-4.15}--\eqref{eq-4.16} imply that
	$$
	|q^{(j)}|\leq|q^{(j)}-y(t_j)|+|y(t_j)|\leq |b|+5t_j\leq |b|+5(t_0+1),
	$$
	the sequence $\{q^{(j)}\}$ is bounded.
	By the closedness of $\partial\Omega$ and the fact that  $\{q^{(j)}\}\subset \partial\Omega$,
	we find that there exists a subsequence $\{q^{(j_{k})}\} \subset \{q^{(j)} \}$ converges to some point $q=(q_{1},\ldots,q_{n})\in\partial\Omega$, i.e.,
	\be\label{eq-4.17}\lim_{k\rightarrow\infty}q^{(j_{k})}=q.
\ee

	Since $$\lim_{j\rightarrow\infty}y(t_j)=y(t_0),$$
	we obtain from \eqref{eq-4.15}$-$\eqref{eq-4.17} that
	\be\label{eq-4.18}
	q_{1}=\lim_{k\rightarrow\infty}q_{1}^{(j_{k})}
	\geq C_{14}\lim_{k\to\infty}t_{j_{k}}=C_{14}t_0
	\,\,\mbox{and}\,\,
	|q-y(t_0)|=\lim_{k\to\infty}|q^{(j_{k})}-y(t_{j_{k}})|\leq4\lim_{k\to\infty}t_{j_{k}}=4t_0.
	\ee
 This, together with \eqref{eq-4.7}, shows that $t_0\in\mathcal E$. Recall that $t_0=\inf\mathcal E$. Then
	\be\label{eq-4.19}t_0=\min\mathcal E.
\ee
	
\begin{cl}\label{cl-4.2}
	$y([\lambda,t_0])\subset\Omega$.
	\end{cl}
Suppose on the contrary that $y([\lambda,t_0])\not\subset\Omega$. Let $$
	t_1=\inf\{t\in[\lambda,t_0]:y(t)\notin\Omega\}.
	$$
	Since $y(\lambda)\in\Omega$ and $\Omega$ is open, we have
	$\lambda<t_1\leq t_0$. By the continuity of $y$ and the closedness of the
	complement of $\Omega$, we obtain
	$y([\lambda,t_1))\subset\Omega$ and $y(t_1)\in\partial\Omega$.
Choose $$t\in(\max\{\lambda,t_1/5\},t_1).$$
	Then
	$$
	y_{1}(t_1)=t_1>C_{14}t\;\;\text{and}\;\; |y(t_1)-y(t)|=t_1-t<4t.
	$$
	Taking $q=y(t_1)$ in \eqref{eq-4.7} and using the above inequalities, we obtain $t\in\mathcal E$.
However, since $t<t_1\leq t_0=\min\mathcal E$, we have $t\notin\mathcal E$. This contradiction proves the claim.
\medskip
	
	If $t_0>\lambda$, then for each $T\in[\lambda,t_0)$,
  \eqref{eq-4.19} implies that $ T\notin\mathcal E$.
  Thus,
  \be\label{eq-4.20}
  [\lambda,T]\cap \mathcal E=\emptyset.\ee
  
Since Claim \ref{cl-4.2} gives  that
$$
	y([\lambda,T])\subset\Omega,
$$
it follows from Lemma \ref{lem-3.1}, \eqref{eq-4.5}, \eqref{eq-4.7} and \eqref{eq-4.20} that
	\begin{equation}\label{eq-4.21}
	\rho_{\mathbb B^n}(x,f^{-1}(y(T)))
=\rho_{\mathbb{B}^{n}}\bigl(f^{-1}(y(\lambda)),f^{-1}(y(T))\bigr)
	\leq\kappa_{s}\log\frac{T}{\lambda}+C_{15}=\frac{s}{n-1}\log\frac{T}{\lambda}+C_{15},
\end{equation}
where $C_{15}$ is defined in \eqref{eq-4.12}.
	Since Claim \ref{cl-4.2} guarantees that $y(t_0)\in\Omega$ and  $f^{-1}$ is continuous in $\Omega$, we know that
		$$\lim_{T\to t_0^-}f^{-1}(y(T))=f^{-1}(y(t_0)),$$
and thus, it follows from \eqref{eq-4.21} that
	\begin{equation}\label{eq-4.22}
		\rho_{\mathbb B^n}(x,f^{-1}(y(t_0)))
=\lim_{T\to t_0^-}\rho_{\mathbb B^n}(x,f^{-1}(y(T)))
		\leq\frac{s}{n-1}\log\frac{t_0}{\lambda}+C_{15}.
	\end{equation}
	Notice that if $t_0=\lambda$, then
	$f^{-1}(y(t_0))=f^{-1}(y(\lambda))=x$. This ensures that
	\eqref{eq-4.22} holds in this case as well.

\begin{step}\label{step-4.3}
Choice of a point $y^{\ast}$ near the boundary $\partial\Omega$.
\end{step}
Let $q=(q_1,\ldots,q_n)\in\partial\Omega$ be the point defined in \eqref{eq-4.17}
satisfying \eqref{eq-4.18} and  $C_7=C_7(n,K)>1$
be the constant in Lemma~\ref{lem-2.7}.
Set 
	\begin{equation}\label{eq-4.23}C_{16}=:C_{14}/(4C_{7})\end{equation}  and define $z:[0,1]\to\mathbb R^n$ by
	\begin{equation}\label{eq-4.24}
z(\tau)=(z_{1}(\tau),\ldots,z_{n}(\tau))=(1-\tau)y(t_0)+\tau q,
\end{equation}
where $C_{14}$ is defined in \eqref{eq-4.8}.
Obviously, the function
	\begin{equation}\label{eq-4.25}
g(\tau)=:\operatorname{dist}(z(\tau),\partial\Omega)
\end{equation}
is continuous and satisfies $g(1)=0$. Thus the set
$\{\tau\in[0,1]:g(\tau)\leq C_{16}t_0\}$ is nonempty and compact,
where $t_{0}$ is defined in \eqref{eq-4.19}.
Let
	\begin{equation}\label{eq-4.26}
\tau_0=\min\{\tau\in[0,1]:g(\tau)\leq C_{16}t_0\}\,\,\mbox{and}\,\,
y^{\ast}=(y_1^{\ast},\ldots,y_n^{\ast})=z(\tau_0).
\end{equation}
Then we have the following claim.

\begin{cl}\label{cl-4.3}
$y^{\ast}_{1}\geq C_{14}t_0$ and $
\operatorname{dist}(y^{\ast},\partial\Omega)\leq C_{16}t_0.
$
\end{cl}

To prove the claim, we first show that
\begin{equation}\label{eq-4.27}z([0,\tau_0])\subset\Omega.\end{equation}
If $\tau_0=0$, obviously, \eqref{eq-4.24} gives that
\begin{equation}\label{eq-4.28}z(0)=y(t_0)\in\Omega.\end{equation}
If $\tau_0>0$,
then \eqref{eq-4.26} shows that
\begin{equation}\label{eq-4.29}g(\tau)>C_{16}t_0\end{equation}
 for $0\leq\tau<\tau_0$.
By  \eqref{eq-4.26}, \eqref{eq-4.29} and the continuity of $g$, we have
 $$
C_{16}t_0\leq\lim_{\tau\to\tau_0^-}
g(\tau)
=g(\tau_{0})\leq C_{16}t_0.
$$
Hence $g(\tau_0)=C_{16}t_0$. This, together with \eqref{eq-4.29}, shows that
\begin{equation}\label{eq-4.30}
g(\tau)=\operatorname{dist}(z(\tau),\partial\Omega)\geq C_{16}t_0>0\qquad(0\leq\tau\leq\tau_0).
\end{equation}
Since \eqref{eq-4.24} guarantees that $z$ is continuous, we see that $z([0,\tau_0])$
is connected. Furthermore, it follows from
\eqref{eq-4.30} that
\begin{equation}\label{eq-4.31}
z([0,\tau_0])\cap\partial\Omega=\emptyset.
\end{equation}
Notice that
$$
\mathbb R^n\setminus\partial\Omega
=\Omega\cup(\mathbb R^n\setminus\overline{\Omega}),
$$
where $\Omega$ and $\mathbb R^n\setminus\overline{\Omega}$
are disjoint open sets.
By the connectedness of $z([0,\tau_0])$ and \eqref{eq-4.31}, we get
$$
z([0,\tau_0])\subset\Omega
\quad\text{or}\quad
z([0,\tau_0])\subset\mathbb R^n\setminus\overline{\Omega}.
$$
Since Claim \ref{cl-4.2} and \eqref{eq-4.24} guarantee that
$z(0)=y(t_0)\in\Omega$, we obtain
\begin{equation}\label{eq-4.32}
	z([0,\tau_0])\subset\Omega.
\end{equation}
Combining \eqref{eq-4.28} and
\eqref{eq-4.32}, we obtain \eqref{eq-4.27}.

Since $C_{14} \in(0,1/4)$, it follows
from \eqref{eq-4.18} and \eqref{eq-4.24} that for every $\tau\in[0,1]$,
$$
 z_1(\tau)=(1-\tau)t_0+\tau q_1
\geq(1-\tau)C_{14}t_0+\tau C_{14}t_0=C_{14}t_0.
$$
This, together with \eqref{eq-4.25} and \eqref{eq-4.26},
shows that
$$y^{\ast}_{1}=z_{1}(\tau_{0})\geq C_{14}t_0
\;\;\text{and}\;\;
\operatorname{dist}(y^{\ast},\partial\Omega)
=\operatorname{dist}(z(\tau_{0}),\partial\Omega)
=g(\tau_{0})\leq C_{16}t_0.
$$
Hence Claim~\ref{cl-4.3} holds.

\begin{step}\label{step-4.4}
 Proof of \eqref{eq-4.2}.
\end{step}

 Let 
\begin{equation}\label{eq-4.33}
w^{*}=f^{-1}(y^{\ast}),
\end{equation}
 where $y^{\ast}$ is defined in \eqref{eq-4.26}.

If $y^{\ast}= y(t_0)$, then \eqref{eq-4.33} gives that
$$\rho_{\mathbb B^n}(x,w^{*})=\rho_{\mathbb B^n}(x,f^{-1}(y^{\ast}))=\rho_{\mathbb B^n}(x,f^{-1}(y(t_0)))+\rho_{\mathbb B^n}(f^{-1}(y(t_0)),w^{*}),$$
where
$$\rho_{\mathbb B^n}(f^{-1}(y(t_0)),w^{*})=0 .$$

In the following, we will establish an upper estimate for the hyperbolic distance
$\rho_{\mathbb B^n}(x,w^{*})$ under the assumption that $y^{\ast}\ne y(t_0)$.
For this, we will first estimate  the quantity $\rho_{\mathbb B^n}(f^{-1}(y(t_0)),w^{*})$.
 
In fact, if  
$y^{\ast}\ne y(t_0)$, then it follows from \eqref{eq-4.24} and \eqref{eq-4.26} that
$$z(\tau_0)=y^{\ast} \ne y(t_0) =z(0),$$
which, together with \eqref{eq-4.26}, shows that
$$\tau_0>0.$$
Set
\begin{equation}\label{eq-4.34}
 J=[y(t_0),y^{*}]=z([0,\tau_0]).
 \end{equation}
By 
\eqref{eq-4.27} and \eqref{eq-4.30}, 
\begin{equation}\label{eq-4.35}
 J\subset\Omega\;\;\text{and}\;\;
\operatorname{dist}(J,\partial\Omega)
\geq C_{16}t_0 .
 \end{equation}
Moreover, by \eqref{eq-4.18}, \eqref{eq-4.24}, \eqref{eq-4.26} and \eqref{eq-4.34},
we have
\begin{equation}\label{eq-4.36}
\operatorname{diam}J=|z(0)-z(\tau_0)|=\tau_0|q-y(t_0)|\leq4t_0. 
 \end{equation}
Since $f^{-1}(J)$ is a continuum containing $f^{-1}(y(t_0))$ and
$w^{*}$, Lemmas~\ref{lem-2.1} and \ref{lem-2.3} yield that
\begin{equation}\label{eq-4.37}
C_{1}\rho_{\mathbb B^n}(f^{-1}(y(t_0)),w^{*}) 
\leq\operatorname{cap}(\mathbb B^n,f^{-1}(J))\leq K\operatorname{cap}(\Omega,J).
 \end{equation}

\begin{cl}\label{cl-4.4}
$\operatorname{cap}(\Omega,J)
\leq |\mathbb B^n|\left(1+\frac{8}{C_{16}}\right)^n.
$
\end{cl}

To prove the claim,  we define
\begin{equation}\label{eq-4.38}
W(z)=\max\left\{0,1-\frac{2\operatorname{dist}(z,J)}{C_{16}t_0}\right\},
\qquad z\in\mathbb R^n.
\end{equation}
Then $W\equiv1$ on $J$, and $\operatorname{supp}W$ lies in the closed
$C_{16}t_0/2$-neighborhood of $J$. For every
$z\in\operatorname{supp}W$, choose $$a_{z}\in J \subset\Omega$$ with
\begin{equation}\label{eq-4.39}
|z-a_{z}|=\operatorname{dist}(z,J)\leq C_{16}t_0/2.
\end{equation}
Notice that \eqref{eq-4.35} implies that
$$\operatorname{dist}(a_{z},\partial\Omega)\geq C_{16}t_0.$$ 
Then 
\begin{equation}\label{eq-4.40}z\in \mathbb B^n(a_{z},C_{16}t_0)\subset \Omega.\end{equation}
Moreover,
\begin{equation}\label{eq-4.41}
\operatorname{dist}(z,\partial\Omega)
\geq\operatorname{dist}(a_{z},\partial\Omega)-|z-a_{z}|
\geq C_{16}t_0/2.
\end{equation}
Since $a_{z},y(t_0)\in J$, we infer from \eqref{eq-4.36} that
\begin{equation}\label{eq-4.42}
|a_{z}-y(t_0)|\leq\operatorname{diam}J\leq4t_0.
\end{equation}

Combining \eqref{eq-4.39} and \eqref{eq-4.42} gives that
for every
$z\in\operatorname{supp}W$, 
$$
|z -y(t_0)|\leq |z-a_{z}|+|a_{z}-y(t_0)|\leq (4+C_{16}/2)t_0,
$$
and so,
\begin{equation}\label{eq-4.43}
|\operatorname{supp}W|
\leq\left|\overline{\mathbb B^n(y(t_0),(4+C_{16}/2)t_0)}\right|
=|\mathbb B^n|(4+C_{16}/2)^nt_0^n.
\end{equation}
From \eqref{eq-4.40} and \eqref{eq-4.41}, we know that
$$  \operatorname{supp}W\subset\Omega\;\;\text{and}\;\;
 \operatorname{supp}W\subset \{x\in \mathbb{R}^{n}:\operatorname{dist}(x,\partial\Omega)\geq  C_{16}t_0/2\},$$
which yields that  $$\operatorname{supp}W\Subset\Omega.$$

Since the functions  $z\mapsto\operatorname{dist}(z,J)$ and
$s\mapsto\max\{0,s\}$ are both
$1$-Lipschitz,
we see that $W$ defined in \eqref{eq-4.38}
 is also Lipschitz with constant at most
$2/(C_{16}t_0)$. By Rademacher's theorem
(see \cite[Theorem~3.2]{EG}), $$|\nabla W|\leq2/(C_{16}t_0)$$
almost everywhere in $\mathbb{R}^{n}$. 
Then Lemma~\ref{lem-2.2} and \eqref{eq-4.43} show that
\begin{align*}
\operatorname{cap}(\Omega,J)
&\leq\int_\Omega|\nabla W(z)|^n\,dV_n(z)
\leq\left(\frac{2}{C_{16}t_0}\right)^n|\operatorname{supp}W|\\
&\leq\left(\frac{2}{C_{16}t_0}\right)^n
|\mathbb B^n|(4+C_{16}/2)^nt_0^n
=|\mathbb B^n|\left(1+\frac{8}{C_{16}}\right)^n,
\end{align*}
and so, Claim~\ref{cl-4.4} holds.

Combining \eqref{eq-4.37}  and Claim~\ref{cl-4.4}, we find that
\begin{align}\label{eq-4.44}
\rho_{\mathbb B^n}(f^{-1}(y(t_0)),w^{*})
\leq  \frac{K|\mathbb B^n|}{C_{1}}\left(1+\frac{8}{C_{16}}\right)^n,
\end{align}
where $C_{16}$ is defined in \eqref{eq-4.23}. If $y^{*}=y(t_0)$, then $w^{*}=f^{-1}(y(t_0))$, and hence
$$
\rho_{\mathbb B^n}(f^{-1}(y(t_0)),w^{*})=0.
$$
Thus, \eqref{eq-4.44} also holds in this case.
Now,  
\eqref{eq-4.22}, \eqref{eq-4.44} and the triangle inequality give that
\begin{align}\label{eq-4.45}
	\rho_{\mathbb B^n}(x,w^{*})
	&\leq \rho_{\mathbb B^n}(x,f^{-1}(y(t_0)))
	+\rho_{\mathbb B^n}(f^{-1}(y(t_0)),w^{*})\\\nonumber
	&\leq\frac{s}{n-1}\log\frac{t_0}{\lambda}+C_{15}+\frac{K|\mathbb B^n|}{C_{1}}\left(1+\frac{32C_{7}}{C_{14}}\right)^n,
\end{align}
where $C_{15}$ is from \eqref{eq-4.12}. 
Recall that \eqref{eq-4.3} and \eqref{eq-4.6} imply  that $\lambda=f_{1}(x)$ and $\kappa_{s}=s/(n-1)$.
Take
\begin{align}\label{eq-4.46}
w_{x}=w^{*},\;t_x=t_{0}\;\;\text{and}\;\;C_{13}=C_{15}+\frac{K|\mathbb B^n|}{C_{1}}\left(1+\frac{32C_{7}}{C_{14}}\right)^n .
\end{align}
Then  \eqref{eq-4.2} follows from \eqref{eq-4.45}.

\begin{step}\label{step-4.5}
Proof of \eqref{eq-4.1}.
\end{step}

Let $E_{w^*}\subset S(w^*)$ be the set provided by Lemma~\ref{lem-2.7}.
 By \eqref{eq-2.54}, 
\begin{align}\label{eq-4.47}\sigma(E_{w^*})\geq\tfrac12\sigma(S(w^*)).
\end{align}
 Since \eqref{eq-4.33} implies that $f(w^{*})=y^{\ast}$, 
 then we conclude from \eqref{eq-2.49}, \eqref{eq-4.23}  and Claim~\ref{cl-4.3} that for every $\xi\in E_{w^*}$,
$$
|f^*(\xi)-y^{\ast}|
\leq C_7\operatorname{dist}(y^{\ast},\partial\Omega)
\leq C_7 C_{16}t_0 =\frac{C_{14}t_0 }{4}.
$$
Using   Claim~\ref{cl-4.3} again, we have
\begin{align}\label{eq-4.48}
\upsilon_{f}(\xi)=\langle f^*(\xi),e_1\rangle
\geq y^{\ast}_{1}-|f^*(\xi)-y^{\ast}|
\geq\frac{3C_{14}t_0}{4}\geq\frac{C_{14}t_0}{2} .
\end{align}
Take $C_{12}=C_{14}$.
It follows from \eqref{eq-4.46}  and  \eqref{eq-4.48} that
	\begin{equation*} 
 E_{w^*}\subset\left\{\xi\in S(w_{x}):
		\upsilon_{f}(\xi)\geq\frac{C_{12}t_x}{2}\right\} .
	\end{equation*}
This, together with \eqref{eq-4.47}, shows that   \eqref{eq-4.1} holds.
\end{proof}



\section{Proof of   Theorem~\ref{thm-1.1}(1)}\label{sec-5}
The aim of this section is to prove Theorem~\ref{thm-1.1}(1).
Before the proof of Theorem~\ref{thm-1.1}(1),  we shall give a  sufficient condition for   quasiconformal mappings $f\in \mathbb H^p(\mathbb B^n,\mathbb R^n)$  in terms of the
non-tangential maximal function of   $f_{1}$, where $f=(f_{1},\ldots,f_{n})$.

\begin{lem}\label{lem-5.1}
	Let $n\geq2$, $K\geq1$, and $0<p<\infty$. Assume that 
	$f=(f_1,\ldots,f_n)$ is a $K$-quasiconformal mapping of $\mathbb B^n$
	into $\mathbb R^n$ and that
	$N_7(f_1-f_1(0))\in L^p(\mathbb S^{n-1},\mathbb R)$, where $N_7(\cdot)$ is defined in \eqref{eq-2.13}.
	Then there exists a constant $C_{17}=C_{17}(n,K,p)>0$ such that
	\begin{equation}\label{eq-5.1}
		\|f-f(0)\|_{\mathbb H^p(\mathbb B^n,\mathbb R^n)}
		\leq C_{17}\|N_7(f_1-f_1(0))\|_{L^p(\mathbb S^{n-1},\mathbb R)}.
	\end{equation}
\end{lem}

\begin{proof}
	For every $x\in \mathbb B^n$, set 
	\begin{equation}\label{eq-5.2}g(x)=f(x)-f(0).\end{equation}
	Then $g(0)=0$ and $g_1(x)=f_1(x)-f_1(0)$.
	Because for almost every $x\in \mathbb B^n$,
	$$Dg(x)=Df(x)\;\;\text{and}\;\;J_g(x)=J_f(x),$$
	we know that $g$ is
	$K$-quasiconformal.
	In the following, we shall apply \cite[Lemma~5.5]{AK} to obtain \eqref{eq-5.1}.
	For this,  we need  an upper bound for the quantity
	$\sup_{x\in\Gamma_3(\zeta)}\operatorname{dist}(g(x),\partial g(\mathbb B^n))$
	as formulated in \eqref{eq-5.7} below.

	For any $x\in  \mathbb B^n$,	we see from Lemma~\ref{lem-A}  that
	\begin{align} \label{eq-5.3}
		\mathbb B^n(g(x),C_{9}^{-1}\operatorname{dist}(g(x),\partial g(\mathbb B^n)))\subset g\big(\mathbb B^n(x,(1-|x|)/2)\big).
	\end{align}
	Notice that for each $t\in\mathbb R$ with
	$|t-g_1(x)|<C_{9}^{-1}\operatorname{dist}(g(x),\partial g(\mathbb B^n))$,
	the point $g(x)+(t-g_1(x))e_1$ belongs to
	$\mathbb B^n(g(x),C_{9}^{-1}\operatorname{dist}(g(x),\partial g(\mathbb B^n)))$.
	Combining this fact with \eqref{eq-5.3} gives that
	\begin{align*}
		\{g(x)+(t-g_1(x))e_1: t\in\mathbb R,\ 
		|t-g_1(x)|<C_{9}^{-1}\operatorname{dist}(g(x),\partial g(\mathbb B^n))\}
		\subset g\big(\mathbb B^n(x,(1-|x|)/2)\big),
	\end{align*}
	which implies that
	\begin{align*} 
		& \{t : |t-g_1(x)|< C_{9}^{-1}\operatorname{dist}(g(x),\partial g(\mathbb B^n))\}\\
		&= \{g_{1}(x)+(t-g_1(x)) : |t-g_1(x)|< C_{9}^{-1}\operatorname{dist}(g(x),\partial g(\mathbb B^n))\}\\
		&\subset g_{1}\big(\mathbb B^n(x,(1-|x|)/2)\big).
	\end{align*}
	Therefore,  for any $x\in  \mathbb B^n$,
	\begin{align}  \label{eq-5.4}
		\sup \{|g_1(y)|:y\in \mathbb B^n(x,(1-|x|)/2) \}
		&\geq \sup \{|t|:|t-g_1(x)|<C_{9}^{-1}\operatorname{dist}(g(x),\partial g(\mathbb B^n))\}\\\nonumber
		&=|g_1(x)|+C_{9}^{-1}\operatorname{dist}(g(x),\partial g(\mathbb B^n))\\\nonumber
		&\geq C_{9}^{-1}\operatorname{dist}(g(x),\partial g(\mathbb B^n)).
	\end{align}

	Fix $\zeta\in\mathbb S^{n-1}$ and $x\in\Gamma_3(\zeta)$,
	where $\Gamma_3(\zeta)$ is defined in \eqref{eq-2.12}.
	For every	$y\in \mathbb B^n(x,(1-|x|)/2)$, the triangle inequality gives that
	$$
	|y-\zeta|\leq |y-x|+|x-\zeta|\leq \tfrac72(1-|x|)$$
	and
	$$
	1-|y|\geq 1-|x|-|y-x|\geq\tfrac12(1-|x|).
	$$
	Hence $|y-\zeta|\leq7(1-|y|)$, which implies that
	\begin{align} \label{eq-5.5}\mathbb B^n(x,(1-|x|)/2)\subset\Gamma_7(\zeta).\end{align}
	
	Combining \eqref{eq-5.4} with \eqref{eq-5.5} gives
	\begin{equation}\label{eq-5.6}
		\operatorname{dist}(g(x),\partial g(\mathbb B^n))
		\leq C_{9} \sup \{|g_1(y)|:y\in \mathbb B^n(x,(1-|x|)/2) \}
		\leq C_{9}N_7(g_1)(\zeta),
	\end{equation}
	where  $\zeta\in\mathbb S^{n-1}$ and $x\in\Gamma_3(\zeta)$.
	By Lemma~\ref{lem-2.5}, \eqref{eq-5.2} and the
	hypothesis, we see that $N_7(g_1)$ is measurable and belongs to
	$L^p(\mathbb S^{n-1},\mathbb R)$. Then \eqref{eq-5.6} yields that
	for almost every $\zeta\in\mathbb S^{n-1}$,
	\begin{equation}\label{eq-5.7}
		\sup_{x\in\Gamma_3(\zeta)}\operatorname{dist}(g(x),\partial g(\mathbb B^n))
		\leq C_{9}N_7(g_1)(\zeta).
	\end{equation}
	
	Notice that $g(0)=0$ and that $\Gamma_3(\zeta)$
	agrees with the approach region $\Gamma(\zeta)$ defined in
	\cite[p. 21]{AK}.
	Hence it follows from \eqref{eq-5.7} and \cite[Lemma~5.5]{AK}
	that there exists
	a constant $C_{18}=C_{18}(n,K,p)>0$ such that
	$$
	\int_{\mathbb S^{n-1}}|g^*(\zeta)|^p\,d\sigma(\zeta)
	\leq C_{18}
	\int_{\mathbb S^{n-1}}N_7(g_1)(\zeta)^p\,d\sigma(\zeta).
	$$
	This, together with
	\cite[Theorem~4.1]{AK}, gives that there exists a constant $C_{19}=C_{19}(n,K,p)>0$ such that
	\begin{align}\label{eq-5.8}
		\|g\|_{\mathbb H^p(\mathbb B^n,\mathbb R^n)}
		\leq C_{19}\|g^*\|_{L^p(\mathbb S^{n-1},\mathbb R^n)}
		\leq  C_{19}(C_{18})^{1/p}\|N_7(g_1)\|_{L^p(\mathbb S^{n-1},\mathbb R)}.
	\end{align}
	Recalling that $g=f-f(0)$ and
	$g_1=f_1-f_1(0)$.
	By taking $$C_{17}=C_{19}(C_{18})^{1/p}$$ in \eqref{eq-5.8},  we obtain
	\eqref{eq-5.1}.
\end{proof}

Next, based on Lemmas \ref{lem-2.5} and \ref{lem-4.1}, we establish  an upper bound   on the non-tangential maximal
function $N_a(f_1)$ in terms of  $\upsilon_{f}$,  where $\upsilon_{f}$ is defined in \eqref{eq-1.2}.

\begin{lem}\label{lem-5.2}
	Assume that  $f=(f_{1},\ldots,f_{n})$  is a $K$-quasiconformal mapping from
	$\mathbb{B}^{n}$ $(n\geq2)$ onto $\Omega$, and that
	$f_{1}\in\mathbb{H}^{p}(\mathbb{B}^{n},\mathbb{R})$ with
	$p\in((n-1)K,\infty)$. Let $s\in((n-1)K,p)$ and $a>1$.
	Then there exists a constant $C_{20}=C_{20}(n,K,s,a)>0$ such that
	\begin{equation}\label{eq-5.9}
		N_{a}(f_{1})(\zeta)\leq C_{20}\big(\mathcal{M}(|\upsilon_{f}|^{s})(\zeta)\big)^{1/s}
	\end{equation}
	for a.e.\ $\zeta\in\mathbb{S}^{n-1}$,  where  
	$N_{a}(\cdot)$ is defined in \eqref{eq-2.13} and
	$\mathcal{M}(\cdot)$ is defined in \eqref{eq-2.15}.	
\end{lem}

\begin{proof}
	Fix a sequence $\{r_j\}_{j=1}^{\infty}\subset(0,1)$ with $r_j=1+o(1)$ as $j\to\infty$. By the definition of radial limits in  \eqref{eq-1.2}, for every $\xi\in\mathbb S^{n-1}\setminus\mathcal{N}$,
	$$
	\upsilon_{f}(\xi)=\lim_{j\to\infty}f_1(r_j\xi).
	$$
	Since each function $\xi\mapsto f_1(r_j\xi)$ is continuous on $\mathbb S^{n-1}$, it follows from \cite[Theorem 1.14]{Rudin} that $\upsilon_{f}$ is measurable on $\mathbb S^{n-1}\setminus\mathcal{N}$. By the definition of $\upsilon_{f}$ on $\mathcal{N}$ and the fact that $\sigma(\mathcal{N})=0$, we see that $\upsilon_{f}$ is measurable on $\mathbb S^{n-1}$ and for almost every $\xi\in\mathbb S^{n-1}$,
	$$
	\upsilon_{f}(\xi)=\lim_{r\to1^-}f_1(r\xi).
	$$
	Since  $s<p$, H\"older's inequality and Fatou's lemma (see
	\cite[Lemma~1.28]{Rudin}) give that
	$$
	\int_{\mathbb S^{n-1}}|\upsilon_{f}(\xi)|^s\,d\sigma(\xi)
	\leq\left(\int_{\mathbb S^{n-1}}|\upsilon_{f}(\xi)|^p\,d\sigma(\xi)\right)^{\frac{s}{p}}
	\leq \liminf_{r\rightarrow1^{-}}\left( \int_{\mathbb S^{n-1}}|f_{1} (r\xi)|^p\,d\sigma(\xi)\right)^{\frac{s}{p}}
	\leq\|f_{1}\|_{\mathbb{H}^p(\mathbb B^n,\mathbb R)}^s.
	$$
	Hence $|\upsilon_{f}|^s\in L^1(\mathbb S^{n-1},\mathbb R)$.
	Since $(\mathbb S^{n-1},|\cdot|,\sigma)$ is a doubling
	metric measure space (cf. \cite[Section 1.4]{Heinonen}),
	by  \cite[Equation (2.3)]{Heinonen}, there exists a constant  $C_{21}=C_{21}(n)>0$ such that  for every $\varrho>0$,
	$$
	\sigma\bigl(\{\zeta\in\mathbb S^{n-1}:\mathcal M(|\upsilon_{f}|^s)(\zeta)>\varrho\}\bigr)
	\leq\frac{C_{21}}{\varrho}\int_{\mathbb S^{n-1}}|\upsilon_{f}(\xi)|^s\,d\sigma(\xi).
	$$
	Letting $\varrho\to\infty$, we see that $\mathcal M(|\upsilon_{f}|^s)$ is finite almost
	everywhere.
	Let 
	$$\mathcal{U}=\{\zeta\in \mathbb S^{n-1}:\mathcal M(|\upsilon_{f}|^s)(\zeta)<\infty\}.$$
	Then 
	$\sigma(\mathcal{U})=1$.
	
	Then, we have the following claim.
	\begin{cl}\label{cl-5.1}
		For every $a>1$ and $\zeta\in\mathcal{U}$, there exists a constant $C_{22}=C_{22}(n,K,s,a)>0$ such that
		\begin{equation}\label{eq-5.10}
			|f_{1}(x)|\leq C_{22}\big(\mathcal M(|\upsilon_{f}|^s)(\zeta)\big)^{1/s}\;\; \text{for}\;\;x\in\Gamma_a(\zeta).
		\end{equation}
	\end{cl}
	
	For $x\in\Gamma_a(\zeta)$, if $f_{1}(x)=0$, obviously, 
	the claim holds.
	If  $f_{1}(x)\ne0$, we will divide   into two cases to prove Claim \ref{cl-5.1}.
	
	\begin{ca}\label{ca-5.1}
		Suppose that $ f_{1}(x)>0$.
	\end{ca}
	By Lemma~\ref{lem-4.1}, there exist
	$t_x\geq f_{1}(x)$ and $w_{x}\in\mathbb B^n$
	such that \eqref{eq-4.1} and \eqref{eq-4.2} hold.
	Let
	\begin{equation}\label{eq-5.11}
		\mathbf{E}=\left\{\xi\in S(w_{x}):
		\upsilon_{f}(\xi)\geq\frac{C_{12}t_{x}}{2}\right\}
	\end{equation}
	and
	\begin{equation}\label{eq-5.12}
		\mathbf{I}=I(\zeta,|w_{x}-\zeta|+3(1-|w_{x}|)),
	\end{equation}
	where $C_{12} $ is the constant
	in Lemma~\ref{lem-4.1}, and $I(\cdot,\cdot)$ and
	$S(\cdot)$ are defined in \eqref{eq-2.14}
	and \eqref{eq-2.27}, respectively.
	Since $S(w_{x})$ is closed and $\upsilon_{f}$ is measurable
	on $\mathbb S^{n-1}$, we see that $\mathbf{E}$ is measurable.
	
	For each $\xi\in S(w_{x})$, it follows from
	\eqref{eq-2.27} that
	\begin{align*}
		|\xi-\zeta|
		\leq|\xi-w_{x}|+|w_{x}-\zeta|\leq3(1-|w_{x}|)+|w_{x}-\zeta|.
	\end{align*}
	This, together with \eqref{eq-2.14}, \eqref{eq-5.11} and \eqref{eq-5.12}, yields that
	\begin{equation}\label{eq-5.13}
		\mathbf E\subset S(w_{x})\subset \mathbf I.
	\end{equation}
	Then we conclude from \eqref{eq-2.15}, \eqref{eq-5.11},  \eqref{eq-5.12} and \eqref{eq-5.13} that
	\begin{equation}\label{eq-5.14}
		\mathcal M(|\upsilon_{f}|^s)(\zeta)
		\geq\frac{1}{\sigma(\mathbf I)}\int_{\mathbf{I}}|\upsilon_{f}(\xi)|^s\,d\sigma(\xi)
		\geq\frac{1}{\sigma(\mathbf I)}\int_{\mathbf{E}}|\upsilon_{f}(\xi)|^s\,d\sigma(\xi)
		\geq\left(\frac{C_{12}t_x}{2}\right)^s\frac{\sigma(\mathbf{E})}{\sigma(\mathbf{I})}.
	\end{equation}

	By
	\eqref{eq-2.28} and \eqref{eq-4.1}, we obtain
	\begin{equation}\label{eq-5.15}
		\sigma(\mathbf E)\geq\tfrac12\sigma(S(w_{x}))
		\geq \frac{1}{2C_{3}}(1-|w_{x}|)^{n-1},
	\end{equation}
	where $C_{3}$ is from Lemma \ref{lem-2.5}.
	
	From \eqref{eq-2.23},
	\eqref{eq-2.42} and the fact that
	$x\in\Gamma_a(\zeta)$, we find   that
	\begin{align}\label{eq-5.16}
		\sigma(\mathbf I)
		\leq C_{4}\big(|w_{x}-\zeta|+3(1-|w_{x}|)\big)^{n-1}
		\leq C_{4}(a+4)^{n-1}e^{(n-1)\rho_{\mathbb B^n}(x,w_{x})}(1-|w_{x}|)^{n-1},
	\end{align}
	where $C_{4}$ is from \eqref{eq-2.38}. 
	Combining  \eqref{eq-4.2}, \eqref{eq-5.15} and \eqref{eq-5.16}, we obtain
	\begin{align*}
		\frac{\sigma(\mathbf{E})}{\sigma(\mathbf{I})}
		\geq  \frac{e^{-(n-1)\rho_{\mathbb B^n}(x,w_{x})}}{ 2C_{3} C_{4}(a+4)^{n-1}}
		\geq  \frac{e^{-(n-1)C_{13}}}{ 2C_{3} C_{4}(a+4)^{n-1}} \left(\frac{f_{1}(x)}{t_x}\right)^s.
	\end{align*}
	By substituting this into \eqref{eq-5.14}, we get
	\begin{equation}\label{eq-5.17}
		|f_{1}(x)|^s\leq C_{23}^{s}	\mathcal M(|\upsilon_{f}|^s)(\zeta),
	\end{equation}
	where
	$$C_{23}=\frac{2}{C_{12} }\left(\frac{ 2C_{3} C_{4}(a+4)^{n-1}} {e^{-(n-1)C_{13}}}\right)^{\frac{1}{s}}  .$$

	\begin{ca}\label{ca-5.2}
		Suppose that $f_{1}(x)<0$.
	\end{ca} 
	For any $x\in \mathbb{B}^{n}$, let
	$$
	\hat{f} (x)=\left(\begin{array}{cccc}
		-f_1 (x)  \\
		-f_2 (x)\\
		f_3 (x)\\
		\vdots \\
		f_n(x)
	\end{array}\right)=Qf(x),
	$$
	where
	$$
	Q=
	\begin{pmatrix}
		-1 & 0 & 0 & \cdots & 0\\
		0 & -1 & 0 & \cdots & 0\\
		0 & 0 & 1 & \cdots & 0\\
		\vdots & \vdots & \vdots & \ddots & \vdots\\
		0 & 0 & 0 & \cdots & 1
	\end{pmatrix}.
	$$
	Notice that $Q$ is an orthogonal  matrix with determinant one.
	We see that $\hat{f}$
	is an orientation-preserving homeomorphism from $\mathbb{B}^{n}$ onto $\hat{f}(\mathbb{B}^{n})$ and  $\hat{f}\in W_{\mathrm{loc}}^{1,n}(\mathbb B^n,\mathbb R^n)$.  By \eqref{eq-2.2}, we have
	$$
	|D\hat{f}|^n=|Q(Df)|^n=|Df|^n\leq KJ_f=KJ_{\hat{f}}
	\quad\text{a.e. in }\mathbb{B}^{n}.
	$$ 
	Thus $\hat{f}$ is $K$-quasiconformal. 
	Notice that 	
	\begin{equation} \label{eq-5.18}
		\langle\hat{f}(x),e_{1}\rangle=-f_1(x)\;\;\text{in}\;\;\mathbb B^n
	\end{equation}
	and
	$$\langle (\hat{f})^*(\xi),e_1\rangle=-\langle f^*(\xi),e_1\rangle \quad\text{a.e. on }\; \mathbb S^{n-1}.$$
	Then \eqref{eq-1.2} yields that
	\begin{equation} \label{eq-5.19}
		\upsilon_{\hat{f}}(\xi)=-\upsilon_{f}(\xi)\quad\text{ for }\;\;\xi\in\mathbb S^{n-1}.
	\end{equation}
	Since
	$f_1\in\mathbb H^p(\mathbb B^n,\mathbb R)$,
	by \eqref{eq-5.17}, \eqref{eq-5.18} and \eqref{eq-5.19}, we get that
	\begin{equation} \label{eq-5.20}
		|f_{1}(x)|^s=|\langle\hat{f}(x),e_{1}\rangle|^s 
		\leq  C_{23}^{s}\mathcal M(|\upsilon_{\hat{f}}|^s)(\zeta)
		=		 C_{23}^{s}\mathcal M(|\upsilon_{f}|^s)(\zeta).
	\end{equation}
	
	By \eqref{eq-5.17} and \eqref{eq-5.20}, we see that for every $x\in\Gamma_a(\zeta)$,
	$$
	|f_{1}(x)|\leq C_{23}\big(\mathcal M(|\upsilon_{f}|^s)(\zeta)\big)^{1/s}.
	$$
	Let $$C_{22}=C_{23}.$$ Then  Claim \ref{cl-5.1} holds.
	From \eqref{eq-2.13} and Claim \ref{cl-5.1}, we obtain that \eqref{eq-5.9} holds.
\end{proof}

\subsection*{Proof of part (1) of Theorem~\ref{thm-1.1}}
Choose 
\begin{equation} \label{eq-5.21}s=(p+(n-1)K)/2.
\end{equation}
Then
$(n-1)K<s<p$. 
By Fatou's lemma (see \cite[Lemma~1.28]{Rudin}), we obtain
\begin{equation} \label{eq-5.22}
	\|\upsilon_{f}\|^{p}_{L^p(\mathbb S^{n-1},\mathbb R)}
	=\int_{\mathbb S^{n-1}}\big|\liminf_{r\rightarrow1^{-}}f_{1}(r\zeta)\big|^p\,d\sigma(\zeta)
	\leq \liminf_{r\rightarrow1^{-}}  \int_{\mathbb S^{n-1}}|f_{1} (r\xi)|^p\,d\sigma(\xi) 
	\leq\|f_1\|^{p}_{\mathbb H^p(\mathbb B^n,\mathbb R)}.
\end{equation}
Hence $|\upsilon_{f}|^s\in L^{p/s}(\mathbb S^{n-1},\mathbb R)$.
Since \eqref{eq-5.21} guarantees that $p/s>1$ and
$(\mathbb S^{n-1},|\cdot|,\sigma)$ is a doubling
metric measure space  (cf. \cite[Section 1.4]{Heinonen}), by
\eqref{eq-5.9}  and   \cite[Equation (2.4)]{Heinonen}, 
we find that there exist constants $C_{24}=C_{20}(n,K,s,7)>0$  and
$C_{25}=C_{25}(n,p,s)>0$ such that
\begin{align*}
	\int_{\mathbb S^{n-1}}N_7(f_1)(\zeta)^p\,d\sigma(\zeta)
	&\leq C_{24}^p\int_{\mathbb S^{n-1}}
	\big(\mathcal M(|\upsilon_{f}|^s)(\zeta)\big)^{p/s}\,d\sigma(\zeta)\\
	&\leq C_{24}^pC_{25}\int_{\mathbb S^{n-1}}|\upsilon_{f}(\zeta)|^p\,d\sigma(\zeta).
\end{align*}
Thus
\begin{equation}\label{eq-5.23}
	\|N_7(f_1)\|_{L^p(\mathbb S^{n-1},\mathbb R)}
	\leq (C_{24}^pC_{25})^{\frac{1}{p}}\|\upsilon_{f}\|_{L^p(\mathbb S^{n-1},\mathbb R)}.
\end{equation}

Notice that $0\in\Gamma_7(\zeta)$ for every
$\zeta\in\mathbb S^{n-1}$. Therefore, \eqref{eq-2.13} guarantees that
$$
|f_1(0)|\leq N_7(f_1)(\zeta)\,\,\,\mbox{and}\,\,\,
N_7(f_1-f_1(0))(\zeta)\leq2N_7(f_1)(\zeta),
$$
which,  implies that 
\begin{equation}\label{eq-5.24}
	|f_1(0)| \leq \left(\int_{\mathbb S^{n-1}} |N_7(f_1)(\zeta)|^{p}d\sigma(\zeta)\right)^{\frac{1}{p}}
	=\|N_7(f_1)\|_{L^p(\mathbb S^{n-1},\mathbb R)} 
\end{equation}
and
\begin{equation}\label{eq-5.25}
	\|N_7(f_1-f_1(0))\|_{L^p(\mathbb S^{n-1},\mathbb R)}
	\leq 2\|N_7(f_1)\|_{L^p(\mathbb S^{n-1},\mathbb R)}.
\end{equation}
Since $p>1$,
Minkowski's inequality, \eqref{eq-5.24}, \eqref{eq-5.25} and Lemma~\ref{lem-5.1} yield
\begin{align}\label{eq-5.26}
	\|f-f(0)+f_1(0)e_1\|_{\mathbb H^p(\mathbb B^n,\mathbb R^n)}
	&\leq \|f-f(0)\|_{\mathbb H^p(\mathbb B^n,\mathbb R^n)}+|f_1(0)|\\\nonumber
	&\leq C_{17}\|N_7(f_1-f_1(0))\|_{L^p(\mathbb S^{n-1},\mathbb R)}
	+|f_1(0)|\\\nonumber
	&\leq (2C_{17}+1)\|N_7(f_1)\|_{L^p(\mathbb S^{n-1},\mathbb R)}.
\end{align}

Now, we conclude from \eqref{eq-5.22}, \eqref{eq-5.23} and \eqref{eq-5.26} that
\begin{align*} 
	\|f-f(0)+f_1(0)e_1\|_{\mathbb H^p(\mathbb B^n,\mathbb R^n)}
	&\leq (2C_{17}+1)\|N_7(f_1)\|_{L^p(\mathbb S^{n-1},\mathbb R)}\\
	&\leq (2C_{17}+1)(C_{24}^pC_{25})^{\frac{1}{p}}\|\upsilon_{f}\|_{L^p(\mathbb S^{n-1},\mathbb R)}\\
	&\leq (2C_{17}+1)(C_{24}^pC_{25})^{\frac{1}{p}}\|f_1\|_{\mathbb H^p(\mathbb B^n,\mathbb R)},
\end{align*}
which shows that
\eqref{eq-1.3} holds true with 
$$C=(2C_{17}+1)(C_{24}^pC_{25})^{\frac{1}{p}}.
$$ 
Since 
$$\|f\|_{\mathbb H^p(\mathbb B^n,\mathbb R^n)}
\leq \|f-f(0)+f_1(0)e_1\|_{\mathbb H^p(\mathbb B^n,\mathbb R^n)}+|f(0)-f_1(0)e_1|,
$$
we see that
$f\in\mathbb H^p(\mathbb B^n,\mathbb R^n)$. 
The proof of Theorem~\ref{thm-1.1} (1)
is completed. \qed

\begin{cor}\label{cor-5.1}
	Let $n\geq2$, $K\geq1$, and $(n-1)K<p<\infty$. Suppose that
	$f=(f_1,\ldots,f_n)$ is a $K$-quasiconformal mapping of $\mathbb B^n$
	into $\mathbb R^n$.
	Then there exists a constant $C_{26}=C_{26}(n,K,p)>0$ such that, for every $r\in(0,1)$,
	\begin{equation}\label{eq-5.27}
		\left(\int_{\mathbb S^{n-1}}
		|f(r\zeta)-f(0)+f_1(0)e_1|^p\,d\sigma(\zeta)\right)^{1/p}
		\leq C_{26}\left(\int_{\mathbb S^{n-1}}
		|f_1(r\zeta)|^p\,d\sigma(\zeta)\right)^{1/p}.
	\end{equation}
\end{cor}

\begin{proof}
	For any fixed $r\in(0,1)$, let $$f^r(x)=(f^{r}_{1}(x),\ldots,f^{r}_{n}(x))=f(rx)=(f_{1}(rx),\ldots,f_{n}(rx)),\,\,~x\in\overline{\mathbb B^n}.$$
	Since $ \overline{\mathbb B^n(0,r)}\Subset\mathbb B^n$, we see that $f^r$
	is a bounded orientation-preserving homeomorphism from $\overline{\mathbb B^n}$ onto $f^r(\overline{\mathbb B^n})$.
	Recall that $f\in W_{\mathrm{loc}}^{1,n}(\mathbb B^n,\mathbb R^n)$.
	Then   \cite[Proposition 9.6]{br}
	gives that 
	$f^r\in W_{\mathrm{loc}}^{1,n}(\mathbb B^n,\mathbb R^n)$ and
	$Df^r(x)=rDf(rx)$ for almost every $x\in \mathbb B^n$.
	By \eqref{eq-2.2},  we obtain
	$$
	|Df^r(x)|^n=r^n|Df(rx)|^n
	\leq Kr^nJ_f(rx)=KJ_{f^r}(x)
	$$
	almost everywhere. Thus $f^r$ is $K$-quasiconformal on $\mathbb B^n$.
	Because $f^r$
	is   bounded and continuous on $\overline{\mathbb B^n}$,
	we see that $f^r_1\in\mathbb H^p(\mathbb B^n,\mathbb R)$ 
	and  
	$$\upsilon_{f^{r}}(\zeta)
	=\lim_{t\rightarrow1^{-}} f^r_1(t\zeta)= \lim_{t\rightarrow1^{-}} f_1(rt\zeta)=f_1(r\zeta).
	$$
	Since $f^r(0)=f(0)$ and $f^r_1(0)=f_1(0)$, applying
	\eqref{eq-1.3} of Theorem~\ref{thm-1.1} to $f^r$ yields
	\begin{align*} 
		\left(\int_{\mathbb S^{n-1}}
		|f(r\zeta)-f(0)+f_1(0)e_1|^p\,d\sigma(\zeta)\right)^{1/p}
		&\leq\|f^r-f(0)+f_1(0)e_1\|_{\mathbb H^p(\mathbb B^n,\mathbb R^n)}\\
		&\leq C\|(f^r_1)^{*}\|_{L^p(\mathbb S^{n-1},\mathbb R )}\\
		&=C \left(\int_{\mathbb S^{n-1}}
		|f_1(r\zeta)|^p\,d\sigma(\zeta)\right)^{1/p},
	\end{align*}
	where $C=C(n,K,p)$ is the constant from  	\eqref{eq-1.3}.
	Let $C_{26}=C$. Then  \eqref{eq-5.27} holds.
\end{proof}


\section{Sharpness and counterexamples}\label{sec-6}
The purpose of this section is fivefold. 
Firstly, based on a modification of the example
of Astala and Koskela \cite[p.~36]{AK}, we will   construct
a class of quasiconformal mappings to show the
sharpness of the lower bound for $p$ in
Theorem~\ref{thm-1.1}, i.e., Theorem \ref{thm-6.1}.
Based on this, we will prove Theorem \ref{thm-1.1} (2).
Next, in Theorem \ref{thm-6.2},
we demonstrate that the  hypothesis $f_{1}\in \mathbb H^p(\mathbb B^n,\mathbb R)$
in Theorem~\ref{thm-1.1} cannot be replaced by   integrability condition $\upsilon_{f}\in L^\infty(\mathbb S^{n-1},\mathbb R)$.
Then we will prove  that the restriction $p<\infty$ cannot be removed in Theorem~\ref{thm-1.1} in general.
Finally, in Theorem \ref{thm-6.4}, we will prove that Theorem~\ref{thm-1.1}
cannot be extended to general quasiregular mappings,
even in dimension two.

\begin{thm}\label{thm-6.1}
	Let $n\geq2$ and $K\geq1$. For each $q$ satisfying
	\begin{equation}\label{eq-6.1}
		(n-1)K^{-1/(n-1)}\leq q\leq(n-1)K,
	\end{equation}
	there exists a $K$-quasiconformal mapping
	$f=(f_1,\ldots,f_n)$ from $\mathbb B^n$
	into $\mathbb R^n$ such that
	$f_1\in\mathbb H^q(\mathbb B^n,\mathbb R)$ but
	$f\notin\mathbb H^q(\mathbb B^n,\mathbb R^n)$.
\end{thm}
\begin{proof}
	Let
	\begin{equation}\label{eq-6.2}
		\alpha=\frac{n-1}{q}\;\;\text{and}\;\;	
		A=
		\begin{pmatrix}
			-1 & 0 & \cdots & 0\\
			0 & 1 & \cdots & 0\\
			\vdots & \vdots & \ddots & \vdots\\
			0 & 0 & \cdots & 1
		\end{pmatrix}.
	\end{equation}
	For each $x\in\mathbb B^n$, define
	\begin{equation}\label{eq-6.3}
		f(x)=\frac{A(x-e_1)}{|x-e_1|^{1+\alpha}}.
	\end{equation}
	Notice that $\alpha>0$, $\alpha q=n-1$,
	and $A$ is an orthogonal matrix in $\mathbb{R}^{n}$ with determinant $-1$.
	
	We divide the proof of the theorem into three steps.

	\begin{step}\label{step-6.1}
		The quasiconformality of $f$.
	\end{step}
	First, we show that $f\in W_{\mathrm{loc}}^{1,n}
	(\mathbb B^n,\mathbb R^n)$ and $f$ is a diffeomorphism from
	$\mathbb B^n$ onto $f(\mathbb B^n)$.
	For each $y\in\mathbb R^n\setminus\{0\}$, define
	\begin{equation}\label{eq-6.4}
		\mathcal R(y)=\frac{y}{|y|^{1+\alpha}}.
	\end{equation}
	Then for every $r>0$ and $\omega\in\mathbb S^{n-1}$,
	we have that
	$$
	\mathcal R(r\omega)=r^{-\alpha}\omega.
	$$
	Since $\alpha>0$, the mapping $r\mapsto r^{-\alpha}$
	is a smooth bijection from $(0,\infty)$ onto $(0,\infty)$,
	and its inverse is given by $r\mapsto r^{-1/\alpha}$.
	Hence, $\mathcal R$ is a bijection from
	$\mathbb R^n\setminus\{0\}$ onto $\mathbb R^n\setminus\{0\}$, and
	$$
	\mathcal R^{-1}(z)=\frac{z}{|z|^{1+1/\alpha}},
	\qquad z\in\mathbb R^n\setminus\{0\}.
	$$
	Since both $\mathcal R$ and $\mathcal R^{-1}$
	are smooth on $\mathbb R^n\setminus\{0\}$,
	we see that $\mathcal R$ is a diffeomorphism
	from $\mathbb R^n\setminus\{0\}$ onto $\mathbb R^n\setminus\{0\}$.
	Notice that \eqref{eq-6.3} and \eqref{eq-6.4} yield that
	$$
	f(x)=A\mathcal R(x-e_1),
	\qquad x\in\mathbb B^n.
	$$
	Because $e_1\notin\mathbb B^n$ and $A$ is invertible,
	we see that $f$ is a diffeomorphism from
	$\mathbb B^n$ onto $f(\mathbb B^n)$. In particular,
	$$f\in W_{\mathrm{loc}}^{1,n}
	(\mathbb B^n,\mathbb R^n).$$
	
	Next, we calculate $|Df(x)|$ and $J_f(x)$.
	For each $x\in\mathbb B^n$, let 
	\begin{equation}\label{eq-6.5}\tilde{x}=x-e_1.	\end{equation}
	By \eqref{eq-6.3} and a direct calculation, we obtain
	\begin{equation}\label{eq-6.6}
		Df(x)=|\tilde{x}|^{-1-\alpha}A
		\left(\mathbb{I}_n-(1+\alpha)\frac{\tilde{x} \otimes \tilde{x}}{|\tilde{x}|^2}\right),
	\end{equation}
	where $\mathbb{I}_n$ denotes the $n\times n$ identity matrix and
	$\otimes$ denotes the tensor product of two column vectors.
	More precisely, for any two column vectors
	$\mathbf{a},\mathbf{b}\in\mathbb R^n$, we write
	$$
	\mathbf{a}\otimes\mathbf{b}
	=\mathbf{a}\; \mathbf{b}^{\mathsf T},
	$$
	where $\mathsf T$ denotes the transpose of a matrix.
	Since $A$ is an orthogonal matrix, it follows from
	\eqref{eq-6.6} that for every $\eta\in\mathbb S^{n-1}$,
	\begin{align}\label{eq-6.7}
		|Df(x)\eta|^2
		&=|\tilde{x}|^{-2(1+\alpha)}
		\left|\eta-(1+\alpha)
		\frac{\langle \tilde{x},\eta\rangle}{|\tilde{x}|^2}\tilde{x}\right|^2\\\nonumber
		&=|\tilde{x}|^{-2(1+\alpha)}
		\left(1-2(1+\alpha)
		\frac{\langle \tilde{x},\eta\rangle^2}{|\tilde{x}|^2}
		+(1+\alpha)^2
		\frac{\langle \tilde{x},\eta\rangle^2}{|\tilde{x}|^2}\right)\\\nonumber
		&=|\tilde{x}|^{-2(1+\alpha)}
		\left(1+(\alpha^2-1)
		\frac{\langle \tilde{x},\eta\rangle^2}{|\tilde{x}|^2}\right).
	\end{align}
	From this and  the fact that $	0\leq \langle \tilde{x},\eta\rangle^2 \leq |\tilde{x}|^2 $,  we find that
	\begin{equation}\label{eq-6.8}
		|Df(x)|=\sup_{\eta\in\mathbb S^{n-1}}|Df(x)\eta|
		=|\tilde{x}|^{-1-\alpha} 
	\end{equation}
	if  $0<\alpha\leq1$;
	and 
	\begin{equation}\label{eq-6.9}
		|Df(x)|=\sup_{\eta\in\mathbb S^{n-1}}|Df(x)\eta|
		=\alpha|\tilde{x}|^{-1-\alpha} 
	\end{equation}
	if  $\alpha>1$.
	Combining \eqref{eq-6.5}, \eqref{eq-6.8} and \eqref{eq-6.9}, we obtain
	\begin{equation}\label{eq-6.10}
		|Df(x)|=\max\{1,\alpha\}|x-e_1|^{-1-\alpha}.
	\end{equation}
	On the other hand, by the matrix determinant lemma
	(see \cite[Example~1.3.24]{HJ}), we have that
	$$
	\det(\mathbb{I}_n+ \mathbf{a}\otimes \mathbf{b})=1+\langle\mathbf{a } , \mathbf{b }\rangle
	$$
	for any $\mathbf{a},\mathbf{b}\in\mathbb R^n$.
	Since \eqref{eq-6.2} gives that $\det A=-1$, it follows from \eqref{eq-6.5} and \eqref{eq-6.6}
	that
	\begin{align}\label{eq-6.11}
		J_f(x)
		&=|\tilde{x}|^{-n(1+\alpha)}\det A\cdot
		\det\left(\mathbb{I}_n-(1+\alpha)
		\frac{\tilde{x} \otimes \tilde{x}}{|\tilde{x}|^2}\right)\\\nonumber
		&=-|\tilde{x}|^{-n(1+\alpha)}
		\left(1-(1+\alpha)
		\frac{\langle\tilde{x},\tilde{x}\rangle}{|\tilde{x}|^2}\right)\\\nonumber
		&=\alpha|\tilde{x}|^{-n(1+\alpha)}\\\nonumber
		&=\alpha|x-e_1|^{-n(1+\alpha)}>0,
	\end{align}
	which shows that $f$ is orientation-preserving in $\mathbb{B}^{n}$.
	
	Combining \eqref{eq-6.2}, \eqref{eq-6.10} and \eqref{eq-6.11},
	we obtain
	\begin{align}	\label{eq-6.12}
		\frac{|Df(x)|^n}{J_f(x)}
		=\frac{\max\{1,\alpha\}^n}{\alpha}
		=\max\{\alpha^{-1},\alpha^{n-1}\}
		=\max\left\{\frac{q}{n-1},
		\left(\frac{n-1}{q}\right)^{n-1}\right\}.
	\end{align}
	Since \eqref{eq-6.1} implies that
	$$
	\frac{q}{n-1}\leq K
	\quad\text{and}\quad
	\left(\frac{n-1}{q}\right)^{n-1}\leq K,
	$$
	it follows from \eqref{eq-6.12} that
	$$
	|Df(x)|^n\leq KJ_f(x)
	$$
	for every $x\in\mathbb B^n$.
	Recall that  $f\in W_{\mathrm{loc}}^{1,n}
	(\mathbb B^n,\mathbb R^n)$ and $f$ is a diffeomorphism from
	$\mathbb B^n$ onto $f(\mathbb B^n)$.
	Then	$f$ is $K$-quasiconformal in $\mathbb B^n$.

	\begin{step}\label{step-6.2}
		Proof of the conclusion
		$f\notin\mathbb H^q(\mathbb B^n,\mathbb R^n)$.
	\end{step}
	Since $A$ is orthogonal, it follows from \eqref{eq-6.3}
	that for every $x\in\mathbb B^n$,
	$$
	|f(x)|=\frac{|A(x-e_1)|}{|x-e_1|^{1+\alpha}}
	=|x-e_1|^{-\alpha}.
	$$
	Furthermore, by \eqref{eq-6.3}, we see that $f$ can be
	extended  continuously to
	$\overline{\mathbb B^n}\setminus\{e_1\}$.
	Hence, for every
	$\zeta\in\mathbb S^{n-1}\setminus\{e_1\}$,
	the radial limit $f^*(\zeta)$ exists, and
	\begin{align}\label{eq-6.13}
		|f^*(\zeta)|^q=|\zeta-e_1|^{-\alpha q}
		=|\zeta-e_1|^{-(n-1)},
	\end{align}
	since $\alpha q=n-1$.
	
	For each $\zeta\in\mathbb S^{n-1}$, let 
	\begin{align}\label{eq-6.14}\theta=\arccos\langle\zeta,e_1\rangle.\end{align}
	Then
	\begin{align}\label{eq-6.15}
		|\zeta-e_1|=2\sin\frac{\theta}{2}.
	\end{align}
	By \eqref{eq-6.13}, \eqref{eq-6.15} and spherical coordinate
	transformation (cf. \cite[Equation (2.3)]{chen2018}),
	we have that
	$$
	\int_{\mathbb S^{n-1}}|f^*(\zeta)|^q\,d\sigma(\zeta)
	=\int_{\mathbb S^{n-1}}\left(2\sin\frac{\theta}{2}\right)^{-(n-1)}\,d\sigma(\zeta)
	=\frac{\omega_{n-2}}{\omega_{n-1}}
	\int_0^\pi
	\frac{(\sin\theta)^{n-2}}
	{(2\sin(\theta/2))^{n-1}}\,d\theta.
	$$
	Notice that for every $\theta\in(0,\pi/2]$,
	$
	\sin\theta\geq\frac{2\theta}{\pi}
	$ and $2\sin\frac{\theta}{2}\leq\theta$.
	Consequently,
	\begin{align*}
		\int_{\mathbb S^{n-1}}|f^*(\zeta)|^q\,d\sigma(\zeta)
		&\geq\frac{\omega_{n-2}}{\omega_{n-1}}
		\int_0^{\pi/2}
		\frac{(\sin\theta)^{n-2}}
		{(2\sin(\theta/2))^{n-1}}\,d\theta
		\geq\frac{\omega_{n-2}}{\omega_{n-1}}
		\left(\frac2\pi\right)^{n-2}
		\int_0^{\pi/2}\frac{d\theta}{\theta}
		=\infty.
	\end{align*}
	By Fatou's lemma (see \cite[Lemma~1.28]{Rudin}),
	we obtain
	$$
	\infty
	=\int_{\mathbb S^{n-1}}
	|f^*(\zeta)|^q\,d\sigma(\zeta)\leq\liminf_{r\to1^-}
	\int_{\mathbb S^{n-1}}|f(r\zeta)|^q\,d\sigma(\zeta)\leq\sup_{0<r<1}
	\int_{\mathbb S^{n-1}}|f(r\zeta)|^q\,d\sigma(\zeta).
	$$
	Therefore, $f\notin\mathbb H^q(\mathbb B^n,\mathbb R^n)$.
	
	\begin{step}\label{step-6.3}
		Proof of the conclusion $f_1\in\mathbb H^q(\mathbb B^n,\mathbb R)$.
	\end{step}
	Fix $r\in(0,1)$.
	By \eqref{eq-6.3}, for every $\zeta\in\mathbb S^{n-1}$, we have
	$$
	f_1(r\zeta)=\frac{1-r\zeta_1}{|r\zeta-e_1|^{1+\alpha}}
	$$
	
	In order to show $f_1\in\mathbb H^q(\mathbb B^n,\mathbb R)$, 
	we need an upper bound of the   quantity $ 	\int_{\mathbb S^{n-1}}|f_1(r\zeta)|^q\,d\sigma(\zeta)$.
	For this, let us consider the following cases.
	
	\begin{ca}\label{ca-6.1}
		Suppose that $r\in(0,1/2)$.
	\end{ca}
	
	Since
	$$
	|r\zeta-e_1|\geq1-r>1/2
	\;\;
	\text{and}\;\;
	0<1-r\zeta_1\leq1+r< 3/2,
	$$
	we obtain
	$$
	0<f_1(r\zeta)\leq  3\cdot2^\alpha,
	$$
	which implies that
	\begin{align}	\label{eq-6.16}
		\int_{\mathbb S^{n-1}}|f_1(r\zeta)|^q\,d\sigma(\zeta)
		\leq3^q \cdot 2^{\alpha q}.
	\end{align}
	
	\begin{ca}\label{ca-6.2}
		Suppose that $r\in[1/2,1)$.
	\end{ca}
	For $r\in[1/2,1)$ and  $\zeta\in\mathbb{S}^{n-1}$,   we obtain from \eqref{eq-6.14} that
	$$
	1-r\zeta_1=1-r+r(1-\cos\theta),
	$$
	and
	\begin{align}	\label{eq-6.17}
		|r\zeta-e_1|^2=1+r^2-2r\cos\theta=(1-r)^2+2r(1-\cos\theta).
	\end{align}
	Consequently,
	\begin{align}	\label{eq-6.18}
		f_1(r\zeta)=\frac{1-r\zeta_1}{|r\zeta-e_1|^{1+\alpha}}
		=\frac{1-r+r(1-\cos\theta)}
		{((1-r)^2+2r(1-\cos\theta))^{(1+\alpha)/2}}.
	\end{align}
	Notice that for every $\theta\in[0,\pi]$,
	$\frac{\theta}{\pi}\leq\sin\frac{\theta}{2}
	\leq\frac{\theta}{2}$.
	Since $1-\cos\theta=2\sin^2(\theta/2)$, we obtain
	\begin{align}	\label{eq-6.19}
		\frac{2\theta^2}{\pi^2}
		\leq1-\cos\theta\leq\frac{\theta^2}{2}.
	\end{align}
	Combining \eqref{eq-6.18}  and \eqref{eq-6.19}, we obtain
	\begin{align}	\label{eq-6.20}
		0\leq f_1(r\zeta)
		\leq\frac{1-r+\theta^2}{((1-r)^2+2\theta^2/\pi^2)^{(1+\alpha)/2}}
		\leq \left(\frac{\pi^2}{2}\right)^{(1+\alpha)/2}\frac{1-r+\theta^2}{((1-r)^2+\theta^2)^{\frac{1+\alpha}{2}}}.
	\end{align}

	Since $q>0$, for any $a,b\geq0$, it is well-known that
	$$
	(a+b)^q\leq\max\{1,2^{q-1}\}(a^q+b^q) 
	$$
	(cf. \cite[p. 158]{Kuang2010}).
	This, together with \eqref{eq-6.20},
	$ \sin\theta \leq\theta $ in $[0,\pi]$
	and spherical coordinate
	transformation (cf. \cite[Equation (2.3)]{chen2018}),
	shows that
	\begin{align*}
		\int_{\mathbb S^{n-1}}
		|f_1(r\zeta)|^q\,d\sigma(\zeta)
		&\leq
		\frac{\omega_{n-2}}{\omega_{n-1}}  \left(\frac{\pi^2}{2}\right)^{\frac{(1+\alpha)q}{2}}
		\int_0^\pi
		\frac{((1-r)+\theta^2)^q(\sin\theta)^{n-2}}
		{( (1-r)^2+\theta^2)^{\frac{(1+\alpha)q}{2} }}\,d\theta\\
		&\leq  C_{27}
		\int_0^\pi
		\frac{((1-r)^q+\theta^{2q})\theta^{n-2}}
		{((1-r)^2+\theta^2)^{\frac{(1+\alpha)q}{2}  }}\,d\theta,
	\end{align*}
	where 
	$$C_{27}= \frac{\omega_{n-2}}{\omega_{n-1}}  \left(\frac{\pi^2}{2}\right)^{\frac{(1+\alpha)q}{2}}\max\{1,2^{q-1}\}.$$
	Let
	\begin{equation}\label{eq-6.21}
		J_1= (1-r)^q \int_0^\pi
		\frac{\theta^{n-2}}
		{( (1-r)^2+\theta^2)^{\frac{(1+\alpha)q}{2}}}\,d\theta
	\end{equation}
	and
	\begin{equation}\label{eq-6.22}
		J_2=\int_0^\pi
		\frac{\theta^{2q+n-2}}
		{((1-r)^2+\theta^2)^{\frac{(1+\alpha)q}{2}}}\,d\theta.
	\end{equation}
	Then	\begin{equation}\label{eq-6.23}
		\int_{\mathbb S^{n-1}}
		|f_1(r\zeta)|^q\,d\sigma(\zeta)
		\leq C_{27}(J_1+J_2).
	\end{equation}
	
	To estimate the   quantity $ 	\int_{\mathbb S^{n-1}}|f_1(r\zeta)|^q\,d\sigma(\zeta)$,
	we will estimate $J_1$ and $J_2$, respectively.
	
	First, we estimate $J_1$.
	By \eqref{eq-6.2} and letting $\theta=(1-r) t$ in \eqref{eq-6.21},
	we obtain
	\begin{align}\label{eq-6.24}
		J_1
		=(1-r)^{n-1-\alpha q}
		\int_0^{\frac{\pi }{1-r}}
		\frac{t^{n-2}}{(1+t^2)^{\frac{(1+\alpha)q}{2}}}\,dt
		=\int_0^{\frac{\pi }{1-r}}
		\frac{t^{n-2}}{(1+t^2)^{\frac{n-1+q }{2}}}\,dt
		\leq\int_0^\infty
		\frac{t^{n-2}}{(1+t^2)^{ \frac{n-1+q }{2}}}\,dt.
	\end{align}
	Set  $u=t^2$ in \eqref{eq-6.24}. We get that
	\begin{equation}\label{eq-6.25}
		J_1
		\leq \frac{1}{2}\int_0^\infty
		\frac{u^{(n-1)/2-1}}
		{(1+u)^{(n-1+q)/2}}\,du
		=\frac12 B\left(\frac{n-1}{2},\frac{q}{2}\right)<\infty,
	\end{equation}
	where $B(\cdot,\cdot)$ denotes the beta function.

	Next, we estimate $J_2$.
	From  \eqref{eq-6.2} and \eqref{eq-6.22}, it is easy to obtain that 
	\begin{align}	\label{eq-6.26}
		J_2
		\leq\int_0^\pi
		\frac{\theta^{2q+n-2}}{\theta^{(1+\alpha)q}}
		\,d\theta
		=\int_0^\pi\theta^{q+n-2-\alpha q}\,d\theta
		=\int_0^\pi\theta^{q-1}\,d\theta
		=\frac{\pi^q}{q}.
	\end{align}
	
	Combining \eqref{eq-6.23}, \eqref{eq-6.25} and \eqref{eq-6.26},
	we find that for every $r\in[1/2,1)$,
	$$
	\int_{\mathbb S^{n-1}}
	|f_1(r\zeta)|^q\,d\sigma(\zeta)
	\leq C_{27}
	\left(\frac12 B\left(\frac{n-1}{2},\frac q2\right)
	+\frac{\pi^q}{q}\right).
	$$
	This, together with \eqref{eq-6.16},
	yields that
	\begin{align*}
		\sup_{0<r<1}
		\int_{\mathbb S^{n-1}}
		|f_1(r\zeta)|^q\,d\sigma(\zeta)
		\leq\max\left\{
		3^q \cdot 2^{\alpha q},
		C_{27}\left(\frac12 B\left(\frac{n-1}{2},\frac q2\right)
		+\frac{\pi^q}{q}\right)\right\}<\infty.
	\end{align*}
	Hence, $f_1\in\mathbb H^q(\mathbb B^n,\mathbb R)$, and the proof of Theorem~\ref{thm-6.1} is complete.
\end{proof}

\subsection*{Proof of   Theorem~\ref{thm-1.1} (2)}

Taking $q=(n-1)K$ in Theorem~\ref{thm-6.1},
we see that there exists a $K$-quasiconformal mapping
$f=(f_1,\ldots,f_n)$ from $\mathbb B^n$
into $\mathbb R^n$ such that
$
f_1\in\mathbb H^q(\mathbb B^n,\mathbb R)
$
but
$
f\notin\mathbb H^q(\mathbb B^n,\mathbb R^n)
$.
Hence, Theorem~\ref{thm-1.1}(2) holds.
\qed

\medskip

The following result shows that the assumption
$f_1\in\mathbb H^p(\mathbb B^n,\mathbb R)$
in Theorem~\ref{thm-1.1} cannot be replaced by
$\upsilon_{f}\in L^p(\mathbb S^{n-1},\mathbb R)$ for $p\in((n-1)K,\infty)$.
\begin{thm}\label{thm-6.2}
	Let $n\geq2$ and $K\geq1$. For each  
	$p\in[(n-1)K,\infty)$, there exists
	a $K$-quasiconformal mapping $f=(f_1,\ldots,f_n)$
	from $\mathbb B^n$ into $\mathbb R^n$ such that
	$
	\upsilon_{f}\in L^\infty(\mathbb S^{n-1},\mathbb R)
	$
	but
	$f\notin\mathbb H^p(\mathbb B^n,\mathbb R^n)
	$.
\end{thm}

\begin{proof}
	Let $q =(n-1)K$ and $f$
	be the mapping defined in \eqref{eq-6.3} with $\alpha=\frac{n-1}{q}=\frac{1}{K}$.
	It follows from Theorem \ref{thm-6.1} that $f$ is $K$-quasiconformal from $\mathbb B^n$ into $\mathbb R^n$ such that
	$f\notin\mathbb H^{q}(\mathbb B^n,\mathbb R^n)$.
	This implies that $f\notin\mathbb H^p(\mathbb B^n,\mathbb R^n)$ for any 
	$p\in[(n-1)K,\infty)$.

	Since
	$
	1-\zeta_1=\frac12|\zeta-e_1|^2
	$
	for every $\zeta=(\zeta_{1},\ldots, \zeta_{n})\in\mathbb S^{n-1}$, it follows
	from \eqref{eq-6.3} that
	$$
	0\leq \upsilon_{f}(\zeta)
	=\frac{1-\zeta_1}{|\zeta-e_1|^{1+1/K}}
	=\frac12|\zeta-e_1|^{1-1/K}
	\leq2^{-1/K}
	$$
	for every
	$\zeta\in\mathbb S^{n-1}\setminus\{e_1\}$,
	which shows that
	$$
	\upsilon_{f}\in L^\infty(\mathbb S^{n-1},\mathbb R).
	$$
	This completes the proof of Theorem~\ref{thm-6.2}.
\end{proof}

%
%

\medskip

The following result shows that the restriction $p<\infty$ in Theorem~\ref{thm-1.1}
cannot be removed. 
\begin{thm}\label{thm-6.3}
	There exists
	a  conformal mapping $f=(f_{1},f_{2})$
	from $\mathbb D$ into $\mathbb R^2$ such that
	$f_1\in\mathbb H^\infty(\mathbb D,\mathbb R)$
	but
	$f\notin\mathbb H^\infty(\mathbb D,\mathbb R^2)$.
\end{thm}
\begin{proof}
	For $z\in \mathbb D$, let
	$$
	\varphi(z)=\frac{1+z}{1-z}\;\;\text{and}\;\;
	f(z)=i\log\varphi(z),
	$$
	where $\log$ denotes the principal branch of the
	logarithm on the right half-plane.
	Since $\varphi$ is a M\"obius transformation
	from $\mathbb D$ onto the right half-plane
	and $\log$ is univalent on the right half-plane,
	we see that $f$ is conformal in $\mathbb D$.

	Writing $f=f_1+if_2$, we obtain
	$$
	f_1(z)=-\arg\varphi(z)
	\quad\text{and}\quad
	f_2(z)=\log|\varphi(z)|.
	$$
	Notice that for every $z\in\mathbb D$,
	$\operatorname{Re}\varphi(z)
	=\frac{1-|z|^2}{|1-z|^2}>0$.
	Then
	$$
	|f_1(z)|=|\arg\varphi(z)|<\frac{\pi}{2},
	$$
	which implies that
	$f_1\in\mathbb H^\infty(\mathbb D,\mathbb R)$.
	
	Furthermore,  since $|f|$ is continuous in $\mathbb D$ and
	$$
	\lim_{r\rightarrow1^{-}}|f(r)|=	\lim_{r\rightarrow1^{-}}\log\frac{1+r}{1-r}=\infty,
	$$
	we know that for any $M>0$, there exists $r_{M}\in(0,1)$ such that for any $r\in [r_{M},1)$,
	$|f(r)|>M$. Again, the continuity of $|f|$ at the point $z=r_{M}$ shows that 
	there exists a $r'_{M}\in (0,r_{M}/2)$ such that
	$$
	|f(z)|\geq \frac{M}{2} 
	$$
	for any $z$ in $\{z\in \mathbb{C}: |z-r_{M} | \leq r'_{M}\}\subset 
	\mathbb{D}$. By the arbitrariness of $M$, we conclude that
	$f\notin\mathbb H^\infty(\mathbb D,\mathbb R^2)$.
	This completes the proof.
\end{proof}

The following result shows that the quasiconformality
assumption in Theorem~\ref{thm-1.1} cannot be replaced
by quasiregularity, even in dimension two and
under the stronger assumption that the first
coordinate function $f_1$ belongs to
$\mathbb H^\infty(\mathbb D,\mathbb R)$.

\begin{thm}\label{thm-6.4}
	For each $K>1$, there exists a differentiable $K$-quasiregular
	mapping $f=(f_1,f_2)$ from $\mathbb D$ into
	$\mathbb R^2$ 
	satisfying  $f(0)=0$ and
	\begin{equation}\label{eq-6.27}
		\|f_1\|_{\mathbb H^\infty(\mathbb D,\mathbb R)}
		\leq\frac{\pi}{2},
	\end{equation}
	but $f\notin\mathbb H^p(\mathbb D,\mathbb R^2)$ 
	for any $p\in(0,\infty)$. 
\end{thm}

\begin{proof}
	Let $\Omega$ be a subdomain of $\mathbb R^2$ and $\varphi=(\varphi_1,\varphi_2)\in C^1(\Omega,\mathbb R^2)$ be a mapping satisfying   $J_{\varphi}(y)>0$ in $\Omega$.
	Obviously, $$\varphi\in W_{\mathrm{loc}}^{1,2}
	(\Omega,\mathbb R^2).$$
	Fix $y=(y_1,y_2)\in\Omega$ and
	let $\lambda_1\geq\lambda_2>0$ be the singular values of
	$D\varphi(y)$. 
	Then 
	\begin{equation}\label{eq-6.28}
		|D\varphi(y)|=\lambda_1\;\;\text{ and}\;\;
		J_\varphi(y)=\lambda_1\lambda_2.
	\end{equation} 
	We use $\hat{D}_{\varphi} (y)$ to denote the dilatation of $\varphi$ at the point $y\in\Omega $, 
	i.e., the ratio between major and minor axis of the infinitesimal ellipse obtained by mapping an infinitesimal circle of center $y$.
	Then \eqref{eq-6.28} gives that
	\begin{equation}\label{eq-6.29}
		\hat{D}_{\varphi} (y)=\frac{\lambda_1}{\lambda_2}=\frac{|D\varphi(y)|^2}{J_\varphi(y)},
	\end{equation}
	and so,
	\begin{equation}\label{eq-6.30}
		\hat{D}_{\varphi}(y)+\frac1{\hat{D}_{\varphi}(y)}
		=\frac{\lambda_1^2+\lambda_2^2}{\lambda_1\lambda_2}
		=\left(\left|\frac{\partial \varphi_{1}(y)}{\partial y_{1}}\right|^{2} 
		+\left|\frac{\partial \varphi_{1}(y)}{\partial y_{2}}\right|^{2} 
		+\left|\frac{\partial \varphi_{2}(y)}{\partial y_{1}}\right|^{2} 
		+\left|\frac{\partial \varphi_{2}(y)}{\partial y_{2}}\right|^{2}\right)/J_{\varphi}(y) .
	\end{equation}
	
	By \eqref{eq-6.29} and \eqref{eq-6.30},
	we find that $\varphi$ is a $K$-quasiconformal differentiable homeomorphism  in the sense of Section \ref{subsec-2.2}
	if and only if $\varphi$ is a  quasiconformal differentiable homeomorphism in the sense of \cite[Section 1.1]{BA} and satisfies
	$$ \sup_{y\in \Omega}\hat{D}_{\varphi} (y)\leq K.$$

	Furthermore, if $h$ is a  $K$-quasiconformal differentiable homeomorphism from $\mathbb{D}$ onto  $\mathbb{D}$,
	we see from \cite[Section 1.2]{BA} that 
	$h$  can be extended homeomorphically to $\overline{\mathbb D}$.
	We denote the   extended function still by  $h$ and for any $\theta\in[0,2\pi]$,
	set $$e^{i\chi_{h}(\theta)}=h(e^{i\theta}).$$
	If $h(1)=1$, we may choose $\chi_h$ to be a strictly increasing homeomorphism from $[0,2\pi]$ onto $[0,2\pi]$.
	Then  we have  the following claim.
	
	\begin{cl}\label{cl-6.1}
		For any $K>1$,
		there exists a
		$K$-quasiconformal mapping $h$ from $\mathbb D$
		onto $\mathbb D$ such that:
		\begin{enumerate}
			\item[(1)] $h(0)=0$ and $h(1)=1$;
			\item[(2)]  $\chi_{h}$ is a strictly increasing homeomorphism from $[0,2\pi]$
			onto $[0,2\pi]$;
			\item[(3)] $  \chi_{h}' (\theta)=0$ for almost every $\theta\in(0,2\pi)$.
		\end{enumerate}
	\end{cl}

	Notice that if $\varphi$ is a   quasiconformal differentiable homeomorphism from $\mathbb{H}^2$ onto  $\mathbb{H}^2$,
	then \cite[Section 1.2]{BA} guarantees that 
	$\varphi$  can be extended   homeomorphically
	to $\overline{\mathbb H^2}\cup\{\infty\}$. 
	We denote the above extended function still by  $\varphi$.
	Assume that $\varphi(\infty)=\infty$ and $\varphi|_{\partial\mathbb H^2}$ maps each point $(x,0)\in \partial \mathbb{H}^{2}$ to  $(\mu_{\varphi}(x),0)\in \partial \mathbb{H}^{2}$.
	From \cite[Sections 1.2 and 1.3]{BA}, we find that the mapping $\mu_{\varphi}$ is
	a strictly increasing homeomorphism  of $\mathbb R$
	onto $\mathbb R$ and there exists some constant $\varrho_{\varphi}\geq 1$ such that for all $x\in\mathbb R$ and $t>0$,
	\begin{equation}\label{eq-6.31}
		\frac{1}{\varrho_{\varphi}}\leq
		\frac{\mu_{\varphi}(x+t)-\mu_{\varphi}(x)}{\mu_{\varphi}(x)-\mu_{\varphi}(x-t)}
		\leq\varrho_{\varphi}.
	\end{equation}
	
	Furthermore, for any fixed $\varrho>1$,  from the proof of \cite[Theorem~3]{BA} and \cite[Section 2.3]{BA}, we know that
	there exists a strictly increasing homeomorphism $\mu$
	from $\mathbb R$ onto $\mathbb R$ satisfying
	\eqref{eq-6.31} with $\mu_{\varphi}$ and $\varrho_{\varphi}$ replaced
	by $\mu$ and $\varrho$, respectively, such that $\mu(\infty)=\infty$ and 
	\begin{equation}\label{eq-6.32}
		\mu'(x)=0
	\end{equation}
	for almost every $x\in\mathbb R$. Notice that the constant $\varrho$ can be chosen
	arbitrarily close to $1$.
	
	%

	It follows from \cite[Theorem~1 and Section~6]{BA} that there exists
	a differentiable quasiconformal mapping $g=(g_1,g_2)$
	from $\mathbb H^2$ onto $\mathbb H^2$ with the boundary
	correspondence $$\mu_g=\mu$$  such that
	\begin{equation}\label{eq-6.33}
		g(\infty)=\infty\;\;\text{and}\;\;	\sup_{y\in\mathbb H^2}\hat{D}_g(y)
		\leq\varrho^2.
	\end{equation}
	By \cite[Equation~(14) and Section~6.3]{BA},  we know that
	$g\in C^1(\mathbb H^2,\mathbb H^2)$ and $J_g(z)>0$ in $\mathbb H^2$.
	
	In what follows, we identify $\mathbb R^2$ with
	$\mathbb C$,  write $\mathbb H^2=\{z\in\mathbb C:
	\operatorname{Im}z>0\}$ and use $m$ to denote the 
	Lebesgue measure on $\mathbb R$.

	For every $z \in \mathbb{D}$ and $w\in \mathbb{H}^2$, let
	\begin{equation}\label{eq-6.34}
		T(z)=i\frac{1+z}{1-z},\;\;
		T^{-1}(w)=\frac{w-i}{w+i}\;\;\text{and}\;\;
		\psi(z)=T^{-1}\circ g\circ T(z).
	\end{equation}
	Then $T$ maps $\mathbb D$ conformally onto $\mathbb H^2$
	and can be extended to a homeomorphism from
	$\overline{\mathbb D}$ onto
	$\overline{\mathbb H^2}\cup\{\infty\}$
	with $T(1)=\infty$.
	Set 
	\begin{equation}\label{eq-6.35}a=\psi(0)\in \mathbb{D},\end{equation}
	and  define
	\begin{equation}\label{eq-6.36}
		P_a(z)=\frac{1-\overline a}{1-a}\frac{z-a}{1-\overline a z},
		\qquad \phi(z)=P_a\circ\psi(z)
	\end{equation}
	in $\mathbb{D}$.
	Notice that $P_a$ is a conformal automorphism of $\mathbb D$.
	Then $\phi\in C^{1}(\mathbb{D} )$ is a    homeomorphism from $\mathbb D$ onto  $\mathbb D$ 
	with $$\phi(0)=0.$$ 
	
	Recall that for any holomorphic function $\Psi$ and any point $z$
	in its domain,
	\begin{equation}\label{eq-6.37}
		D\Psi(z)=|\Psi'(z)|R\end{equation}
	for some rotation $R$ in the special orthogonal group $\mathrm{SO}(2)$
	(cf. \cite[p.~7]{Schlag}).
	Since $P_a\circ T^{-1}$ and $T$ are conformal,
	it follows from \eqref{eq-6.34}, \eqref{eq-6.36},
	\eqref{eq-6.37} and the chain rule that,
	for each $z\in\mathbb D$, there exist  two rotations $R_1,R_2\in\mathrm{SO}(2)$  
	such that
	$$
	D\phi(z)=c(z)R_1 \cdot Dg(T(z)) \cdot R_2,
	$$
	where 
	$$
	c(z)=|P_a'(\psi(z))|\cdot |(T^{-1})'(g(T(z)))|\cdot|T'(z)|>0.
	$$
	Notice that $R_1$ and $R_2$ preserve the Euclidean norm
	and $\det R_1=\det R_2=1$.
	Then
	$$
	|D\phi(z)|=c(z)|Dg(T(z))|
	\;\;\text{and}\;\;
	J_\phi(z)=|c(z)|^2J_g(T(z)).
	$$
	From   \eqref{eq-6.29}, \eqref{eq-6.33} and above two equalities, we conclude that
	\begin{equation}\label{eq-6.38}
		\frac{|D\phi(z)|^2}{J_\phi(z)}
		=\frac{|Dg(T(z))|^2}{J_g(T(z))}
		\leq\sup_{y\in\mathbb H^2}\hat{D}_g(y)
		\leq\varrho^2,
		\qquad z\in\mathbb D.
	\end{equation}
	Recall that the constant $\varrho$ can be arbitrarily
	close to $1$. Then, for any given $K>1$, we may
	choose $\varrho$ such that
	$$
	1<\varrho<\sqrt{K}.
	$$
	This, together with \eqref{eq-6.38},
	shows that $\phi$ is a $K$-quasiconformal
	differentiable homeomorphism from $\mathbb D$
	onto $\mathbb D$ with $\phi(0)=0$.
	Notice that $T(1)=\infty$, $g(\infty)=\infty$ and $P_a(1)=1$.
	Then the homeomorphic extension of $\phi$ satisfies 
	\begin{equation}\label{eq-6.39}
		\phi(1)=1,\end{equation}
	and so, the first assertion in Claim \ref{cl-6.1} follows.
	
	\smallskip
	
	For $z\in \overline{\mathbb{D}}$ and $\theta\in(0,2\pi)$, let
	\begin{equation}\label{eq-6.40}
		h(z)=\phi(z)
		\;\;\text{and}\;\;
		X(\theta)=T(e^{i\theta})=-\cot(\theta/2) ,
	\end{equation}
	where $T$ is defined in \eqref{eq-6.34}.
	Then
	\begin{equation}\label{eq-6.41}
		e^{i\chi_h(\theta)}=h(e^{i\theta})=P_a(T^{-1}(\mu(X(\theta)))),
	\end{equation}
	where 
	$\mu=\mu_{g}$.
	Because $h$ is orientation-preserving and
	\eqref{eq-6.39} and \eqref{eq-6.40} imply that $h(1)=1$,
	we may choose $\chi_h$ to be a strictly increasing
	homeomorphism from $[0,2\pi]$ onto $[0,2\pi]$.
	Hence, the second assertion in Claim \ref{cl-6.1} follows.
	
	\smallskip
	
	Since
	$$
	|(X^{-1})'(x)|=\frac{2}{1+x^2}\leq 2,
	\qquad x\in\mathbb R,
	$$
	we see that $X^{-1}$ is a Lipschitz mapping from
	$\mathbb R$ onto $(0,2\pi)$.
	Let
	$$
	\mathfrak E=\{x\in\mathbb R:\mu'(x)
	\text{ does not exist or }\mu'(x)\neq 0\}.
	$$
	By \eqref{eq-6.32}, we have $m(\mathfrak E)=0$.
	From the Lipschitz continuity of  $X^{-1}$,   it follows that
	$$
	m(X^{-1}(\mathfrak E))\leq 2m(\mathfrak E)=0.
	$$
	For every $\theta\in(0,2\pi)\setminus
	X^{-1}(\mathfrak E)$, we have
	$X(\theta)\in\mathbb R\setminus\mathfrak E$,
	and so,
	\begin{equation*} 
		\mu'(X(\theta))=0.
	\end{equation*}
	These mean that for almost every $\theta\in(0,2\pi)$,
	\begin{equation}\label{eq-6.42}
		\mu'(X(\theta))=0.
	\end{equation}

	Recall that $P_a(T^{-1}(\infty))=1$ and $P_a\circ T^{-1}$ maps $\mathbb{R}$ homeomorphically onto $\mathbb{T}\backslash  \{1\}$.
	For any $x\in\mathbb R$,
	set
	\begin{equation}\label{eq-6.43}
		H(x)=\operatorname{Arg}\big(P_a(T^{-1}(x))\big),
	\end{equation}
	where   $\operatorname{Arg}$ denotes  the branch of the argument
	with values in $(0,2\pi)$.
	Then  $$H\in C^1(\mathbb R,\mathbb{R}).$$
	Notice that \eqref{eq-6.41} and \eqref{eq-6.43} give that 
	$$
	\chi_h(\theta)=H(\mu(X(\theta))).
	$$
	Then, by the chain rule, \eqref{eq-6.40} and \eqref{eq-6.42}, we obtain that for almost every $\theta\in(0,2\pi)$,
	
	$$
	\chi_h'(\theta)
	=H'(\mu(X(\theta)))\,\mu'(X(\theta))\,X'(\theta)
	=0.
	$$
	Therefore, the third assertion in Claim \ref{cl-6.1} holds.

	\medskip
	
	To continue to proof, we still need the following claim.
	\begin{cl}\label{cl-6.2}
		There exists a Borel set
		$\mathfrak{F}\subset\mathbb T$ satisfying $\sigma(\mathfrak{F})=1$ and $\sigma(h(\mathfrak{F}))=0$,
		where $h$ is the mapping constructed in Claim~\ref{cl-6.1}.
	\end{cl}

	For every Borel set $B\subset\mathbb R$, let
	\begin{equation}\label{eq-6.44}\nu_0(B)=m(\mu(B)),\end{equation} 
	where $\mu$ comes from the proof of Claim~\ref{cl-6.1}.
	Since $\mu$ is a strictly increasing
	homeomorphism from $\mathbb R$ onto $\mathbb R$, 
	we find that $\nu_0$ is a locally finite Borel measure
	and $$\nu_0((b,c])=\mu(c)-\mu(b)$$ for any $b<c$.
	Observe that \eqref{eq-6.44} yields that $\nu_0(\{x\})=0$ for every $x\in\mathbb R$.
	Then, by \eqref{eq-6.32} and  \cite[Definitions~1.20
	and~1.21]{EG}, we get that for almost every
	$x\in\mathbb R$,
	\begin{align*}
		D_m\nu_0(x)
		&=\lim_{r\to0^+}
		\frac{\nu_0([x-r,x+r])}{m([x-r,x+r])}\\
		&=\lim_{r\to0^+}
		\frac{\mu(x+r)-\mu(x-r)}{2r}\\
		&=\frac{1}{2}\lim_{r\to0^+}
		\left(\frac{\mu(x+r)-\mu(x)}{r}
		+\frac{\mu(x)-\mu(x-r)}{r}\right)\\
		&=\mu'(x)=0.
	\end{align*}
	On the other hand, by the Lebesgue decomposition theorem
	(see \cite[Theorem~1.31]{EG}), there exists a Radon
	measure $\nu_s$ on $\mathbb R$ with $$\nu_s\perp m$$
	such that for every Borel set $B\subset\mathbb R$,
	$$
	\nu_0(B)=\int_B D_m\nu_0(x)\,dm(x)+\nu_s(B).
	$$
	Since $D_m\nu_0(x)=0$ for almost every $x\in\mathbb R$,
	we see that $$\nu_0=\nu_s,$$ and so,
	$$
	\nu_0\perp m.
	$$
	Thus, it follows from \cite[Definition~1.22~(ii)]{EG}
	that there exists a Borel set $E_0\subset\mathbb R$
	such that
	\begin{equation}\label{eq-6.45}
		m(\mathbb R\setminus E_0)=0\;\;\text{and}\;\; m(\mu(E_0))=\nu_0(E_0)=0 
	\end{equation}
	(see \cite[Definition 1.22]{EG}).
	Set 
	\begin{equation}\label{eq-6.46}
		E_{1}=T^{-1}(E_0).
	\end{equation} 
	Because $T$ is a homeomorphism
	from $\mathbb T\setminus\{1\}$ onto $\mathbb R$
	and $E_0$ is a Borel set in $\mathbb R$, we know
	that $E_{1}$ is a Borel set in $\mathbb T$.
	Recall that $h|_{\mathbb T}$ is a
	homeomorphism of $\mathbb T$ onto itself.
	Then $h(E_{1})$ is also a Borel set in $\mathbb T$.
	From \eqref{eq-6.34}, we see that for $x\in\mathbb R$, 
	$$|(T^{-1})'(x)|=2/(1+x^2)\leq2,$$
	and so, 
	\begin{equation}\label{eq-6.47}
		\sigma (T^{-1}(E))=0\end{equation}
	for every set $E\subset \mathbb{R}$ with $m(E)=0$. 
	Moreover, for $\xi,\eta\in\mathbb T$, \eqref{eq-6.36} gives that
	$$
	|P_a(\xi)-P_a(\eta)|
	=\frac{(1-|a|^2)|\xi-\eta|}
	{|1-\overline a\xi|\,|1-\overline a\eta|}
	\leq\frac{1+|a|}{1-|a|}|\xi-\eta|,
	$$
	which means that
	\begin{equation}\label{eq-6.48}
		\sigma (P_a(E))=0
	\end{equation} 
	for every set $E\subset \mathbb{T}$ with $\sigma (E)=0$. 
	Observe that \eqref{eq-6.34}, \eqref{eq-6.41}
	and \eqref{eq-6.46} yield that
	\begin{equation}\label{eq-6.49}
		\mathbb T\setminus E_{1}
		=T^{-1}(\mathbb R \cup\{\infty\} ) \backslash T^{-1}(E_{0} )
		=T^{-1}(\mathbb R\setminus E_0)\cup\{1\} 
		\;\;\text{and}\; \;h(E_{1})=P_a(T^{-1}(\mu(E_0))).
	\end{equation}
	Then  from \eqref{eq-6.45} and \eqref{eq-6.47}, we obtain that 
	\begin{equation}\label{eq-6.50}\sigma(E_{1})=1,
	\end{equation}
	and from \eqref{eq-6.45}, \eqref{eq-6.47},   \eqref{eq-6.48} and \eqref{eq-6.49}, we get that 
	\begin{equation}\label{eq-6.51}\sigma(h(E_{1}))=0.\end{equation}
	Then Claim \ref{cl-6.2} follows by letting $$\mathfrak{F}=E_{1}.$$ 
	
	\medskip
	
	For each Borel set $A\subset\mathbb T$, let
	\begin{equation}\label{eq-6.52}
		\nu(A)=\sigma(h^{-1}(A)),
	\end{equation}
	where $h$ is the mapping from Claim~\ref{cl-6.1}.
	Since $h|_{\mathbb T}$ is a homeomorphism of $\mathbb T$
	onto itself and $\sigma(\mathbb T)=1$, we see
	that 
	\begin{equation}\label{eq-6.53}
		\nu(\mathbb T )=1.
	\end{equation}
	Furthermore, by Claim \ref{cl-6.2} and  \eqref{eq-6.52},
	we obtain
	$$
	\nu(h(\mathfrak{F} ))=\sigma(\mathfrak{F} )=1
	\quad\text{and}\quad
	\sigma(h(\mathfrak{F} ))=0.
	$$
	From \eqref{eq-6.52}, 
	we find that $\nu(\mathbb T)=\sigma(h^{-1}(\mathbb T))=\sigma( \mathbb T )=1$, and so,
	$$
	\nu(\mathbb T\setminus h(\mathfrak{F} ))=0.
	$$
	This, together with Claim \ref{cl-6.2}, implies that
	\begin{equation}\label{eq-6.54}
		\nu\perp\sigma
	\end{equation} (see  \cite[Definition~1.22~(ii)]{EG}).
	Moreover, for every $\zeta\in\mathbb T$, \eqref{eq-6.52} and the homeomorphism property of $h^{-1}$ imply that
	$$
	\nu(\{\zeta\})
	=\sigma(\{h^{-1}(\zeta)\})=0.
	$$

	For each $z\in\mathbb D$, define
	\begin{equation}\label{eq-6.55}
		u(z)=\int_{\mathbb T}
		\frac{1-|z|^2}{|\zeta-z|^2}\,d\nu(\zeta).
	\end{equation}
	Since $\nu$ is a probability measure on $\mathbb T$ and 
	$$
	\frac{ 1+|z| }{1-|z| }
	=\frac{1-|z|^2}{(1-|z|)^2} \nu(\mathbb{T}) \geq u(z)\geq \frac{1-|z|^2}{(1+|z|)^2} \nu(\mathbb{T})=\frac{1-|z| }{ 1+|z| }
	$$
	in $\mathbb{D}$,
	we see from \cite[Section~11.17]{Rudin} that
	$u$ is a   positive   harmonic function
	in $\mathbb D$ with $u(0)=1$.
	By the simple connectedness of $\mathbb D$, there
	exists a harmonic conjugate $v$ of $u$ in
	$\mathbb D$ such that $v(0)=0$.
	Let 
	\begin{equation}\label{eq-6.56}
		G=u+iv 
	\end{equation} 
	in $\mathbb{D}$.
	Then $G$ is holomorphic in $\mathbb D$, $G(0)=1$ and for every $z\in \mathbb D$,
	\begin{equation}\label{eq-6.57}
		\operatorname{Re}G(z)=u(z)>0.
	\end{equation} 
	For each $z\in\mathbb D$, let
	\begin{equation}\label{eq-6.58}
		F(z)=i\log G(z).
	\end{equation} 
	Then $F$ is holomorphic in $\mathbb D$ and
	$F(0)=0$.
	
	Now, we define
	\begin{equation}\label{eq-6.59}
		f(z)=F(h(z)),\qquad z\in\mathbb D,
	\end{equation}
	where $h$ is the mapping constructed in Claim~\ref{cl-6.1}.
	Clearly, $f$ is continuous in $\mathbb D$ and
	\begin{equation}\label{eq-6.60}
		f(0)=F(h(0))=F(0)=0.\end{equation}
	For every $z\in\mathbb D$, set
	\begin{equation}\label{eq-6.61}
		f_1(z)=-\arg G(h(z))
		\quad\text{and}\quad
		f_2(z)=\log|G(h(z))|.
	\end{equation}
	Then it follows from
	\eqref{eq-6.58} and \eqref{eq-6.59} that
	\begin{equation}\label{eq-6.62}
		f=f_1+if_2.\end{equation}
	Since \eqref{eq-6.57} yields that $\operatorname{Re}G(z)>0$ in $\mathbb D$,
	we obtain from \eqref{eq-6.61} that
	$$
	|f_1(z)|<\frac{\pi}{2},\qquad z\in\mathbb D,
	$$
	which yields 
	\begin{equation}\label{eq-6.63}
		\|f_1\|_{\mathbb H^\infty(\mathbb D,\mathbb R)}
		\leq\frac{\pi}{2}.
	\end{equation}
	
	In the following, we prove that  $f\notin\mathbb H^p(\mathbb D,\mathbb R^2)$ 
	for any $p\in(0,\infty)$.
	For this, we still need the following claim.
	
	\begin{cl}\label{cl-6.3}
		There exists a subset $\mathcal{S}_0\subset \mathbb T$ such that $\sigma(\mathcal{S}_0)=1$ and for any $\xi\in \mathcal{S}_0$,
		\begin{equation*} 
			\lim_{r\to1^-}f_2(r\xi)=\infty.
		\end{equation*}
	\end{cl}

	For every Borel set $A\subset\mathbb R^2$, let 
	$$
	\widetilde\sigma(A)=\sigma(A\cap\mathbb T) \;\;\text{and}\;\;
	\widetilde\nu(A)=\nu(A\cap\mathbb T). $$
	Since $\sigma$ and $\nu$ are Borel probability measures
	on $\mathbb T$, we see that $\widetilde\sigma$ and
	$\widetilde\nu$ are finite Borel measures on
	$\mathbb R^2$ supported on $\mathbb T$.
	It follows from \cite[Theorem~2.18]{Rudin} that
	$\widetilde\sigma$ and $\widetilde\nu$ are Radon
	measures on $\mathbb R^2$.
	For convenience, we still denote them by $\sigma$
	and $\nu$, respectively.

	By \eqref{eq-6.54}, the singular part of $\sigma$ with
	respect to $\nu$ is $\sigma$ itself.
	Thus, it follows from \cite[Theorem~1.31~(ii)]{EG} that
	$$
	D_\nu\sigma(\zeta)=0
	$$
	for $\nu$-almost every $\zeta\in\mathbb T$.
	By \cite[Definitions~1.20 and~1.21]{EG}, we obtain
	\begin{equation}\label{eq-6.64}
		\lim_{s\to0^+}
		\frac{\sigma(I(\zeta,s))}{\nu(I(\zeta,s))}
		=D_\nu\sigma(\zeta)=0
	\end{equation}
	for $\nu$-almost every $\zeta\in\mathbb T$,
	where $I(\zeta,s)$ is defined in \eqref{eq-2.14}.

	Furthermore, for every $\zeta\in\mathbb T$
	and $s\in(0,2)$, simple calculations show that
	$$
	\sigma(I(\zeta,s))
	=\frac{2}{\pi}\arcsin\frac{s}{2},
	$$
	which implies that
	\begin{equation}\label{eq-6.65}
		\lim_{s\to0^+}
		\frac{\sigma(I(\zeta,s))}{s}=\frac{1}{\pi}.
	\end{equation}
	Combining \eqref{eq-6.53}, \eqref{eq-6.64} and \eqref{eq-6.65}, we see that
	for  $\nu$-almost every $\zeta\in\mathbb T$,
	\begin{equation}\label{eq-6.66}
		\lim_{s\to0^+}
		\frac{\nu(I(\zeta,s))}{s}
		=\lim_{s\to0^+}
		\frac{\nu(I(\zeta,s))}{\sigma(I(\zeta,s))}
		\lim_{s\to0^+}
		\frac{\sigma(I(\zeta,s))}{s} 
		=\infty.
	\end{equation}
	Denote by  $\mathcal{G}_{\nu}$ the set
	$$\mathcal{G}_{\nu}=\{\zeta\in \mathbb{T}: \text{Equation} \;\eqref{eq-6.66}\text { fails at the point }\zeta \}.$$ 
	Then 
	$\nu(\mathcal{G}_{\nu})=0$.
	Recall that $\nu$ is a Radon measure   on $\mathbb R^2$
	supported on $\mathbb T$.
	By  \cite[Theorem~1.8~(i)]{EG}, for each positive integer $j$,
	there exists a relatively open set $U_j\subset\mathbb T$
	containing $\mathcal{G}_{\nu}$ such that $\nu(U_j)<1/j$.
	Set
	\begin{equation}\label{eq-6.67}
		\mathcal S=\mathbb T\setminus\bigcap_{j=1}^{\infty}U_j.
	\end{equation}
	Since each $U_j$ is relatively open in $\mathbb T$, we see that $\mathcal S$ is a
	Borel set. 
	Notice that for every positive integer $k$, 
	$$
	0\leq\nu\left(\bigcap_{j=1}^{\infty}U_j\right) \leq\nu(U_k)<\frac{1}{k}. $$
	Letting
	$k\to\infty$, we get
	$$ \nu\left(\bigcap_{j=1}^{\infty}U_j\right)=0. $$ 
	This,
	together with \eqref{eq-6.53} and \eqref{eq-6.67}, implies that
	$$ \nu(\mathcal S)
	=\nu(\mathbb T) -
	\nu\left(\bigcap_{j=1}^{\infty}U_j\right)=1. $$
	From $\mathcal
	G_\nu\subset \left( \bigcap_{j=1}^{\infty}U_j \right)$ and \eqref{eq-6.67},
	we know that 
	$$\mathcal S\subset\mathbb
	T\setminus\mathcal G_\nu,$$ 
	and so, \eqref{eq-6.66} holds for every 
	$\zeta\in\mathcal S$.

	Let 
	\begin{equation}\label{eq-6.68}
		\mathcal{S}_0=h^{-1}(\mathcal{S}).\end{equation}
	By \eqref{eq-6.52}, we obtain
	\begin{equation}\label{eq-6.69}
		\sigma(\mathcal{S}_0)=\sigma(h^{-1}(\mathcal{S}))=\nu(\mathcal{S})=1.
	\end{equation}
	Fix $\xi\in \mathcal{S}_0$ and $r\in(0,1)$, and set
	\begin{equation}\label{eq-6.70}
		w=h(r\xi)\;\;\text{and} \;\; \zeta=h(\xi).
	\end{equation}
	Because Claim \ref{cl-6.1} guarantees that $h$ is a
	$K$-quasiconformal mapping of $\mathbb D$ onto itself
	with $h(0)=0$, and
	$
	|r\xi-\xi|=1-r<2(1-r),
	$
	we see that $r\xi\in\Gamma_2(\xi)$.
	Then it follows from \cite[Lemma~1]{AG2021} that
	there exists a constant $C_{28}=C_{28}(K)>1$ such that
	$$
	|h(r\xi)-h(\xi)|\leq C_{28}(1-|h(r\xi)|).
	$$
	Hence, for every $\eta\in I(h(\xi),1-|h(r\xi)|)$,
	we have that
	$$
	|\eta-h(r\xi)|
	\leq|\eta-h(\xi)|+|h(\xi)-h(r\xi)|
	\leq(C_{28}+1)(1-|h(r\xi)|).
	$$
	This, together with \eqref{eq-6.55} and the
	fact that $1-|h(r\xi)|^2\geq (1-|h(r\xi)|)$, shows that
	\begin{align*}
		u(h(r\xi))
		\geq\int_{I(h(\xi),1-|h(r\xi)|)}
		\frac{1-|h(r\xi)|^2}{|\eta-h(r\xi)|^2}\,d\nu(\eta)\geq\frac{\nu(I(h(\xi),1-|h(r\xi)|))}{(C_{28}+1)^2(1-|h(r\xi)|)}.
	\end{align*}
	Observe that \eqref{eq-6.56} and  \eqref{eq-6.57} yield that $|G(h(r\xi))|\geq\operatorname{Re}G(h(r\xi))=u(h(r\xi))>0$.
	Then	we obtain from \eqref{eq-6.61} and \eqref{eq-6.70} that
	\begin{equation}\label{eq-6.71}
		f_2(r\xi)
		=\log|G(h(r\xi))|
		\geq\log u(h(r\xi))
		\geq\log\left(
		\frac{\nu(I(h( \xi),1-|h(r\xi)|))}{(C_{28}+1)^2(1-|h(r\xi)|)}
		\right).
	\end{equation}
	By the continuity of  $h$  on $\overline{\mathbb D}$, we get
	\begin{equation}\label{eq-6.72}
		\lim_{r\rightarrow1^{-}} (1-|h(r\xi)|)=0.
	\end{equation}
	Furthermore,  \eqref{eq-6.68} and the fact that $\xi\in\mathcal S_0$ guarantee  
	$$ h(\xi)\in \mathcal{S}.$$
	Recall that \eqref{eq-6.67}  guarantees that \eqref{eq-6.66} holds for every  point in $ \mathcal S$.
	Therefore, by \eqref{eq-6.66}, \eqref{eq-6.71} and \eqref{eq-6.72}, we obtain
	$$
	\lim_{r\to1^-}f_2(r\xi)
	\geq\lim_{r\to1^-} \log\left(
	\frac{\nu(I(h( \xi),1-|h(r\xi)|))}{(C_{28}+1)^2(1-|h(r\xi)|)}
	\right)
	=\infty
	$$
	for every $\xi\in \mathcal{S}_0$.
	This, together with \eqref{eq-6.69},
	yields  that Claim \ref{cl-6.3} holds.
	
	\medskip
	
	From \eqref{eq-6.59} and  Claim \ref{cl-6.3}, we conclude  that $F$ is a nonconstant function in $\mathbb{D}$.
	Since $F$ is holomorphic in $\mathbb{D}$ and 
	$h\in C^1(\mathbb D,\mathbb{C})$ 
	is $K$-quasiconformal in $\mathbb{D}$, 
	we see from \eqref{eq-6.59} that
	\begin{equation}\label{eq-6.73}
		f=F\circ h\in C^1(\mathbb D,\mathbb{C}) \subset
		W_{\mathrm{loc}}^{1,2}(\mathbb D,\mathbb R^2).  
	\end{equation}
	By the chain rule and \eqref{eq-6.37}, we know that for every $z\in\mathbb D$,
	\begin{align*}
		|Df(z)|^2
		&=|F'(h(z))|^2|D h(z)|^2\\
		&\leq K|F'(h(z))|^2J_h(z)
		=KJ_f(z).
	\end{align*} 
	Hence, $f$ is $K$-quasiregular in $\mathbb D$.
	
	If $f$ were quasiconformal, by Beurling's
	theorem for quasiconformal mappings
	(see \cite[p.~21]{AK}), the radial limit
	$\lim_{r\to1^-}f(r\xi)$
	would exist and be finite for almost every
	$\xi\in\mathbb T$.
	This, together with \eqref{eq-6.62} and Claim \ref{cl-6.3}, yields a contradiction.
	
	\medskip
	
	In the following, based on Claim \ref{cl-6.3},
	we are ready to prove $f\notin\mathbb H^p(\mathbb D,\mathbb R^2)$ 
	for any $p\in(0,\infty)$.
	Fix $p\in(0,\infty)$ and let
	$\{r_j\}_{j=1}^{\infty}\subset(0,1)$
	be an arbitrary sequence satisfying
	$$\lim_{j\to\infty} r_j=1.$$
	We conclude from Claim \ref{cl-6.3} and Fatou's lemma
	(see \cite[Lemma~1.28]{Rudin}) that
	\begin{align*}
		\liminf_{j\to\infty}
		\int_{\mathbb T}|f(r_j\xi)|^p\,d\sigma(\xi)
		\geq\int_{\mathcal{S}_0}
		\liminf_{j\to\infty}|f_2(r_j\xi)|^p
		\,d\sigma(\xi)=\infty.
	\end{align*}
	By the arbitrariness of the sequence
	$\{r_j\}_{j=1}^{\infty}$, we obtain
	\begin{equation*} 
		\lim_{r\to1^-}
		\int_{\mathbb T}|f(r\xi)|^p\,d\sigma(\xi)
		=\infty,
	\end{equation*}
	and so,  for any $p\in(0,\infty)$,
	\begin{equation}\label{eq-6.74}
		f\notin\mathbb H^p(\mathbb D,\mathbb R^2).\end{equation}
	Now, from \eqref{eq-6.60}, \eqref{eq-6.63}, \eqref{eq-6.73}, \eqref{eq-6.74} and the $K$-quasiregularity of $f$,
	we see that Theorem \ref{thm-6.4} holds.
\end{proof}

\begin{rem}\label{rem-6.1}
	Theorem~\ref{thm-6.4} shows that for every $K>1$,
	there does not exist a finite constant $p_0=p_0(K)$
	such that for every $K$-quasiregular mapping
	$f=(f_1,f_2)$ from $\mathbb D$ into $\mathbb R^2$
	and every $p\in(p_0,\infty)$,
	\begin{equation}\label{eq-6.75}
		f_1\in\mathbb H^p(\mathbb D,\mathbb R)
		\quad\Longrightarrow\quad
		f\in\mathbb H^p(\mathbb D,\mathbb R^2).
	\end{equation}
	Hence, the quasiconformality assumption
	in Theorem~\ref{thm-1.1} cannot be replaced by
	quasiregularity in general.
	
	On the other hand, when $K=1$, every planar
	$1$-quasiregular mapping is holomorphic.
	Then Theorem~\ref{thm-A} shows that \eqref{eq-6.75} holds for $p\in(1,\infty)$.
	By letting  $n=2$ and $K=1$ in 
	Theorem~\ref{thm-6.1}, we see that this lower bound $1$ is sharp.
\end{rem}

{\bf Acknowledgements} J. L. Chen was partially supported by the Scientific Research Fund of Hunan Provincial Education Department (grant no. 25A0086),
 and the construct
program of the key discipline in Hunan Province.
S. L. Chen was partially supported by the National Natural Science Foundation of China (No. 12571080) and Research Start-up Fund (grant no. DC2600003710);
M. Z. Huang was partially supported by the National Natural Science Foundation of China (No. 12371071), and
the Key Project of  Natural Science Foundation of Hunan Province (Grant No. 2026JJ30002); 
X. T. Wang 
was partially supported by the National Natural Science Foundation of China (No. 12571081). \\


{\bf Data Availability} Our manuscript has no associated data.\\

{\bf Conflict of interest} The authors declare that they have no conflict of interest.


\end{document}